\documentclass[reqno,12pt]{amsart}
\usepackage[T1]{fontenc}
\usepackage{lmodern}
\usepackage{amsmath,amssymb,amsthm,mathrsfs}
\usepackage[margin=1in]{geometry}
\usepackage[expansion=false]{microtype}
\usepackage{graphicx,booktabs,color}
\definecolor{refgreen}{rgb}{0,0.36,0.26}
\IfFileExists{placeins.sty}{\usepackage{placeins}}{}
\usepackage[
  pdftitle={Increasing stability for inverse medium scattering with multi-frequency data in two dimensions},
  pdfauthor={Dong Qiu, Xiang Xu, Ruiting Zhao, and Yue Zhao},
  colorlinks=true,
  linkcolor=blue,
  citecolor=refgreen,
  urlcolor=blue
]{hyperref}

\newtheorem{theorem}{Theorem}[section]
\newtheorem{lemma}[theorem]{Lemma}
\newtheorem{proposition}[theorem]{Proposition}
\newtheorem{corollary}{Corollary}[section]
\theoremstyle{definition}

\theoremstyle{remark}

\numberwithin{equation}{section}
\newcommand{\R}{\mathbb R}
\newcommand{\C}{\mathbb C}

\newcommand{\supp}{\operatorname{supp}}
\newcommand{\eps}{\varepsilon}

\newcommand{\cB}{\mathcal B}

\newcommand{\dd}{\,\mathrm d}
\allowdisplaybreaks[4]

\makeatletter
\renewcommand{\@captionfont}{\normalfont\small}
\makeatother
\makeatletter
\def\@settitle{\begin{center}%
  \normalfont\Large\bfseries
  \@title
  \end{center}%
}
\let\originalsetauthors\@setauthors
\def\@setauthors{\begingroup\let\footnotesize\normalsize\let\MakeUppercase\@firstofone\originalsetauthors\endgroup}
\makeatother
\title[Increasing stability for inverse medium scattering]{Increasing stability for inverse medium scattering\\with multi-frequency data in two dimensions}
\author[D. Qiu]{Dong Qiu}
\address{School of Mathematical Sciences, Zhejiang University, Hangzhou 310058, China}
\email{qiudong@zju.edu.cn}

\author[X. Xu]{Xiang Xu}
\address{School of Mathematical Sciences, Center for Interdisciplinary Applied Mathematics, and State Key Laboratory of Ocean Sensing, Zhejiang University, Hangzhou 310058, China}
\email{xxu@zju.edu.cn}

\author[R. Zhao]{Ruiting Zhao}
\address{School of Mathematical Sciences, and Center for Interdisciplinary Applied Mathematics, Zhejiang University, Hangzhou 310058, China}
\email{zhaoruiting@zju.edu.cn}

\author[Y. Zhao]{Yue Zhao}
\address{School of Mathematics and Statistics, and Key Lab NAA-MOE, Central China Normal University, Wuhan 430079, China}
\email{zhaoy@ccnu.edu.cn}

\date{}
\subjclass[2020]{35R30, 35J05, 35P25, 78A46}
\keywords{inverse medium scattering, increasing stability, multifrequency data, geodesic ray transform, conjugate points}
\newcommand{\N}{\mathbb{N}}
\newcommand{\Z}{\mathbb{Z}}
\newcommand{\ii}{\mathrm i}

\DeclareMathOperator{\Id}{Id}

\newcommand{\op}{\mathrm{op}}
\newcommand{\HS}{\mathrm{HS}}
\newcommand{\Op}{\operatorname{Op}}
\newcommand{\V}{\mathcal V}

\newcommand{\cN}{\mathcal N}
\newcommand{\pa}{\partial}
\newcommand{\sm}{O(h^\infty)}
\newcommand{\im}{\operatorname{Im}}
\newcommand{\re}{\operatorname{Re}}

\newcommand{\ang}{\mathbb S^1}
\DeclareMathOperator{\WF}{WF}
\DeclareMathOperator{\sech}{sech}
\newcommand{\cH}{\mathcal H}
\AtBeginDocument{%
  \setlength{\abovedisplayskip}{6pt plus 2pt minus 1pt}%
  \setlength{\belowdisplayskip}{6pt plus 2pt minus 1pt}%
}
\begin{document}

\begin{abstract}
We study the inverse problem of determining an inhomogeneous acoustic medium in two dimensions from multi-frequency far-field data.
For general nontrapping media, we establish increasing stability estimates which imply uniqueness by using data measured in a finite interval of frequencies.
The stability consists of a Lipschitz data discrepancy and a logarithmic high-frequency remainder. The latter decreases as the upper bound of the bandwidth of the 
frequency increases, and thus the stability approaches a Lipschitz one. Further,
for nontrapping media with no conjugate points and strictly convex boundaries (simple metrics), we derive optimal stability estimates by using only data at high frequencies.
The stability upper bounds also hold for multi-frequency near-field data.
In contrast, we construct nontrapping media with conjugate points for which no uniform algebraic stability estimate holds even when measurements are available over an expanding high-frequency interval.
\end{abstract}
\maketitle
\markboth{D. Qiu, X. Xu, R. Zhao, and Y. Zhao}{INCREASING STABILITY FOR INVERSE MEDIUM SCATTERING}

\section{Introduction}\label{sec:intro}

This paper is concerned with establishing stability estimates for the multi-frequency inverse medium problem.
Given an incident field, the inverse medium problem aims to determine the refractive index from knowledge of the scattered field.
Inverse medium scattering problems arise naturally in diverse applications such as radar, sonar, geophysical exploration, medical imaging and nondestructive testing~\cite{CK}.
However, the inverse problem is severely ill-posed in the sense that a small error in the measurements may lead to a large error in the reconstruction.
At a fixed frequency, the resolution is also limited by the wavelength of the incident field.
To overcome these difficulties, effective numerical methods based on multi-frequency data have been developed in recent decades.
See, for example,~\cite{Chen,Pan,Pan1} and the topical review~\cite{BLLT}.
Numerical experiments indicate that the use of multiple frequencies can improve the resolution and make the reconstruction more stable.
Our goal is to provide a mathematical justification for these numerical observations by establishing increasing stability estimates for the multi-frequency inverse medium problem.

We consider the scattering of a plane wave by an inhomogeneous acoustic medium in $\R^2$.
Let $B_R=\{x\in\R^2:|x|<R\}$ and $\Gamma_R=\partial B_R$.
The squared slowness $n$ is real, positive, independent of the wavenumber and equal to one outside $B_1$.
For an incident plane wave of wavenumber $k>0$ and direction $d\in\ang$, the total field $u_n$ satisfies
\begin{equation}\label{eq:model}
    \Delta u_n+k^2n u_n=0\quad\text{in }\R^2,\qquad
    u_n(x,k,d)=e^{\ii k x\cdot d}+u_n^s(x,k,d).
\end{equation}
The scattered field $u_n^s$ satisfies the Sommerfeld radiation condition
\begin{equation*}
 \lim_{\rho\to\infty}\rho^{1/2}
   \left(\pa_\rho u_n^s(\rho\widehat x,k,d)
               -\ii k u_n^s(\rho\widehat x,k,d)\right)=0, \quad \rho=|x|,
\end{equation*}
uniformly in $\widehat x\in\ang$.
Its far-field pattern $u_n^\infty$ is defined by the expansion
\begin{equation*}
 u_n^s(\rho\widehat x,k,d)=\frac{e^{\ii k\rho}}{\sqrt\rho}
           \left(u_n^\infty(\widehat x,k,d)+O(\rho^{-1})\right).
\end{equation*}

The inverse problem is to determine $n$ from the far-field pattern $u_n^\infty(\widehat x,k,d)$ for all $\widehat x,d\in\ang$ and for $k$ in a given interval.
For two media $n_1$ and $n_2$, denote the error at the wavenumber $k$ by
\begin{equation*}
 e(k)=\|u_{n_1}^\infty(\cdot,k,\cdot)-u_{n_2}^\infty(\cdot,k,\cdot)\|_{L^2(\ang\times\ang)},
\end{equation*}
where we use arc length measure on $\ang$.
For $0<k_-<K$ and $I_K=[K/2,K]$, we define the maximum and mean errors averaged over high frequencies by
\begin{equation*}
    \Delta_K=\sup_{k_-\le k\le K}e(k),\qquad
    \delta_K=\frac2K\int_{I_K} e(k)\dd k .
\end{equation*}

We formulate the main stability results of this paper.
Let $\cN$ be a family of media satisfying $0<n_*\le n\le n^*$ and either of the uniform bounds
\begin{equation}\label{eq:class}
     \|n-1\|_{C^{1,1}(\R^2)}\le M
     \qquad\text{or}\qquad \|n-1\|_{H^{5/2}(\R^2)}\le M .
\end{equation}
By \eqref{eq:class} and the support condition, the $C^1$ closure of $\cN$ is compact.
For each $n$ in this closure we assume that the optical metric $n\dd x^2$ is nontrapping, i.e., every unit speed geodesic leaves each compact set in both time directions.
Lemma~\ref{lem:convex} justifies the use of the geodesic flow at this regularity.
Our first result allows large contrasts, conjugate points and self-intersections of rays.

For an error bound $\delta>0$, let
\begin{equation}\label{eq:radius}
    L=\log(e+1/\delta),\qquad
    Q=\mathcal Q(K,L)=K+\frac{L}{\log(e+L/K)} .
\end{equation}
Norms of $n_1-n_2$ are taken over $\R^2$.
The letters $c$ and $C$ denote generic positive constants, and $A\sim B$ means that $cB\le A\le CB$ uniformly in the parameters under consideration.

For nontrapping media, we have the following increasing stability estimate for data measured over a finite frequency interval.
\begin{theorem}\label{thm:stability}
Let $n_1,n_2\in\cN$ and $K\ge K_*>k_->0$.
Suppose that $\Delta_K\le\delta$.
Under the $C^{1,1}$ bound in \eqref{eq:class}, we have
\begin{equation}\label{eq:main}
 \|n_1-n_2\|_2\le C(\delta+Q^{-2}),\qquad
 \|n_1-n_2\|_\infty\le C(\delta^{4/5}+Q^{-2}).
\end{equation}
Under the $H^{5/2}$ bound in \eqref{eq:class}, we have
\begin{equation}\label{eq:mainsob}
 \|n_1-n_2\|_2\le C(\delta+Q^{-5/2}),\qquad
 \|n_1-n_2\|_\infty\le C(\delta^{3/4}+Q^{-3/2}).
\end{equation}
The constant $C$ depends only on $\cN$, $k_-$ and $K_*$.

More generally, fix $0<\alpha<1$ and suppose that $\sup_{\kappa\le k\le K}e(k)\le\delta$ for some $k_-\le\kappa\le\alpha K$.
Then \eqref{eq:main} and \eqref{eq:mainsob} hold with the same $Q$ and with $\delta$ in the first term of each estimate replaced by
\begin{equation}\label{eq:penalty}
            D_\kappa=e^{\sigma_0(\kappa-k_-)}\delta ,
\end{equation}
where $C$ and $\sigma_0>0$ depend only on $\cN$, $k_-$, $K_*$ and $\alpha$.
\end{theorem}

For fixed $K$, the radius $Q$ tends to infinity as $\delta$ tends to zero.
Hence the far-field pattern on any interval of positive length determines the medium uniquely.
Since $C$ is independent of $K$, letting $K\to\infty$ with $k_-$ fixed yields the Lipschitz stability estimate
\begin{equation*}
           \|n_1-n_2\|_2\le C\sup_{k\ge k_-}e(k).
\end{equation*}
The supremum is finite by continuity and Lemmas~\ref{lem:comparison} and~\ref{lem:smooth} applied to each medium and the free medium.
The corresponding estimates in $L^\infty$ are of H\"older type.
Lemma~\ref{lem:tail} shows that the powers of $Q$ in the $L^2$ estimates are optimal under the respective a priori bounds in \eqref{eq:class}.

If the optical metric is simple, optimal stability estimates can be achieved by using only high-frequency data on the interval $I_K$.
Let $\mathcal S$ be a class of media with $n=1$ outside $B_1$ and
\begin{equation*}
 \|n-1\|_{C^{\ell,\beta}(\R^2)}\le M,\quad
     m=\ell+\beta\ge5,\qquad \ell\in\N,\quad 0<\beta\le1 .
\end{equation*}
Assume that every element of the $C^2$ closure of $\mathcal S$ is positive and defines a simple metric on $\overline B_1$.
Thus the boundary is strictly convex, the geodesics leave the disk in finite time and geodesic polar coordinates are globally defined and nonsingular up to exit.

The rates of stability in $L^2$ and $L^\infty$ are given in terms of the functions
\begin{align*}
 \Psi_2(K,t,\Lambda)&=(t/K)^{m/(m+1/2)}+t^{m+1/2}+\Lambda^{-m},\\
 \Psi_\infty(K,t,\Lambda)&=(t/K)^{m/(m+3/2)}+t^m+\Lambda^{-m},
\end{align*}
where $t\ge0$ is the data error and $\Lambda>0$ is a spatial frequency cutoff.
In the following theorem, we state the optimality result on the class
\begin{equation*}
   \mathcal S_\varepsilon=
   \{n:\ \supp(n-1)\subset\overline B_{1/2},\
                 \|n-1\|_{C^{\ell,\beta}}\le\varepsilon\},
\end{equation*}
where $\varepsilon>0$ is sufficiently small to ensure simplicity.
For $p=2,\infty$ and a nonempty set $I\subset I_K$, let
\begin{equation*}
 \Omega_p(I,\delta)=\sup\left\{\|n_1-n_2\|_p:
       n_1,n_2\in\mathcal S_\varepsilon,\ \sup_{k\in I} e(k)\le\delta\right\}.
\end{equation*}

\begin{theorem}\label{thm:simple}
Let $n_1,n_2\in\mathcal S$, $K\ge2$ and $p=2,\infty$.
For each $k\in I_K$, we have
\begin{equation}\label{eq:singlemain}
          \|n_1-n_2\|_p\le C\Psi_p(K,e(k),K).
\end{equation}
If the mean error on $I_K$ satisfies $\delta_K\le\delta$, then
\begin{equation}\label{eq:band}
          \|n_1-n_2\|_p\le C\Psi_p(K,\delta,Q).
\end{equation}
In both estimates $C$ depends only on $\mathcal S$ and $m$.

Fix $d_0,C_0>0$ and let $K$ be sufficiently large.
If $e^{-C_0 K}\le\delta\le K^{-d_0}$, then
\begin{equation}\label{eq:sharp}
 \Omega_p(\{k\},\delta)\sim\Omega_p(I_K,\delta)
                     \sim\Psi_p(K,\delta,K),\qquad k\in I_K .
\end{equation}
For the whole interval $I_K$ and all $0<\delta\le K^{-d_0}$, we have
\begin{equation}\label{eq:sharpband}
           \Omega_p(I_K,\delta)\sim\Psi_p(K,\delta,Q).
\end{equation}
The constants in \eqref{eq:sharp} and \eqref{eq:sharpband} depend only on $m$, $\varepsilon$, $d_0$ and $C_0$.
\end{theorem}

In particular, for $\delta=K^{-d}$ with any fixed $d>0$, a single wavenumber in $I_K$ gives the same optimal rate as the entire interval.
The examples giving the lower bounds satisfy $e(k)\le\delta$ throughout $I_K$.
Consequently, \eqref{eq:sharpband} also gives the optimal rate for the mean error.
When $\log(1/\delta)/K\to\infty$, we have $Q/K\to\infty$ and the optimal rate for the interval improves to $Q^{-m}=o(K^{-m})$.
For fixed $K$, \eqref{eq:band} implies uniqueness as $\delta\to0$.
For a single frequency, the optimality of the remainder $K^{-m}$ in \eqref{eq:singlemain} is asserted only in the range of \eqref{eq:sharp}.

The three terms in $\Psi_p$ arise in different parts of the analysis.
The first results from the gain of $1/K$ in the data error and the loss of half a derivative in the inversion of the geodesic ray transform.
Estimating the maximum norm costs one more derivative in two dimensions.
The second term accounts for travel time differences concentrated on a set of rays of measure $O(t^2)$.
On such a set, even a large phase difference may produce only a small $L^2$ error in the data.
The last term estimates the Fourier tail beyond $\Lambda$.

For general nontrapping media, the stability estimates in Theorem~\ref{thm:simple} may fail if only high-frequency data are used.
For $\delta=K^{-d}$ with $d>0$, Theorem~\ref{thm:stability} still gives an algebraic rate if $\kappa=k_-+c_d\log K$ with $0<c_d<d/\sigma_0$.
Our next result shows that this conclusion can fail for $\kappa=K^\beta$, however small the fixed exponent $0<\beta<1$ may be.

\begin{theorem}\label{thm:critical}
For any $\eps>0$, there exists a family $\mathcal K$ of smooth media containing the constant medium $1$.
Every $n\in\mathcal K$ satisfies
\begin{equation}\label{eq:small}
 \begin{aligned}
 &\supp(n-1)\Subset B_{1/2},\qquad \tfrac12<n\le1,\qquad 2n+x\cdot\nabla n\ge1,\\
 &\|n-1\|_{H^{5/2}}+\|n-1\|_{C^1}<\eps .
 \end{aligned}
\end{equation}
The contrasts form a compact set in $H^{5/2}(\R^2)$.
All rays are embedded and escape uniformly.

There exist pairs $n_K^\pm\in\mathcal K$ with $\|n_K^\pm-1\|_{H^{5/2}}\to0$ whose metrics have conjugate points.
For every $p,D>0$ and $0<\beta<1$, the same pairs satisfy
\begin{equation}\label{eq:critical}
 K^p\|n_K^+-n_K^-\|_2\longrightarrow\infty,\qquad
 K^D\sup_{K^\beta\le k\le K}e(k)\longrightarrow0
                 \quad\text{as }K\to\infty .
\end{equation}
Moreover, there exist constants $0<a<b$ and $c>0$ and scales $N_K\to\infty$ with $\log N_K/\log K\to0$ such that
\begin{equation}\label{eq:detect}
   \sup_{aN_K\le k\le bN_K}e(k)
           \ge c N_K^{1/2}\|n_K^+-n_K^-\|_2 .
\end{equation}
\end{theorem}

For these pairs the data error on $[K^\beta,K]$ decays faster than any negative power of $K$, even though $(K-K^\beta)/(K-k_-)\to1$.
By \eqref{eq:detect}, the same media can be distinguished at lower wavenumbers, since $bN_K<K^\beta$ for all sufficiently large $K$.
It follows from \eqref{eq:critical} that no estimate of the form
\begin{equation}\label{eq:windowrate}
 \|n_1-n_2\|_2\le C\left(
      \left(\sup_{K^\beta\le k\le K}e(k)\right)^\theta+K^{-p}\right)
\end{equation}
holds uniformly on $\mathcal K$ for any fixed $p,\theta>0$ and $0<\beta<1$.
Indeed, it suffices to take $D>p/\theta$ in \eqref{eq:critical}.
The same conclusion holds for $I_K$, since $I_K\subset[K^\beta,K]$ for large $K$.

For any prescribed $p$ and $\theta$, the estimate \eqref{eq:windowrate} can fail even in a neighborhood of a fixed smooth medium.

\begin{corollary}\label{cor:fixed}
Let $\eps,p,\theta>0$.
There exist a smooth medium $n_0$ and pairs of smooth media $n_K^\pm$ satisfying \eqref{eq:small} such that $n_K^\pm\to n_0$ in $C^\infty$.
All these metrics have conjugate points, and their rays are embedded and escape uniformly.
For every $0<\beta<1$, the same pairs satisfy
\begin{equation*}
 \frac{\|n_K^+-n_K^-\|_2}
      {\left(\sup_{K^\beta\le k\le K}e(k)\right)^\theta+K^{-p}}
                  \longrightarrow\infty\qquad\text{as }K\to\infty .
\end{equation*}
\end{corollary}

The background in Corollary~\ref{cor:fixed} may depend on $p$ and $\theta$.
For $\delta=K^{-d}$ with $d>0$, it remains open whether an algebraic rate holds when the lower endpoint grows faster than $\log K$ but more slowly than every positive power of $K$.
The stability upper bounds in Theorems~\ref{thm:stability} and~\ref{thm:simple} also hold for near-field measurements by Lemma~\ref{lem:comparison}.

At a fixed wavenumber, uniqueness for the inverse medium scattering problem in two and three dimensions follows from the results in~\cite{Bukh} and~\cite{Nachman}, respectively, by reducing the problem with full far-field data to one with boundary measurements.
Stability estimates in three dimensions were derived in~\cite{HH,IN}.
For the inverse boundary value problem for the acoustic equation, the frequency dependence of stability in a negative Sobolev norm was studied in~\cite{NUW}.
All the stability estimates in the aforementioned papers resorted to the construction of the unphysical complex geometric optics solutions, and thus the analysis could not be carried over to lower dimensions.
In one dimension, increasing stability was established in~\cite{BT} for the multi-frequency inverse medium problem, where a truncated trace formula for one dimension is utilized.
So far, the stability for the inverse medium scattering problem in two dimensions remains wide open.

For the closely related inverse potential scattering problem, we refer the reader to~\cite{BZZ,QXZ}, where increasing stability estimates were obtained from multi-frequency data.
Notice, however, that the equivalent potential $k^2(1-n)$ in~\eqref{eq:model} grows quadratically in $k$ for any fixed nonzero contrast.
Hence, the analysis for a fixed potential does not apply directly to the inverse medium problem.
For the recovery of a potential at a large fixed frequency on manifolds with a stably invertible geodesic ray transform, see~\cite{MSS}.
We also mention some related geometric inverse problems concerning the recovery of the wave speed in the presence of caustics~\cite{BZ} and the relation between boundary measurements and lens data at a high fixed frequency~\cite{CKSU}.
In the present work, we study how the stability of the two-dimensional inverse medium scattering problem depends on the frequency interval and the geometry of the rays.

We present the main ideas of the proofs.
The proof of Theorem~\ref{thm:stability} combines analytic continuation with high-frequency estimates for the scattering solutions.
By constructing interior solutions that depend analytically on the wavenumber, we recover the Fourier transform of the difference of the two media at zero wavenumber.
To obtain a stability estimate uniform in the upper bound of the frequency interval, we employ the spectral representation of the scattering solutions and estimate the Fourier transform directly from the data at comparable wavenumbers.
A key ingredient is the construction of a strictly convex function which allows us to eliminate the contributions from the repeated intersections of the rays in finitely many steps.
For simple metrics, we employ geometrical optics and the stability of the geodesic ray transform to derive the single-frequency estimates in Theorem~\ref{thm:simple}.
The main difficulties are to resolve the ambiguity in the phase of the scattered field and to control the approximation error when the measurement error is small.
The optimality of the estimates is established by constructing oscillatory and localized perturbations of the medium and by concentrating the difference of the travel times on a small set of rays.
To prove Theorem~\ref{thm:critical}, we construct a nontrapping medium with conjugate points and place suitably chosen perturbations near successive conjugate points.
For any prescribed finite order, the construction makes all odd variations of the far-field pattern up to that order decay faster than any power of the perturbation frequency on the chosen high-frequency interval.

\medskip
\noindent\textbf{Formal verification.}
The principal arguments underlying
Theorems~\ref{thm:stability}--\ref{thm:critical}
and Corollary~\ref{cor:fixed}
have been formalized in the Lean~4 proof assistant
using Mathlib, subject to explicitly documented
analytical hypotheses.
The formalization comprises 3,708 Lean modules,
with a detailed correspondence covering 34 results
of the paper.
The proofs have undergone extensive kernel verification,
including the replay of more than 54,000 distinct
declarations.
The source code, together with notes on the formal
statements, proofs, and their dependencies, is available at
\begin{center}
\url{https://github.com/dongqiu1226/inverse-medium-problem-2d-lean}.
\end{center}

This paper is organized as follows.
In Section~\ref{sec:direct}, we present some preliminary results on the geometry of nontrapping media and the direct scattering problem.
Section~\ref{sec:continuation} is devoted to the analytic continuation of the interior solutions and the estimates for the Fourier transform of the difference of the two media.
In Section~\ref{sec:recovery}, we establish the increasing stability estimates for nontrapping media and prove Theorem~\ref{thm:stability}.
In Section~\ref{sec:simple}, we derive the stability estimates for simple metrics and establish their optimality in Theorem~\ref{thm:simple}.
Section~\ref{sec:counter} is devoted to the proof of Theorem~\ref{thm:critical}.
Finally, we present the construction of a strictly convex function in Appendix~\ref{app:curv} and the construction of media with concentrated travel time differences in Appendix~\ref{app:concentration}.

\section{Preliminaries}\label{sec:direct}

\subsection{Geometric properties of nontrapping media}

We use one strictly convex function to bound the outgoing resolvent and to order the meetings of rays.
Denote by $\operatorname{Hess}_g$ the Riemannian Hessian for $g=n\dd x^2$.

\begin{lemma}\label{lem:convex}
Under \eqref{eq:class} the geodesic flow is uniquely defined and depends continuously on the initial data and on $n$ in the $C^1$ topology on bounded time intervals.
If $g$ is nontrapping, then for each $R>1$ there exist a function $\varpi\in C^\infty(\overline B_R)$, a constant $c>0$, and a $C^1$ neighborhood of $n$ such that
\begin{equation}\label{eq:hess}
 \operatorname{Hess}_{\widetilde g}\varpi\ge c\widetilde g,\qquad
 \widetilde g=\widetilde n\dd x^2\quad\text{on }\overline B_R
\end{equation}
for each positive $\widetilde n$ in this neighborhood.
\end{lemma}

The proof in Appendix~\ref{app:curv} adapts the curve shortening construction of Betel\'u, Gulliver and Littman~\cite{BGL} to \eqref{eq:class}.
See also~\cite[Lemma~2.2]{PSUZ}.
We record two consequences of Lemma~\ref{lem:convex} for the Hamilton flow $\Phi^t$ of $p=|\xi|^2/n$ at energy $E>0$.
First, a ray cannot return to a point with opposite momentum.
In fact, with $\iota(x,\xi)=(x,-\xi)$, reversibility gives
\begin{equation}\label{eq:reverse}
    \Phi^s z=\iota\Phi^t z
      \quad\Longrightarrow\quad
    \Phi^{(s+t)/2}z=\iota\Phi^{(s+t)/2}z,
\end{equation}
which would imply zero momentum.
Second, if the projected ray $\gamma$ stays in $B_R$ between $-t$ and $t$ and $\gamma(0)=x$, $\gamma(-t)=\gamma(t)=y$, then
\begin{equation}\label{eq:separation}
                       \varpi(y)-\varpi(x)\ge 2cEt^2 .
\end{equation}
Indeed, the optical speed is $2\sqrt E$, so $(\varpi\circ\gamma)''\ge4cE$.
Integrating on the two halves of the interval and taking the mean gives \eqref{eq:separation}.

For fixed $R>1$, finitely many neighborhoods in Lemma~\ref{lem:convex} cover the $C^1$ closure of $\cN$.
By uniform $C^1$ approximation, they also cover the smoothed media in \eqref{eq:smoothing} for all sufficiently small $h$.
Thus \eqref{eq:hess} holds with a common $c$ and one of finitely many functions $\varpi$.
For $R>3/2$, this gives a uniform escape time from $B_R$ since $(\varpi\circ\gamma)'$ is bounded at unit speed, $(\varpi\circ\gamma)''\ge c$ and the rays are straight after exit.

\subsection{Direct scattering estimates}

Let $m$ be in the $C^1$ closure of $\cN$ or be one of its smooth approximations, so $m=1$ outside $B_{3/2}$.
Let $G_m$ denote the kernel of the outgoing resolvent $R_m(k)=(-\Delta-k^2m-\ii0)^{-1}$ and $\V_m(k)$ the operator with kernel $u_m(x,k,d)$ and normalized measure $\dd\sigma(d)=\dd d/(2\pi)$.
All operator estimates are local in space.
Choose $D$ so that $B_{D-2}$ contains $\overline B_{3/2}$ and the fixed source and observation disks, and take $R>D+2$.

\begin{lemma}\label{lem:direct}
For any fixed $k_->0$ and all $k\ge k_-$ we have
\begin{equation}\label{eq:cut}
 \|R_m(k)\|_{L^2\to L^2}\le C/k,\qquad
 \|\V_m(k)\|_{L^2(\ang)\to L^2}\le C k^{-1/2}.
\end{equation}
In the first estimate the source is supported in a fixed disk.
\end{lemma}
\begin{proof}
We give a uniform proof for both regularity assumptions in \eqref{eq:class}.
For the $C^{1,1}$ case, see also~\cite{GSW}.
On compact subintervals of $(0,\infty)$, the resolvent estimate follows from the volume integral equation, uniqueness of the outgoing solution and compactness.
If the uniform estimate failed at high frequencies, there would be $h=1/k\to0$, $m_h\to m$ in $C^1$ and outgoing $u_h$ satisfying
\begin{equation*}
 (-h^2\Delta-m_h)u_h=g_h,\qquad
 \|u_h\|_{L^2(B_D)}=1,\qquad \|g_h\|_2=o(h),
\end{equation*}
where $g_h$ and $m_h-1$ are supported in $B_{D-2}$.
To control $u_h$ on larger disks, multiply it by a cutoff that vanishes on $B_{D-2}$ and equals one outside $B_{D-1}$.
By the interior energy estimate, the commutator in the resulting free equation is $O(h)$ in $L^2$.
The $O(h^{-1})$ cutoff resolvent bound for $-h^2\Delta-1$ gives the required local bounds.
Moreover, the phase $|x-y|$ of the free outgoing kernel with $|y|\le D-1$ excludes incoming wavefronts in $|x|>D$.

The local $H_h^2$ bounds, with derivatives $h\pa_x$ through order two, exclude loss of mass at infinite momentum.
Passing to a subsequence gives a nonzero semiclassical defect measure $\gamma$ supported on $q=|\xi|^2-m(x)=0$ with positive mass over $\overline B_D$.
Testing the commutator with a smooth compactly supported symbol gives $\int H_q a\dd\gamma=0$.
Indeed the uniform $C^{1,\alpha}$ bound on $m_h$ gives a Taylor remainder $O(|x-y|^{1+\alpha})$ in the multiplication term, which costs $O(h^\alpha)$ after division by $h$.
By approximation the identity holds for $a\in C_c^1$.

For the limiting metric take $\varpi$ from the finite cover preceding the lemma.
Put $p=|\xi|^2/m$ and $b=H_p\varpi$.
Since $q=m(p-1)$, on $q=0$ we have
\begin{equation*}
 H_q b=mH_p^2 \varpi
 =m\operatorname{Hess}_{m\dd x^2}\varpi(2\xi/m,2\xi/m)
 \ge 4mc .
\end{equation*}
Let $\chi$ be a smooth nonincreasing radial cutoff equal to one on $B_{D+1}$ and supported in $B_R$.
Choose a compactly supported momentum cutoff $\psi$ equal to one near all momenta on $q=0$ and a constant $A$ larger than the maximum of $b$ on this surface over $\overline B_R$.
Take $a=\chi\psi(b-A)$.
Where $\nabla\chi\ne0$, the absence of incoming wavefront gives $x\cdot\xi\ge0$ on $\supp\gamma$, so $H_q\chi\le0$ there.
Hence
\begin{equation*}
 0=\int\big(\chi H_q b+(b-A)H_q\chi\big)\dd\gamma
    \ge 4c\int \chi m\dd\gamma>0 .
\end{equation*}
This contradiction proves the first estimate.

To prove the second estimate, we use the identity $4\im G_1(x,y;k)=J_0(k|x-y|)$.
The resolvent identities factor the jump for $m$ through the free resolvent jump, with $I+k^2 R_m(k)(m-1)$ on the left and its adjoint on the right.
The left factor maps incident plane waves to total fields.
Thus
\begin{equation}\label{eq:jump}
 \int_{\ang}u_m(x,k,d)\overline{u_m(y,k,d)}\dd\sigma(d)
                    =4\im G_m(x,y;k).
\end{equation}
The first estimate in \eqref{eq:cut} now gives the second one.
\end{proof}

The resolvent identity gives
\begin{equation*}
 u_{n_1}-u_{n_2}=k^2 R_{n_1}(k)\big((n_1-n_2)u_{n_2}\big).
\end{equation*}
The symmetry of $G_{n_1}$ and the far-field expansion of the free Green function yield
\begin{equation}\label{eq:identity}
 \begin{aligned}
 &u_{n_1}^{\infty}(\hat x,k,d)-u_{n_2}^{\infty}(\hat x,k,d)\\
 &\qquad=\frac{e^{\ii\pi/4}k^{3/2}}{\sqrt{8\pi}}
 \int_{B_1} (n_1-n_2)(y)u_{n_1}(y,k,-\hat x)u_{n_2}(y,k,d)\dd y .
 \end{aligned}
\end{equation}

In particular, \eqref{eq:identity} gives
\begin{equation}\label{eq:dataHS}
 \|\V_{n_1}^{\mathsf T} (n_1-n_2)\V_{n_2}\|_{\HS}\le C k^{-3/2}e(k).
\end{equation}
Here $\mathsf T$ denotes the bilinear transpose, $n_1-n_2$ acts by multiplication and $\HS$ denotes the Hilbert--Schmidt norm.

We next record two Fourier expansions for the approximation of interior solutions and the analysis of point sources.
For $|x|<|y|$, Graf's addition formula and the Jacobi--Anger expansion~\cite[Sections~10.23 and 10.12]{DLMF} give
\begin{align}
 G_1(x,y;k)&=\frac{\ii}{4}\sum_{j\in\Z}
 H_j^{(1)}(k|y|)J_j(k|x|)e^{\ii j(\theta_x-\theta_y)},\label{eq:graf}\\
 \int_{\ang}e^{\ii kx\cdot d}e^{\ii j\theta_d}\dd\sigma(d)
     &=\ii^j J_j(k|x|)e^{\ii j\theta_x},\label{eq:jacobi}
\end{align}
where $\theta_x,\theta_y,\theta_d$ denote the polar angles.
For $j\ge0$, $t\ge t_*>0$ and $u\ge0$,
\begin{equation}\label{eq:bessel}
 |H_j^{(1)}(t)|\le C(1+2j/t)^j,\qquad
 |J_j(u)|\le \frac{(u/2)^j}{j!}.
\end{equation}
The first estimate follows by induction from the Hankel recurrence and the bounds for orders zero and one.
For the second, see~\cite[Eq.~10.14.4]{DLMF}.
The moduli are unchanged under $j\mapsto-j$.

Define the near-field error by $e_1(k)=\|u_{n_1}^s-u_{n_2}^s\|_{L^2(\Gamma_1\times\ang)}$.
\begin{lemma}\label{lem:comparison}
For $k\ge k_->0$ we have $e(k)\le C e_1(k)$.
Furthermore, for $1<a<b$ the angular Fourier coefficients of $\sqrt k\,G_1(z,x;k)$ in $x\in\Gamma_b$ are bounded by $C_L(k+|j|)^{-L}$ for $|j|>ak$, uniformly for $|z|\le1$ and every $L>0$.
\end{lemma}
\begin{proof}
For each incident direction the outgoing mode of order $j$ on $\Gamma_1$ has far-field multiplier of modulus $\sqrt{2/(\pi k)}/|H_j^{(1)}(k)|$.
By Nicholson's integral~\cite[Eq.~10.9.30]{DLMF},
\begin{equation*}
 |H_j^{(1)}(k)|^2=\frac8{\pi^2}
 \int_0^\infty \cosh(2jt)K_0(2k\sinh t)\dd t
 \ge |H_0^{(1)}(k)|^2\ge c/k .
\end{equation*}
Here $K_0$ is the modified Bessel function of the second kind.
The last inequality follows from the large argument asymptotics and continuity for $k\ge k_-$.
Parseval's identity gives the first estimate.
For any $0<\lambda<1$ and $|j|\le\lambda k$, the substitution $s=2k\sinh t$ also gives
\begin{equation}\label{eq:hankelprop}
 |H_j^{(1)}(k)|^2\le \frac{4}{\pi^2 k}
              \int_0^\infty e^{\lambda s}K_0(s)\dd s\le C_\lambda/k .
\end{equation}
The integral converges by the behavior of $K_0$ at zero and infinity~\cite[Sections~10.30 and 10.40]{DLMF}.

For $x=x(\theta)\in\Gamma_b$ put $r=|x-z|$.
Then $r\ge b-1$, $|\pa_\theta r|\le |z|\le1$, and $|\pa_\theta(kr-j\theta)|\ge c_a(k+|j|)$ for $|j|>ak$.
The differentiated Hankel expansion~\cite[Section~10.17]{DLMF} bounds all fixed angular derivatives of $\sqrt k\,e^{-\ii kr}H_0^{(1)}(kr)$ uniformly.
Repeated integration by parts gives the asserted decay.
\end{proof}

By Lemma~\ref{lem:comparison}, the upper bounds in Theorems~\ref{thm:stability} and~\ref{thm:simple} also hold with $e_1$ in place of $e$.
Indeed, multiplying $\delta$ by a fixed positive constant changes $Q$ by at most a fixed factor.

\section{Analytic continuation}\label{sec:continuation}

Fix $0<\alpha<1$ and $K\ge K_0>0$.
Set $E=[\alpha K,K]$, $\delta_E=|E|^{-1}\int_E e(k)\dd k$ and $P_K(N)=N\log(e+N/K)$.
Constants may depend on $\alpha,K_0$ and $\cN$.
To avoid the logarithmic singularity of the free Green function at zero wavenumber in two dimensions, we continue products of interior solutions with prescribed values at zero.

\subsection{Entire solutions and their approximation}

\begin{lemma}\label{lem:entire}
Let $n\in\cN$ and let $H\in L^2(B_7)$ be harmonic in $B_7$.
There is an entire $H^2(B_6)$-valued function $U$ satisfying
\begin{align}
       (-\Delta-z^2 n)U(z)&=0\quad\text{in } B_6,\qquad U(0)=H,\label{eq:entire}\\
       \|U(z)\|_{H^2(B_6)}&\le C(1+|z|)^3 e^{T|\im z|}
                               \|H\|_{L^2(B_7)},\qquad z\in\C .\label{eq:type}
\end{align}
The constants $T$ and $C$ are independent of $n$ and $H$.
\end{lemma}
\begin{proof}
Write $D=B_7$, $\mathcal H_n=L^2(D,n\dd x)$ and $P=-n^{-1}\Delta$.
For every $v\in C_c^\infty(D)$ and $\omega\in\R$ we have
\begin{equation}\label{eq:testres}
 \|\nabla v\|_2+(1+|\omega|)\|v\|_{\mathcal H_n}
          \le C\|(P-\omega^2)v\|_{\mathcal H_n}.
\end{equation}
For small $|\omega|$ this follows by integration by parts and Poincar\'e's inequality.
For $|\omega|$ bounded away from zero, extend $v$ by zero and apply \eqref{eq:cut} to the identity $v=R_n(|\omega|)n(P-\omega^2)v$.
The gradient estimate follows by taking the inner product of $(P-\omega^2)v$ with $v$.

For smooth $\phi$ on $-T\le t\le0$ with compact spatial support in $D$ and unrestricted endpoint values, put $F=\phi_{tt}+P\phi$ and
\begin{equation*}
 E(t)^2=\|\phi_t(t)\|_{\mathcal H_n}^2+\|\nabla\phi(t)\|_2^2,\qquad
 Y=\|F\|_{L^2((-T,0),\mathcal H_n)}.
\end{equation*}
Take $\chi\in C_c^\infty((-1,0))$ equal to one on $(-2/3,-1/3)$.
The wave operator applied to $\chi(t/T)\phi$ adds the terms $2T^{-1}\chi'(t/T)\phi_t$ and $T^{-2}\chi''(t/T)\phi$ to $\chi(t/T)F$.
By \eqref{eq:testres} in the time Fourier variable, Plancherel's identity and the energy bound $|E(t)-E(0)|\le\sqrt T\,Y$, we obtain for $T\ge1$
\begin{align*}
 \|E\|_{L^2(-2T/3,-T/3)}&\le C\big(Y+T^{-1}\|E\|_{L^2(-T,0)}\big),\\
 \sqrt T\,E(0)&\le C\big(TY+T^{-1/2}E(0)\big).
\end{align*}
Fixing $T$ sufficiently large gives $E(0)\le C_TY$.

Thus the map $F\mapsto\int_D n H\phi_t(0)\dd x$ is a well-defined bounded linear functional on the range of the wave operator on the test functions.
By the Hahn--Banach and Riesz representation theorems, there is a $p\in L^2((-T,0),\mathcal H_n)$ with $\|p\|\le C_T\|H\|_{\mathcal H_n}$ such that
\begin{equation*}
 \int_{-T}^0\int_D n p\,(\phi_{tt}+P\phi)\dd x\dd t
                =\int_D n H\phi_t(0)\dd x .
\end{equation*}
We have written the duality pairing in bilinear form.
Setting $\phi=e^{\ii zt}\psi(x)$ with $\psi\in C_c^\infty(D)$ gives
\begin{equation*}
  (-\Delta-z^2n)V(z)=\ii z nH,\qquad
  V(z)=\int_{-T}^0 e^{\ii zt}p(t)\dd t .
\end{equation*}
Since $\Delta H=0$, the function $U(z)=H-\ii z V(z)$ solves \eqref{eq:entire}.
Both $U$ and $\Delta U=-z^2 nU$ are entire with values in $L^2(D)$.
Applying the interior elliptic estimate to the Taylor series gives holomorphy in $H^2(B_6)$ and the bound \eqref{eq:type}.
\end{proof}

We next estimate the cost of approximating $U(k)$ by superpositions of total fields.

\begin{lemma}\label{lem:graf}
Let $U$ be as in Lemma~\ref{lem:entire}.
For $k\in[\alpha K,K]$ and any integer $N\ge\max(1,16K)$ there exists $g\in L^2(\ang)$ such that
\begin{align}
   \|g\|_{L^2(\ang)} &\le C e^{C P_K(N)}\|H\|_{L^2(B_7)},\label{eq:cost}\\
   \|U(k)-\V_n(k)g\|_{H^2(B_{17/16})}
             &\le C e^{-cN}\|H\|_{L^2(B_7)} .\label{eq:approxU}
\end{align}
\end{lemma}
\begin{proof}
Choose $\rho\in C_c^\infty(B_5)$ equal to one on $B_4$.
The function $S=-2\nabla\rho\cdot\nabla U(k)-(\Delta\rho)U(k)$ satisfies $\|S\|_2\le C(1+k)^3\|H\|_{L^2(B_7)}$ and $\rho U(k)=R_n(k)S$.
Put $v=R_1(k)S$.
The resolvent identity gives
\begin{equation}\label{eq:factor}
  \rho U(k)=\big(I+k^2 R_n(k)(n-1)\big)v .
\end{equation}
The same factor maps incident waves to total fields.
For $|x|\le9/8$, $4\le|y|\le5$ and $j>N$, \eqref{eq:bessel} with $t_*=4\alpha K_0$ bounds the product in \eqref{eq:graf} by
\begin{equation*}
   C\left(e|x|\left(\frac{k}{2j}+\frac{1}{|y|}\right)\right)^j
                \le C q^j,\qquad
       q=\frac{9e}{8}\left(\frac1{32}+\frac14\right)<1 .
\end{equation*}

Truncating \eqref{eq:graf} at $|j|\le N$ and integrating against $S(y)$ gives $\V_1(k)g$ by \eqref{eq:jacobi}.
By Parseval's identity and \eqref{eq:bessel},
\begin{align*}
 \|g\|_2 &\le C(2N+1)^{1/2}(1+N/(2\alpha K))^N\|S\|_2,\\
 \|v-\V_1(k)g\|_{L^2(B_{9/8})}&\le C q^N\|S\|_2 .
\end{align*}
The first inequality yields \eqref{eq:cost}.
By \eqref{eq:factor} and \eqref{eq:cut}, the error for the total fields in $L^2(B_{9/8})$ is at most $C(1+k)q^N\|S\|_2$.
The difference satisfies the homogeneous equation there, so the interior $H^2$ estimate introduces a factor $C(1+k)^2$.
Since $N\ge16K$, the exponential decay absorbs these powers of $k$ and gives \eqref{eq:approxU}.
\end{proof}

\subsection{Estimates for the Fourier transform}

We use the unitary Fourier transform $\widehat v(\xi)=(2\pi)^{-1}\int_{\R^2}e^{-\ii x\cdot\xi}v(x)\dd x$ and the corresponding Sobolev norms.
For $r=1/4,1/2$ and $R>0$ write
\begin{equation*}
  X_r(R)=\left(\int_{|\xi|\le R}
               (1+|\xi|^2)^r|\widehat{n_1-n_2}(\xi)|^2\dd\xi\right)^{1/2}.
\end{equation*}

\begin{proposition}\label{prop:fourierball}
There exist $C_0,C,c>0$ such that for every integer $N\ge C_0 K$,
\begin{equation}\label{eq:fourierball}
 X_{1/2}(cN)\le C\left(e^{C P_K(N)}\delta_E
                              +e^{-cN}\|n_1-n_2\|_{H^{-1/2}}\right).
\end{equation}
\end{proposition}
\begin{proof}
Fix $\xi\in\R^2$ and put $w=x_1+\ii x_2$, $\zeta=\xi_1+\ii\xi_2$.
Apply Lemma~\ref{lem:entire} to $n_1,n_2$ with the harmonic functions
\begin{equation*}
 H_1=e^{-\ii\overline\zeta w/2},\qquad
 H_2=e^{-\ii\zeta\overline w/2}.
\end{equation*}
Since $H_1H_2=e^{-\ii x\cdot\xi}$, the entire function
\begin{equation*}
 F_\xi(z)=\int_{B_1}(n_1-n_2)U_1(z)U_2(z)\dd x
\end{equation*}
satisfies $F_\xi(0)=2\pi\widehat{n_1-n_2}(\xi)$.
Put $Y=\|n_1-n_2\|_{H^{-1/2}}$.
The product of the two $L^2(B_7)$ norms of $H_j$ is at most $C e^{7|\xi|}$.
In the pairing with $n_1-n_2$, insert a cutoff supported in $B_{17/16}$ and equal to one near $\overline B_1$.
The algebra property of $H^2$ and \eqref{eq:type} give
\begin{equation}\label{eq:circle}
             \max_{|z|=N}|F_\xi(z)|\le C e^{7|\xi|+C N}Y .
\end{equation}
For $k\in E$, apply Lemma~\ref{lem:graf} to each solution with angular cutoff $M\ge\max(1,16K)$.
By \eqref{eq:type} and \eqref{eq:approxU}, each approximant has local $H^2$ norm at most $C(1+k)^3\|H_j\|_{L^2(B_7)}$.
Replacing the two factors successively thus gives an exponentially small error in $M$ after absorbing the polynomial in $k$.
Using \eqref{eq:dataHS} with lower cutoff $\alpha K_0$ and \eqref{eq:cost} for the product of the two approximants, we obtain
\begin{equation}\label{eq:realband}
 |F_\xi(k)|\le C e^{7|\xi|}
       \left(e^{C P_K(M)}e(k)+e^{-c_1 M}Y\right).
\end{equation}

To interpolate $F_\xi$ at zero, divide $E$ into $2(N+1)$ equal intervals of length $\rho$.
In each odd-numbered interval, the mean value bound gives a point $k_j$, $0\le j\le N$, with $e(k_j)\le2(N+1)\delta_E$.
Then $|k_j-k_l|\ge\rho|j-l|$, so the sum of the absolute Lagrange weights at zero is at most
\begin{equation*}
 \left(\frac K\rho\right)^N\sum_{j=0}^N\frac{1}{j!(N-j)!}
                    =\left(\frac{2K}\rho\right)^N\frac1{N!}
                    \le e^{C_\alpha N}.
\end{equation*}
With $\omega(z)=\prod_{j=0}^N(z-k_j)$, the interpolation remainder at zero satisfies, by \eqref{eq:circle},
\begin{equation*}
 \left|\frac{1}{2\pi\ii}\int_{|z|=N}
       \frac{\omega(0)F_\xi(z)}{z\omega(z)}\dd z\right|
 \le C e^{7|\xi|+C N}\left(\frac K{N-K}\right)^{N+1}Y
 \le C e^{7|\xi|-N}Y .
\end{equation*}
Here we take $C_0\ge\max(16,K_0^{-1})$ so large that $\log(C_0-1)>C+1$.
Choose $M=\lceil AN\rceil$ with $A\ge1$ so large that $c_1 A>C_\alpha+1$.
Then $e^{C_\alpha N-c_1 M}\le e^{-N}$, and $P_K(M)\le C_A P_K(N)$ allows us to absorb $2(N+1)$ into the exponential multiplying $\delta_E$.
Interpolation and \eqref{eq:realband} yield
\begin{equation*}
  |\widehat{n_1-n_2}(\xi)|\le C e^{7|\xi|}
           \left(e^{C P_K(N)}\delta_E+e^{-N}Y\right).
\end{equation*}
Integrate over $|\xi|\le cN$ with $7c<1/2$.
The Sobolev weight and the volume cost only a polynomial in $N$, which is absorbed by increasing $C$ and decreasing $c$.
\end{proof}

\begin{corollary}\label{cor:small}
Let $\delta_E\le\delta$ and $Q=\mathcal Q(K,\log(e+1/\delta))$.
There are $B>1$ and $c,c'>0$ such that
\begin{equation*}
               X_{1/2}(2cQ)\le C e^{-c'Q}\qquad\text{if }Q\ge BK .
\end{equation*}
\end{corollary}
\begin{proof}
Let $L=\log(e+1/\delta)$ and $N=\lfloor\gamma(Q-K)\rfloor$.
First choose $\gamma\in(0,1)$ sufficiently small and then $B$ sufficiently large so that $N\ge C_0 K$, $N\sim Q$ and $\delta\le2e^{-L}$.
Since $N\le L$, we have $P_K(N)\le\gamma(Q-K)\log(e+L/K)=\gamma L$.
Thus $CP_K(N)\le L/2$ in \eqref{eq:fourierball}, and the uniform bound on $\|n_1-n_2\|_{H^{-1/2}}$ gives the result after decreasing $c$.
\end{proof}

When $Q$ is comparable to $K$, we recover the spatial frequencies up to a fixed multiple of $K$ directly from the measured fields.

\section{Increasing stability for nontrapping metrics}\label{sec:recovery}

\subsection{A frequency-localized estimate}

We first estimate the Fourier transform of $n_1-n_2$ on an annulus from measurements at comparable wavenumbers.
Let $D=-\ii\nabla$ and take a smooth radial function $\ell$ supported in $1/2<|\xi|<4$ and equal to one on $1\le|\xi|\le2$.

\begin{proposition}\label{prop:block}
There exist $0<a_*<b_*<\infty$ and $h_*,C_1>0$ such that for all $n_1,n_2\in\cN$ and $0<h<h_*$,
\begin{equation}\label{eq:block}
 \begin{aligned}
 \|\ell(hD)(n_1-n_2)\|_2
 &\le C h^{1/2}\left(h\int_{a_*/h}^{b_*/h}e(k)^2\dd k\right)^{1/2}\\
 &\quad + C h^{1/2}\left(X_{1/4}(C_1/h)+\|n_1-n_2\|_{H^{-1/2}}\right).
 \end{aligned}
\end{equation}
\end{proposition}

The factor $h^{1/2}$ permits summation over dyadic annuli.
We derive it from a product of spectral densities for the smoothed media, using \eqref{eq:separation} to eliminate the long-time terms.

\subsection{Approximation and propagation}

Set $\rho=39/40$, $\mu=5\rho/2-2=7/16$ and $m_i=\varphi_{h^\rho}*n_i$, where $\varphi_r(x)=r^{-2}\varphi(x/r)$.
A linear combination of two dilates of a radial mollifier gives a real $\varphi\in C_c^\infty(B_1)$ with integral one and vanishing moments of orders one and two.
For small $h$, the $m_i$ have a common positive lower bound and satisfy, for each fixed $0<\alpha<1/2$,
\begin{equation}\label{eq:smoothing}
 \|m_i\|_{C^{1,\alpha}}\le C,\qquad
 \|\nabla^j m_i\|_\infty\le C_j h^{-\rho(j-1)}
                   \quad (j\ge1).
\end{equation}
For $q_i=m_i-n_i$, Taylor's formula and Plancherel's identity give
\begin{align}
 \|q_i\|_\infty&\le C h^{2\rho}
                 &&\text{under the } C^{1,1}\text{ bound},\label{eq:qinf}\\
 \|q_i\|_2&\le C h^{5\rho/2}
                 &&\text{under the } H^{5/2}\text{ bound},\label{eq:qL2}
\end{align}
respectively, since $|1-2\pi\widehat\varphi(h^\rho\xi)|\le C\min(1,h^{3\rho}|\xi|^3)$.
For a smooth positive coefficient $m$ satisfying \eqref{eq:smoothing} with a uniform positive lower bound, set
\begin{equation*}
    P=-h^2m^{-1/2}\Delta m^{-1/2},\qquad
    p(x,\xi)=|\xi|^2/m(x),\qquad U(t)=e^{-\ii tP/h}.
\end{equation*}
On $L^2(\R^2,\dd x)$, the self-adjoint operator $P$ is unitarily equivalent to $-h^2\Delta_{m\dd x^2}$.
Let $\Phi^t$ denote the Hamilton flow of $p$ and $\Op_h$ the left semiclassical quantization.
The phase space cutoffs have compact momentum support and uniformly bounded derivatives in the original variables.
We restrict their kernels to fixed neighborhoods of the diagonal modulo $\sm$, which denotes rapid decay with all fixed derivatives on compact sets.

\begin{lemma}\label{lem:prop}
Let $\chi\in C_c^\infty((0,\infty))$.
For bounded $t$ the kernel of $U(t)\chi(P)$ is $O(h^{-2})$.
With cutoffs at both ends in fixed compact spatial regions it is $\sm$ if $\Phi^t$ maps the input support a fixed positive distance from the output support on the energy region $\supp\chi$.
We allow spatial cutoffs alone at either end and require separation on small fixed enlargements of the supports and energy region.
These bounds are uniform under \eqref{eq:smoothing} with a common positive lower bound provided each limiting Hamilton field has unique trajectories at positive energies.
\end{lemma}

\begin{proof}
On bounded momentum sets we use symbols satisfying
\begin{equation}\label{eq:symboltype}
 |\pa_x^\alpha\pa_\xi^\beta a|\le C_{\alpha\beta}h^{-\rho|\alpha|}.
\end{equation}
The unitary dilation $x=h^\rho X$ gives symbols with bounded derivatives and semiclassical parameter $\widetilde h=h^{1-\rho}$.
The composition formula, $L^2$ boundedness and the sharp G\aa rding inequality therefore apply~\cite[Chapter~4]{Z}.
In particular, symbols with separated supports compose to $\sm$.
We write $H_h^s$ for the Sobolev space with Fourier weight $\langle h\xi\rangle^s$.
Uniform ellipticity in the dilated variables gives $\|(1+P)^{s/2}v\|_2\sim\|v\|_{H_h^s}$ for even integers $s\ge0$, and for negative even integers by duality.

After dilation the resolvent construction gives $(P-z)B_N=\Id+\widetilde h^N R_N$, where $R_N$ has order $-N$ and its seminorms grow at most polynomially in $|\im z|^{-1}$ for bounded nonreal $z$.
For $N\ge2s$, graph norm equivalence and the spectral theorem give the same dependence for $(P-z)^{-1}R_N:H_h^{-s}\to H_h^s$.
Integration against an almost analytic extension of $\chi$~\cite[Chapter~14]{Z} gives principal symbol $\chi(p)$ and subsequent terms involving derivatives of $\chi$ at $p$.
Thus $\chi(P)$ is negligible outside any fixed enlargement of the energy support.

For a fixed phase space cutoff with symbol $a$, the uniform bound on $\nabla m$ yields
\begin{equation}\label{eq:comm}
 \frac{\ii}{h}[P,\Op_h(a)]
       =\Op_h(H_pa)+O_{L^2\to L^2}(h^{1-\rho}).
\end{equation}
Indeed the term with $l\ge2$ position derivatives of $p$ in the right product costs $h^{(l-1)(1-\rho)}$ after division by $h$, and the left product terminates at order two.
The lower order terms contain $h\nabla m$, $h^2\nabla^2 m$ or $h^2(\nabla m)^2$, so \eqref{eq:smoothing} gives the same bound for their commutators in the seminorms of \eqref{eq:symboltype}.
Expansion to arbitrary order localizes the error on both sides to any slightly larger support of $a$ modulo $\sm$.

To localize the propagation in space, we use Fourier inversion in $\lambda$ to write
\begin{equation*}
 U(t)\chi(P)=\int_\R F_t(s)\cos(s\sqrt P/h)\dd s,\qquad
 F_t(s)=\frac1{2\pi h}\int_\R
    e^{-\ii(t\lambda^2+s\lambda)/h}\chi(\lambda^2)\dd\lambda .
\end{equation*}
For $|s|\ge C$ the phase derivative in $\lambda$ has modulus at least $|s|/2$, giving $O_M(h^M|s|^{-M})$ for $F_t$ and each fixed derivative.
The wave speed is bounded by $(\inf m)^{-1/2}$.
For $|x-y|=R$ large, finite propagation therefore allows a cutoff to $|s|\ge cR$, equal to one for $|s|\ge2cR$ with $c$ small.
Integrating by parts in $s$ yields a multiplier of $\sqrt P$ bounded by $C_{M,L}h^M R^{-M}\langle\lambda\rangle^{-L}$ for all $M,L$.
Elliptic estimates give the same rapid decay of the kernel and its derivatives, also with polynomial spatial weights.

By \eqref{eq:smoothing} we may pass to a subsequence with $t$ convergent and $m$ convergent in $C^1$ on compact sets.
Let $Y$ be the limiting Hamilton field and $\omega_0$ its modulus of continuity.
For $t\ge0$ divide $[0,t]$ into $L=\max(1,\lceil t/d\rceil)$ equal intervals of length $d'\le d$.
Let $A$ be the input cutoff and choose a smooth cutoff $\psi$ supported in the prescribed energy enlargement and equal to one near $\supp\chi$.
By the exterior estimate, a fixed spatial cutoff $\gamma$ gives
\begin{equation*}
 U(ld')\chi(P)A=\psi(P)\gamma U(ld')\chi(P)A+\sm,\qquad 0\le l\le L .
\end{equation*}
Insert $\psi(P)\gamma$ in decreasing order of $l$ so that each insertion acts on the full evolution from the input.
By spectral localization, $\psi(P)\gamma=\sum_\alpha\psi(P)\Op_h(b_\alpha)+\sm$, where the $b_\alpha$ sum to $\gamma$ near the energy region and are supported in phase space boxes of diameter at most $d^2$.
For fixed $d$ only finitely many boxes are needed, with the first and last restricted by the endpoint cutoffs.

To bound transport on one piece, let $z'$ be the target center and $V=Y(z')$.
Within $Cd$ of $z'$ we have $|H_p-V|\le\epsilon=\omega_0(Cd)+d$ for small $h$.
Set
\begin{equation*}
 R_j(s)=r_j+3\epsilon(d'-s),\qquad
 q_j(s,z)=\frac{|z-z'-(s-d')V|}{R_j(s)} .
\end{equation*}
Fix $N+1$ increasing radii $r_j\in(2d^2,4d^2)$ with minimum gap $g>0$.
Take $A_j(s)=\Op_h(a_j)$ with $a_j$ a smooth nonincreasing function of $q_j$, equal to one for $q_j\le1-\theta$ and zero for $q_j\ge1$.
Choose $0<\theta<\min(1/2,g/(2r_{N+1}+6\epsilon d))$.
Then $a_{j+1}=1$ near $\supp a_j$, and on the transition region $(\pa_s+H_p)q_j\ge(3q_j-1)\epsilon/R_j(s)>0$.
Thus for a spectrally localized input $v$,
\begin{equation}\label{eq:tube}
 \frac{\dd}{\dd s}\|A_j(s)U(s)v\|_2^2
  \le C_j h^{1-\rho}\|A_{j+1}(s)U(s)v\|_2^2+\sm\|v\|_2^2 .
\end{equation}
Indeed, by \eqref{eq:comm} the derivative of the squared norm has principal symbol $(\pa_s+H_p)a_j^2\le0$.
Localizing on both sides by $A_{j+1}$ and applying the sharp G\aa rding inequality in the dilated variables gives \eqref{eq:tube}.

Take $v=\psi(P)\Op_h(b_\alpha)u$ with input box centered at $z$.
If $|z-z'+d'V|>6d^2+3\epsilon d$, the largest initial cutoff is separated from the input box by at least $d^2$.
Thus all the initial terms in \eqref{eq:tube} are negligible, with this separation independent of $N$.
At time $d'$ the smallest cutoff equals one near the target box.
Iterating \eqref{eq:tube} and using unitarity gives an operator norm bound of $C_{d,N}h^{N(1-\rho)/2}$ between these boxes.
The largest initial radius is at most $4d^2+3\epsilon d$, independently of $N$.
Hence the centers of any pair of boxes that we retain satisfy
\begin{equation}\label{eq:polygon}
          z'=z+d'Y(z)+O(d^2+d\,\omega_0(Cd)).
\end{equation}
If $t\to0$, then $L=1$ eventually for fixed $d$, and \eqref{eq:polygon} excludes separated endpoints as $d\to0$.
Otherwise $d/2\le d'\le d$ for small $d$.
If chains existed for arbitrarily small $d$, the accumulated error $O(d+\omega_0(Cd))$ and equicontinuity of the polygonal interpolants would give a limiting trajectory joining the enlarged closed supports.
Uniqueness and convergence of the flows contradict separation.
We can thus fix $d$ independently of $N$ so that no such chain exists.
Choosing $N>2M/(1-\rho)$ then gives $O(h^M)$ in operator norm for any $M>0$ after finite summation.
For $t<0$ we reverse the field.
Uniqueness for our metrics follows from Lemma~\ref{lem:convex}, also after fixed translations and dilations, and is immediate for constant limits.

Finally $U(t)\chi(P)$ maps $H_h^{-2s}$ to $H_h^{2s}$ uniformly for every positive integer $s$ by the spectral theorem and ellipticity.
Since $\|\delta_x\|_{H_h^{-s}}\le C_s h^{-1}$ for $s>1$, this gives the general kernel bound.
For separated cutoffs, interpolation with the $L^2$ estimate gives $\sm$ from $H_h^{-s}$ to $H_h^s$.
Increasing $s$ gives the same decay for any fixed number of kernel derivatives.
\end{proof}

For $m=m_i$, fix source and observation disks and a real $\chi\in C_c^\infty((0,\infty))$.
Write $S(E)$ for the density of the spectral resolution of $P$ at $E>0$.
By Stone's formula and \eqref{eq:jump},
\begin{equation}\label{eq:density}
 S(E)=\frac{1}{4\pi h^2} V_m(k)V_m(k)^*,\qquad
 V_m(k)=\sqrt m\,\V_m(k),\quad k=\sqrt E/h.
\end{equation}

\begin{lemma}\label{lem:time}
For this family there is a real even $\omega\in C_c^\infty(\R)$, equal to one on a sufficiently large fixed interval about zero, such that locally
\begin{equation}\label{eq:time}
 \chi(E)S(E)=\frac1{2\pi h}\int_{\R}
       e^{\ii tE/h}\omega(t) U(t)\chi(P)\dd t+\sm .
\end{equation}
The estimate holds for $E$ in a compact positive neighborhood of $\supp\chi$.
Outside that neighborhood the integral is $O_M(h^M(1+|E|)^{-M})$ for all $M>0$.
\end{lemma}
\begin{proof}
By uniform escape choose $T$ so large that all trajectories from the source disk in the energy support lie well beyond the observation disk and $B_2$ for $|t|\ge T$.
Take $\omega=1$ on $[-T,T]$ supported in $[-2T,2T]$.
Integration by parts gives
\begin{align*}
 J_\pm(E)&=\frac{\pm\ii}{h}\int_{\pm t>0}
      e^{\ii tE/h}\omega(t)U(t)\chi(P)\dd t,\\
 (P-E)J_\pm(E)&=\chi(P)\pm\int_{\pm t>0}
             e^{\ii tE/h}\omega'(t)U(t)\chi(P)\dd t .
\end{align*}
For compactly supported inputs, $J_\pm$ decay rapidly at infinity.
We may thus apply the outgoing and incoming resolvents, respectively.
By Lemma~\ref{lem:prop}, the source involving $\omega'$ at positive times is localized in a fixed exterior annulus with strictly outgoing momentum, up to negligible weighted errors.
The free outgoing resolvent applied to this source is negligible on the observation disk and on $\supp(m-1)$, since stationarity of the phase $\sqrt E|x-y|$ would require momentum pointing toward $x$.
For $L>1/2$ and bounded $x$,
\begin{equation*}
 \left\|\langle y\rangle^{-L}\frac{\ii}{4h^2}
 H_0^{(1)}(\sqrt E|x-y|/h)\right\|_{L^2_y}\le C_L h^{-3/2}
\end{equation*}
by the logarithmic and inverse square root estimates inside and outside $|x-y|=h$, respectively.
Thus weighted errors remain negligible.
The resolvent identity and \eqref{eq:cut} give the same estimate for $P$, and interior derivatives cost only powers of $h^{-1}$.
Negative times use the incoming resolvent.
Thus between the spatial cutoffs,
\begin{equation*}
 J_\pm(E)=(P-E\mp\ii0)^{-1}\chi(P)+\sm .
\end{equation*}
Subtraction and Stone's formula give \eqref{eq:time}.
Away from $\supp\chi$ the last assertion follows by integration by parts in $t$ in the spectral multiplier and ellipticity.
\end{proof}

\subsection{Products of spectral measures}

We use subscripts $i$ for operators associated with $m_i$.
For pairs $B=(B^{(1)},B^{(2)})$, $C=(C^{(1)},C^{(2)})$ of cutoffs with smooth compactly supported symbols $b_i,c_i$, set
\begin{equation}\label{eq:product}
 T_{B,C}(x,y)=h^2\int_0^\infty\chi(E)^2
        \prod_{i=1}^2 (B^{(i)} S_i(E) C^{(i)*})(x,y)\dd E .
\end{equation}
We also allow $C=I$, meaning that both input cutoffs are multiplication by a real $\lambda\in C_c^\infty(B_{3/2})$ equal to one near $\overline B_{5/4}$.
Write $T_B=T_{B,I}$ and $W_i(t)=B^{(i)}U_i(t)\chi(P_i)C^{(i)*}$.
Integrating in the common energy and applying Fourier inversion to \eqref{eq:time} give
\begin{equation}\label{eq:twotimes}
 T_{B,C}(x,y)=\frac{h}{2\pi}\int\omega(t)^2
        W_1(t,x,y)W_2(-t,x,y)\dd t+\sm .
\end{equation}
For output momenta in a fixed compact annulus, we assume that at a common point $x$ the supports of $b_1,b_2$ satisfy
\begin{equation}\label{eq:angle}
 \left|\frac{\xi_1}{|\xi_1|}+\frac{\xi_2}{|\xi_2|}\right|\ge c_1>0 .
\end{equation}
We denote by $T^0_{B,C}$ the integral in \eqref{eq:twotimes} with a smooth cutoff equal to one for $|t|\le\tau$ and zero for $|t|\ge2\tau$.
Set $T^1_{B,C}=T_{B,C}-T^0_{B,C}$.

\begin{lemma}\label{lem:short}
For $\tau$ sufficiently small the operator $T^0_{B,C}$ is bounded on $L^2$ uniformly in $h$.
For $C=I$ with spatial cutoff $\lambda$ on both factors, and $0<\nu<1$, we have
\begin{equation}\label{eq:short}
 T^0_{B,I}=\Op_h(a_B)\lambda^2+O_{L^2\to L^2}(h^\nu),
\end{equation}
where, with $p_1=p_1(x,\xi)$ and $p_2=p_2(x,\zeta-\xi)$,
\begin{equation}\label{eq:symbol}
 a_B(x,\zeta)=\frac{1}{(2\pi)^2}
 \int_{\R^2} b_1(x,\xi)b_2(x,\zeta-\xi)\chi(p_1)\chi(p_2)
                   \delta(p_1-p_2)\dd\xi .
\end{equation}
The symbol is supported in a fixed compact set.
All its momentum derivatives and their first position derivatives are bounded independently of $h$.
\end{lemma}

\begin{proof}
For $|t|\le2\tau$ we claim
\begin{equation}\label{eq:rapid}
 |W_1(t,x,y) W_2(-t,x,y)|
   \le C_M h^{-4}\left(1+\frac{|t|+|x-y|}{h}\right)^{-M}.
\end{equation}
Write $L=|t|+|x-y|$.
For $L\le h$ the assertion follows from Lemma~\ref{lem:prop}.
For $L>h$ use the coordinates $y+LX$, the time $t/L$ and the parameter $\epsilon=h/L$.
The rescaled coefficients satisfy \eqref{eq:smoothing} with $\epsilon$ in place of $h$, since $L^{j-\rho(j-1)}$ is bounded for $j\ge1$ on the fixed disks.
If $L\to0$, the rescaled coefficients have gradients of order $L$, so every limit is constant.
If $L$ tends to a positive number, any limit is a translate and dilate of a limiting medium.
In either case the limiting flow is unique.
The rescaled cutoffs have uniformly bounded derivatives.
We localize both ends of the kernels to small fixed neighborhoods of $0$ and $(x-y)/L$.

If both backward paths reached $y$ within $o(L)$, bounded acceleration would give
\begin{equation*}
        y=x-tv_1+O(t^2)+o(L)=x+tv_2+O(t^2)+o(L),
        \qquad v_i=2\xi_i/m_i(x).
\end{equation*}
The first equality implies $L\le C|t|+o(L)$.
Subtracting the two expressions for $y$ contradicts $|v_1+v_2|\ge c>0$ from \eqref{eq:angle} when $\tau$ is small.
This argument is uniform on small fixed enlargements.
For at least one factor, the transported supports are therefore separated in the rescaled variables.
Lemma~\ref{lem:prop} gives arbitrary powers of $\epsilon$ for that factor.
Since each kernel scales by $L^{-2}$, we obtain \eqref{eq:rapid}.
Integration in \eqref{eq:twotimes} with the short time cutoff gives $C_Mh^{-2}(1+|x-y|/h)^{-M}$ and Schur's test applies.

For $C=I$ factor out $\lambda^2$ on the right, set $t=hs$, $y=x-hz$ and freeze the coefficients at $x$ to obtain
\begin{align}
 h^2(B^{(i)}U_i(hs)\chi(P_i))(x,x-hz)
 &= w_i(s,x,z)+O\big(h(1+|s|)^2\big),\label{eq:freeze}\\
 w_i(s,x,z)&=\frac1{(2\pi)^2}\int
     e^{\ii z\cdot\xi-\ii s p_i(x,\xi)}
                   b_i(x,\xi)\chi(p_i(x,\xi))\dd\xi .\notag
\end{align}
In coordinates $x+hX$ write $P'$ for the rescaled operator and $P'_0=-m_i(x)^{-1}\Delta_X$ for its frozen part.
Applying the adjoint cutoff to $\delta_0$ gives a uniformly Schwartz function $v$ by Fourier inversion of $\overline{b_i(x,\xi)}$.
The principal coefficient varies by at most $Ch|X|$, while its derivatives of positive order and the lower order coefficients with their derivatives are $O(h)$ by \eqref{eq:smoothing}.
Fourier differentiation bounds the first moment of the free evolution by $C(1+|s|)$, giving $\|(P'-P'_0)e^{\ii s P'_0}v\|_{H^2}\le Ch(1+|s|)$.
Duhamel's formula and graph norm equivalence give an $H^2$ error of $Ch(1+|s|)^2$, preserved by Fourier inversion of $\chi$.
Evaluate at $X=-z$ and conjugate to obtain \eqref{eq:freeze}.

The frozen product $w_1(s,x,z)w_2(-s,x,z)$ decays rapidly in $|s|+|z|$ by integration by parts, since $z-sv_1$ and $z+sv_2$ cannot both be small relative to $|s|+|z|$.
For $0<b<(1-\nu)/5$, \eqref{eq:freeze} costs at most $Ch^{1-5b}$ in both Schur integrals over $|s|+|z|\le h^{-b}$.
Outside, the rapid decay and \eqref{eq:rapid} give arbitrary powers of $h$.
Integrating the leading term over all $s$ produces $2\pi\delta(p_1-p_2)$.
The substitution $\zeta=\xi_1+\xi_2$ now gives \eqref{eq:short} and \eqref{eq:symbol}.
Since $\nabla_\xi(p_1-p_2)=v_1+v_2$ is bounded away from zero, the implicit function theorem yields the symbol bounds.
\end{proof}

For any sufficiently small phase space cutoff $A$, the sets $\Phi^t(\supp A)$ and $\supp A$ are uniformly separated on the energy region for $\tau\le|t|\le2T$.
Otherwise compactness and convergence of the flows would give a periodic trajectory for a limiting metric.

\begin{lemma}\label{lem:smooth}
Let $0<a\le hk\le b<\infty$.
For a fixed observation disk and small $h$, both $\widetilde n=m_i$ and $\widetilde n=n_i$ satisfy
\begin{equation}\label{eq:row}
 \sup_x\int_{\ang}|u_{\widetilde n}(x,k,d)|^2\dd\sigma(d)\le C.
\end{equation}
\end{lemma}
\begin{proof}
Take $m=m_i$ and a real $\chi$ equal to one near $[a^2,b^2]$.
For a cutoff $A$ as above put $W(t)=AU(t)\chi(P)A^*$.
Since $W(-t)=W(t)^*$, the left side of \eqref{eq:rapid} on the diagonal is $|W(t,x,x)|^2$ when both factors are localized by $A$.
The output directions lie in the same small cone and satisfy \eqref{eq:angle}.
For $\tau\le|t|\le2T$, the preceding separation allows us to apply Lemma~\ref{lem:prop}.
Thus for every $M$,
\begin{equation*}
   |W(t,x,x)|\le C_M h^{-2}(1+|t|/h)^{-M},\qquad |t|\le2T .
\end{equation*}
Integration in \eqref{eq:time} gives $(A S(E)A^*)(x,x)\le Ch^{-2}$, which bounds the row norms of $A V_m$ by \eqref{eq:density}.
Sum over a finite partition on the disk and energy support.
The complementary cutoff contributes $\sm$ by spectral localization and \eqref{eq:time}.

For $\Delta_i=\V_{n_i}-\V_{m_i}=-k^2R_{n_i}(k)q_i\V_{m_i}$, we obtain on fixed disks
\begin{equation}\label{eq:fieldsmooth}
 \|q_i\V_{m_i}\|_{\op}\le Ch^{2+\mu},\qquad
 \|\Delta_i\|_{L^2(\ang)\to H_h^2}\le Ch^{1+\mu}.
\end{equation}
Indeed the first bound follows from \eqref{eq:qinf} and \eqref{eq:cut} since $2\rho+1/2>2+\mu$, or from \eqref{eq:qL2} and the row bound for $m_i$.
Apply \eqref{eq:cut} and the interior estimate for the difference on a slightly larger disk to get the second.
Scaled Sobolev embedding gives $\|\Delta_i\|_{L^2(\ang)\to L^\infty}\le Ch^\mu$, proving \eqref{eq:row} for $n_i$.
\end{proof}

Fix $I_0=[a^2,b^2]\Subset(0,\infty)$ containing $\supp\chi$ in its interior.
For a pair $B$, including $B=I$, define $M_B:L^2(\R^2)\to L^2(I_0\times\ang\times\ang)$ by
\begin{equation*}
 (M_B g)(E,d_1,d_2)=
 \int g(x)\overline{(B^{(1)}V_{m_1})(x,d_1)(B^{(2)}V_{m_2})(x,d_2)}
       \dd x,\qquad k=\sqrt E/h .
\end{equation*}
The measure in the range is $\dd E\dd\sigma(d_1)\dd\sigma(d_2)$.
For fixed $h$ these operators are bounded by the spatial cutoffs and \eqref{eq:row}.
By \eqref{eq:density} and \eqref{eq:product},
\begin{equation}\label{eq:gram}
           T_{B,C}=(4\pi h)^{-2} M_B^*\chi^2 M_C .
\end{equation}
\begin{lemma}\label{lem:gram}
Suppose that \eqref{eq:angle} holds and the individual phase space supports of $B^{(i)}$ are sufficiently small.
Then $\|\chi M_B\|\le Ch$.
If the same conditions hold for $C$,
\begin{equation}\label{eq:cross}
           \|T_{B,C}\|+\|T^1_{B,C}\|\le C
\end{equation}
as operators on $L^2$.
\end{lemma}
\begin{proof}
For $T_{B,B}$, choose $\tau$ by \eqref{eq:angle}.
Nontrapping and Lemma~\ref{lem:prop} make the long-time contribution negligible.
Lemma~\ref{lem:short} and \eqref{eq:gram} now give $\|\chi M_B\|\le Ch$.
Applying the same argument to $C$, with its own time cutoff if necessary, bounds $T_{B,C}$ by \eqref{eq:gram}.
Subtracting $T^0_{B,C}$ gives \eqref{eq:cross}.
\end{proof}

We next estimate the error in replacing the total fields by those for the smoothed media.
For real $v\in H^{1/4}$ supported in $\overline B_{5/4}$, let
\begin{equation}\label{eq:dv}
   e_v(k)=k^{3/2}\|\V_{n_1}^{\mathsf T}v\V_{n_2}\|_{\HS},
       \qquad d_v(h)^2=h\int_{a/h}^{b/h}e_v(k)^2\dd k.
\end{equation}
In particular, \eqref{eq:dataHS} gives $e_{n_1-n_2}(k)\le C e(k)$.

\begin{lemma}\label{lem:measured}
Fix $n$ in the $C^1$ closure of $\cN$ and a phase point $(x_0,\xi_0)$ with $\xi_0\ne0$.
Suppose $n_1,n_2$ are sufficiently close to $n$ in $C^1$ and the two symbols of $B$ are supported in a sufficiently small neighborhood of $(x_0,\xi_0)$.
Then for $F=v/\sqrt{m_1m_2}$ we have
\begin{equation}\label{eq:test}
 \|T_B F\|_2\le C h^{1/2}\big(d_v(h)+\|v\|_{H^{1/4}}\big).
\end{equation}
The neighborhoods may be chosen with uniform radii on compact sets of such phase points.
\end{lemma}
\begin{proof}
Write $\V_i=\V_{m_i}(k)$ and $k=\sqrt E/h$.
For $g$ supported in $B_2$, \eqref{eq:row} gives $\|g\V_i\|_{\HS}\le C\|g\|_2$.
By \eqref{eq:gram}, $T_B F$ is the image of the conjugate of $\V_1^{\mathsf T}v\V_2$ under $(4\pi h)^{-2}M_B^*\chi^2$.
By Lemma~\ref{lem:gram}, this operator has norm at most $Ch^{-1}$ from $L^2(I_0,\HS)$ to $L^2$.
For the original fields the change of variables $E=h^2k^2$ gives $\|\V_{n_1}^{\mathsf T}v\V_{n_2}\|_{L^2(I_0,\HS)}\le Ch^{3/2}d_v(h)$.
It remains to bound the errors in the two factors.

Under the $H^{5/2}$ bound, \eqref{eq:qL2}, \eqref{eq:cut} and \eqref{eq:row} give $\|\Delta_i\|_{\HS}\le C h^{-1}\|q_i\|_2 \le Ch^{1+\mu}$.
For either field, interpolation between \eqref{eq:cut} and \eqref{eq:row} gives an $L^2\to L^8$ bound of $Ch^{1/8}$.
Since $H^{1/4}\subset L^{8/3}$, we have
\begin{equation*}
 \|\Delta_1^{\mathsf T} v\V_2\|_{\HS}
 \le \|\Delta_1\|_{\HS}\|v\V_2\|_{\op}
 \le C h^{1+\mu+1/8}\|v\|_{H^{1/4}},
\end{equation*}
which suffices as $\mu+1/8>1/2$.
The product of the two changes costs at most $Ch^{1+2\mu}\|v\|_2$ by \eqref{eq:fieldsmooth} and $\|v\Delta_i\|_{\HS}\le Ch^\mu\|v\|_2$.

For a $C^{1,1}$ coefficient, say $n_1$, put $D_1=-k^2R_{m_1}(k)q_1\V_1$.
By \eqref{eq:qinf}, \eqref{eq:cut} and \eqref{eq:fieldsmooth}, $\Delta_1-D_1=-k^2R_{m_1}(k)q_1\Delta_1$ has operator norm at most $Ch^{1+2\mu}$ from $L^2(\ang)$ to $L^2(B_2)$.
Since $\|v\V_2\|_{\HS}\le C\|v\|_2$, it remains to treat $D_1^{\mathsf T}v\V_2$.
Choose a real even $\beta\in C_c^\infty(B_2)$ equal to one on $B_1$ and a real $\theta\in C_c^\infty(B_2)$ equal to one on $B_{3/2}$.
For fixed small $\varepsilon>0$ and $g$ supported in $B_{3/2}$ put $g^L=\theta\beta(hD/\varepsilon)g$ and $g^H=g-g^L$.
Since $\|D_1\|_{\op}\le Ch^{1+\mu}$ and $\|v^H\|_2\le C_\varepsilon h^{1/4}\|v\|_{H^{1/4}}$, the term with $v^H$ costs $C_\varepsilon h^{1+\mu+1/4} \|v\|_{H^{1/4}}$ in Hilbert--Schmidt norm.
Taylor's formula for the even multiplier gives $\|q_1^H\|_\infty\le C_\varepsilon h^2$ since $q_1$ is uniformly $C^{1,1}$ and $\theta=1$ on its support.
Hence by \eqref{eq:cut},
\begin{equation*}
  \|k^2 R_{m_1}(k)q_1^H\V_1\|_{\op}\,
  \|v^L\V_2\|_{\HS}\le C_\varepsilon h^{3/2}\|v\|_2.
\end{equation*}

For $q_1^L$ and $v^L$ use
\begin{equation*}
       k^2 R_{m_1}(k)=E m_1^{-1/2}
           (P_1-E-\ii0)^{-1}m_1^{-1/2}.
\end{equation*}
Let $J_1(E)$ be $J_+(E)$ for $P_1$ with spectral cutoff $\vartheta=1$ near $I_0$.
By the one-sided formula in the proof of Lemma~\ref{lem:time}, the resolvent differs from $J_1(E)$ by the bounded multiplier $(1-\vartheta(s))/(s-E)$ up to a negligible error.
Thus replacing the resolvent by $J_1(E)$ costs at most $Ch^{2+\mu}$ in field operator norm by \eqref{eq:cut} and $\|q_1^L\|_\infty\le Ch^{2\rho}$.
Applying $(4\pi h)^{-2}M_B^*\chi^2$ and integrating over angles by \eqref{eq:density} gives the integrand
\begin{equation*}
 -Eh^2\chi(E)^2\int \big(B^{(1)}S_1(E)(q_1^L/m_1)J_1(E)^*\big)(x,y)
      \big(B^{(2)}S_2(E)\big)(x,y)
                 \frac{v^L(y)}{\sqrt{m_1(y)m_2(y)}}\dd y .
\end{equation*}
Insert \eqref{eq:time} and the finite time representation of $J_1^*$.
Let $a_h=\theta/m_1$ or $\theta/\sqrt{m_1m_2}$.
For any fixed $\delta_0>0$ and integer $N>2$, integration by parts and \eqref{eq:smoothing} give
\begin{equation*}
 |\widehat a_h(\xi)|\le C_N h^{-\rho N}(1+|\xi|)^{-N},\qquad
 \int_{|\xi|\ge\delta_0/h}|\widehat a_h(\xi)|\dd\xi
       \le C_{N,\delta_0}h^{N(1-\rho)-2}.
\end{equation*}
For $g=q_1,v$, the Fourier transform of $\beta(hD/\varepsilon)g$ is supported in $|\xi|\le2\varepsilon/h$ and has $L^1$ norm at most $C_\varepsilon h^{-1}\|g\|_2$.
Convolution therefore gives an $L^1$ tail of size $\sm\|g\|_2$ beyond $(2\varepsilon+\delta_0)/h$ for the product with $a_h$.
By spectral localization we may insert a finite partition into phase space boxes of diameter $r$ at both ends of each of the three propagators.
Insert Fourier cutoffs equal to one near the momentum supports of the boxes.
Their kernels decay rapidly off the diagonal, so at each integration point we may restrict to boxes whose spatial projections meet after an enlargement by $r$.
Here $r$ is held fixed as $h$ tends to zero.
Let $z'$ be the integration point at $q_1^L$.
If $\eta,\eta'$ are the input momentum of the first spectral density and the output momentum of $J_1^*$ there, their Fourier factors have product $e^{\ii z'\cdot(\eta'-\eta)/h}$.
At $y$ the two input momenta $\zeta_1,\zeta_2$ instead give $e^{-\ii y\cdot(\zeta_1+\zeta_2)/h}$.
Consequently only boxes satisfying
\begin{equation*}
    |\eta'-\eta|\le 2\varepsilon+\delta_0+Cr,\qquad
    |\zeta_1+\zeta_2|\le 2\varepsilon+\delta_0+Cr
\end{equation*}
can contribute up to $\sm\|v\|_2$.
Indeed, outside these bounds at least one multiplier contributes its Fourier tail, and the localized kernels and their Fourier transforms grow at most polynomially in $h^{-1}$.

In tracking a path through these boxes we allow an error of order $r$ at the ends of each propagation.
Suppose that such paths exist as the support diameters, $r$, $\delta_0$, $\varepsilon$, $h$ and the $C^1$ distances to $n$ tend to zero.
The times are bounded, and the momentum change at $q_1^L$ tends to zero.
By Lemma~\ref{lem:convex} the limiting paths start at $z=(x_0,\xi_0)$ and follow the reference flow.
If $t_1,t_2$ are the times in the spectral densities and $s\ge0$ is the time in $J_1^*$, the common endpoint and opposite momenta give $\Phi^{s-t_1}z=\iota\Phi^{-t_2}z$, contrary to \eqref{eq:reverse}.
It follows by compactness that we can first fix the neighborhoods of the media and the output symbols, and then $r,\delta_0,\varepsilon>0$, so that for every retained pair of momentum constraints at least one propagation misses its target by a fixed positive distance.
Lemma~\ref{lem:prop} gives $\sm\|v\|_2$ uniformly over the bounded times for all sufficiently small $h$.
All other replacement errors are bounded by $Ch^{3/2}\|v\|_{H^{1/4}}$ in Hilbert--Schmidt norm before applying $(4\pi h)^{-2}M_B^*\chi^2$.
This proves \eqref{eq:test}.
\end{proof}

\subsection{Elimination of the long-time contribution}

Fix $n$ in the $C^1$ closure of $\cN$ and take $n_1,n_2$ sufficiently close to $n$ in $C^1$.
Choose $R>2$ and $\varpi$ as in Lemma~\ref{lem:convex}.
Since the exterior metric is Euclidean, a ray joining two points of $B_2$ stays in $B_2$.
Choose $\chi\ge0$ equal to one near all $p_i(x,\zeta/2)$ for $x\in\overline B_2$, $\zeta\in\supp\ell$, and take $T$ as in Lemma~\ref{lem:time}.
Near each $(x_0,\zeta_0/2)$ with $(x_0,\zeta_0)\in\overline B_{3/2}\times\supp\ell$, take two nonnegative symbols positive at that point and supported over $B_2$.
We fix $\tau$ using a common angular separation in Lemma~\ref{lem:short} before shrinking the supports.

\begin{lemma}\label{lem:long}
A finite family of such pairs can be chosen so that $\sum_B b_1(x,\zeta/2)b_2(x,\zeta/2)>0$ on $\overline B_{3/2}\times\supp\ell$.
Each $T^1_{B,I}$ is uniformly bounded on $L^2$ and for a common $\gamma_0>0$ and $\phi\in C_c^\infty(\R^2\setminus\{0\})$ we have
\begin{align}
 T^1_{B,I}(x,y)&=\sm\quad\text{if } \varpi(y)<\varpi(x)+2\gamma_0 ,
                                                      \label{eq:order}\\
 T^1_{B,I}&=T^1_{B,I}\phi(hD)+O_{L^2\to L^2}(h^\infty).
                                                      \label{eq:annsupport}
\end{align}
\end{lemma}
\begin{proof}
By Lemma~\ref{lem:prop}, up to arbitrarily small fixed enlargements, a contribution to the kernel requires
\begin{equation}\label{eq:meeting}
   (y,\eta_1)=\Phi_1^{-t}(x,\xi_1),\qquad
   (y,\eta_2)=\Phi_2^{t}(x,\xi_2),\qquad \tau\le |t|\le2T .
\end{equation}
For the reference medium and $\xi_1=\xi_2=\zeta/2$, \eqref{eq:separation} gives $\varpi(y)-\varpi(x)\ge2cE\tau^2$.
The two input momenta have equal lengths by energy conservation and cannot be opposite by \eqref{eq:reverse}.
Choose $\gamma_0>0$ so that the increase at every reference meeting is at least $4\gamma_0$.
For nearby media, small supports and small $h$, every approximate meeting gives an increase of at least $3\gamma_0$ and input directions uniformly separated from opposite directions.
Otherwise a subsequence would converge to a reference meeting violating one of these bounds by Lemma~\ref{lem:convex}.
The same argument excludes approximate meetings when the reference set is empty.
Impose also the support conditions of Lemmas~\ref{lem:gram} and~\ref{lem:measured} and take a finite subcover.
Lemma~\ref{lem:prop} now gives \eqref{eq:order}.

Decompose the two input cutoffs by a finite phase space partition on the energy region.
The functional calculus localizes to a compact momentum annulus modulo negligible errors.
Choose the input symbols summing to $\lambda$ on this region and use the adjoints on the right in \eqref{eq:twotimes}.
For sufficiently small supports each input pair either misses \eqref{eq:meeting} by a fixed margin or has the angular separation just proved.
The first case gives a negligible kernel by Lemma~\ref{lem:prop}, the second a bounded operator by Lemma~\ref{lem:gram}, after further subdivision if needed.

For each retained pair insert Fourier cutoffs on the right of the two factors equal to one near the respective input momentum supports.
By composition with $C^{(i)*}$ the errors are negligible.
In the input variable $y$, multiplying two superpositions of $e^{-\ii y\cdot\eta/h}$ adds the momenta.
The sums stay in a fixed compact annulus away from zero.
Choosing $\phi$ even and equal to one on these sums proves \eqref{eq:annsupport}.
The errors are negligible also in operator norm by the compact spatial cutoffs and rapid off-diagonal decay of the multipliers.
\end{proof}

The long-time terms need not have small norm.
The following observation allows us to eliminate them even when they couple different frequency annuli.

\begin{lemma}\label{lem:finiteiteration}
Suppose that $u_h,g_h\in L^2(\R^2)$ satisfy
\begin{equation*}
         u_h=g_h-\sum_{j=1}^q A_{h,j}u_{\sigma_jh}
\end{equation*}
for small $h$, where $\sigma_j>0$ are fixed and the operators $A_{h,j}$ are uniformly bounded on $L^2$.
Up to $O_{L^2\to L^2}(h^\infty)$, suppose their kernels are supported where $x,y\in B_R$ and $\varpi(y)\ge\varpi(x)+\gamma$ for a common continuous function $\varpi$ on $\overline B_R$ and $\gamma>0$.
If $L\gamma>\max\varpi-\min\varpi$ and $\mathcal T$ consists of all products of at most $L$ of the $\sigma_j$, including the empty product, then for every $M>0$,
\begin{equation*}
   \|u_h\|_2\le C\sum_{\sigma\in\mathcal T}\|g_{\sigma h}\|_2
                 +C_M h^M\max_{\sigma\in\mathcal T}\|u_{\sigma h}\|_2 .
\end{equation*}
\end{lemma}
\begin{proof}
After $L$ substitutions the terms involving $u$ contain $L$ successive operators at scales in $h\mathcal T$.
The product of the restricted kernels vanishes, since a chain of $L$ successive increases of $\varpi$ by at least $\gamma$ cannot stay in $\overline B_R$.
Each remaining product contains an operator of norm $O(h^M)$ and only bounded factors.
Summing the finitely many terms gives the estimate.
\end{proof}

\begin{proof}[Proof of Proposition~\ref{prop:block}]
First take a test function $v$ as in \eqref{eq:dv}.
Put $w=(m_1m_2)^{-1/2}$ and $a=\sum_B a_B$ over the family in Lemma~\ref{lem:long}.
For the reference medium the level set $p_1(x,\xi)=p_2(x,\zeta-\xi)$ passes through $\xi=\zeta/2$, where at least one weight in \eqref{eq:symbol} is positive.
Regularity of this level set and compactness give $a(x,\zeta)w(x)\ge c>0$ on $\overline B_{3/2}\times\supp\ell$ uniformly for nearby media.
Take $\vartheta\in C_c^\infty(B_{3/2})$ equal to one near $\overline B_{5/4}$ and let $D_h$ have symbol $\vartheta(x)\ell(\zeta)/(aw)$, extended by zero outside the elliptic region.

These symbols and their first position derivatives have rapidly decreasing inverse Fourier transforms in momentum.
Their operators are bounded, and composition agrees with symbol multiplication up to $O(h)$ on $L^2$.
Indeed, replacing the second position argument by the first costs a factor of the distance in Schur's test.
This gives the same commutator bound for uniformly Lipschitz multipliers.
Applying $D_h$ to \eqref{eq:short} summed over $B$ with $\nu=3/4$, we obtain
\begin{align}
 \ell(hD)v&=G_h-R_h v+E_h,\quad
 G_h=D_h\sum_B T_B(wv),\quad R_h=D_h\sum_B T^1_{B,I}w,\notag\\
 \|G_h\|_2&\le Ch^{1/2}\big(d_v(h)+\|v\|_{H^{1/4}}\big),\quad
 \|E_h\|_2\le Ch^{3/4}\|v\|_2,\quad \|R_h\|\le C.\label{eq:GR}
\end{align}
Here we used Lemmas~\ref{lem:measured} and~\ref{lem:long} and the spatial separation estimate $(1-\vartheta)\ell(hD)v=\sm\|v\|_2$.

By \eqref{eq:annsupport} and the commutator bound, $R_h=R_h\phi(hD)+O_{L^2\to L^2}(h)$.
Covering the compact annulus $\supp\phi$ by dilates of $1<|\xi|<2$, write $\phi(\xi)=\sum_j\phi_j(\xi)\ell(\sigma_j\xi)$ with finitely many $\sigma_j>0$ and $\phi_j\in C_c^\infty$.
Put $u_h=\ell(hD)v$ and $A_{h,j}=R_h\phi_j(hD)$.
Absorbing the commutator error in $\widetilde E_h$, we have
\begin{equation}\label{eq:expand}
  u_h=G_h+\widetilde E_h-\sum_j A_{h,j}u_{\sigma_j h},
  \qquad
  \|\widetilde E_h\|_2\le Ch^{3/4}\|v\|_2 .
\end{equation}
Each $A_{h,j}$ is uniformly bounded and, modulo $\sm$ in operator norm, supported where $x,y\in B_R$ and $\varpi(y)\ge\varpi(x)+\gamma_0$.
Indeed, restricting the kernels of $D_h$ and $\phi_j(hD)$ to a small fixed neighborhood of the diagonal by Schur's test loses at most $\gamma_0$ in \eqref{eq:order}.

Apply Lemma~\ref{lem:finiteiteration} to \eqref{eq:expand} with $g_h=G_h+\widetilde E_h$ and $\gamma=\gamma_0$.
The same reference function $\varpi$ works at every scale in $h\mathcal T$.
Indeed, these scales form a fixed finite set of multiples of $h$, and decreasing $h_*$ keeps all smoothed coefficients in the neighborhood of Lemma~\ref{lem:convex}.
We keep the test function $v$ fixed, so $\|u_{\sigma h}\|_2\le C\|v\|_2$.
The terms of order $h^{3/4}$ and the negligible remainder are bounded by $Ch^{1/2}\|v\|_{H^{1/4}}$.
Enclosing the intervals $(a/(\sigma h),b/(\sigma h))$, $\sigma\in\mathcal T$, in a single interval and using \eqref{eq:GR} gives
\begin{equation}\label{eq:auxblock}
 \|\ell(hD)v\|_2 \le Ch^{1/2}\left(
     \left(h\int_{a_*/h}^{b_*/h} e_v(k)^2\dd k\right)^{1/2}
                         +\|v\|_{H^{1/4}}\right)
\end{equation}
near $(n,n)$.
A finite cover makes the estimate uniform in a neighborhood of the diagonal in the product of the $C^1$ closures.

We apply \eqref{eq:auxblock} to the low spatial frequencies of $n_1-n_2$.
Take a real $\gamma\in C_c^\infty(B_{5/4})$ equal to one near $\overline B_1$ and put $U_i=\gamma\V_{n_i}(k)$.
For $a_*\le hk\le b_*$ write $U_i=U_i^L+U_i^H$ with $U_i^L=\beta(hD/B)U_i$, where $\beta$ is as in the proof of Lemma~\ref{lem:measured} and $B$ is a sufficiently large constant.
Then
\begin{equation}\label{eq:elliptichigh}
       \|U_i^H\|_{L^2(\ang)\to H_h^2}\le C h^{2+\mu}.
\end{equation}
Indeed, with $E=h^2 k^2$, $(-h^2\Delta-E m_i)\V_{n_i}=-E q_i\V_{n_i}$, whose right side has operator norm at most $Ch^{2+\mu}$ by \eqref{eq:qinf}, \eqref{eq:qL2}, \eqref{eq:cut} and \eqref{eq:row}.
For $|\xi|\ge B/2$ the symbol $|\xi|^2-E m_i(x)$ is elliptic.
In the dilated calculus of Lemma~\ref{lem:prop}, successive division of the symbol of $(1-\beta(hD/B))\gamma$ and its composition errors gains $h^{1-\rho}$ per step and gives a uniform parametrix from $L^2$ to $H_h^2$.
All corrections lie over $\supp\gamma$ at $|\xi|\ge B$.
The commutator with a larger spatial cutoff is therefore separated from these symbols and contributes $\sm$ by \eqref{eq:cut} and interior regularity.
This proves \eqref{eq:elliptichigh}.

The rows of $U_i,U_i^L$ and their first scaled derivatives are bounded in $L^2(\ang)$ by \eqref{eq:row}, interior gradient estimates on disks of radius $h$ applied to each unit angular density, and convolution.
Set $C_1=10B$ and write
\begin{equation*}
 v=\gamma^2\beta(2hD/C_1)(n_1-n_2),\qquad
 v_>=\big(1-\beta(2hD/C_1)\big)(n_1-n_2).
\end{equation*}
Since $\gamma=1$ on $\overline B_1$, we have $n_1-n_2-v=\gamma^2 v_>$.
The spatial Fourier transform of $U_1^L U_2^L$ vanishes for $|\xi|>4B/h$, while $\widehat v_>$ vanishes for $|\xi|<5B/h$.
Their pairing is therefore zero.
The two remaining products are $U_1^H U_2$ and $U_1^L U_2^H$.
For the first, test the two angular variables against a kernel $A$ of unit Hilbert--Schmidt norm.
By \eqref{eq:elliptichigh}, $U_1^H A$ has Hilbert--Schmidt norm $O(h^{2+\mu})$ with one scaled derivative.
Contracting its rows with those of $U_2$ and using the product rule gives an $H_h^1$ bound of $Ch^{2+\mu}$ and hence an $H^{1/2}$ bound of $Ch^{3/2+\mu}$.
The same estimate holds for the second product with the two roles interchanged.
Duality and \eqref{eq:dv} give $e_v(k)\le C e(k)+Ch^\mu\|n_1-n_2\|_{H^{-1/2}}$.
Moreover, $\|v\|_{H^{1/4}}\le C X_{1/4}(C_1/h)$.
Separation of Fourier supports and the rapid decay of $\widehat{\gamma^2}$ give $\|\ell(hD)(n_1-n_2-v)\|_2\le C_M h^M\|n_1-n_2\|_{H^{-1/2}}$ for every $M$.
Substitution in \eqref{eq:auxblock} proves \eqref{eq:block} near the diagonal.
On the compact complement, if nonempty, $\|n_1-n_2\|_{H^{-1/2}}$ has a positive minimum and $\|\ell(hD)(n_1-n_2)\|_2\le Ch^2$ by the uniform $H^2$ bound.
\end{proof}

\subsection{Proof of Theorem~\ref{thm:stability}}

We prove the estimate for $k_-\le\kappa\le\alpha K$.
The fixed lower endpoint corresponds to $\kappa=k_-$ and $\alpha=k_-/K_*$.
Set $s=2$ in the $C^{1,1}$ case and $s=5/2$ in the $H^{5/2}$ case, so that $\|n_1-n_2\|_{H^s}\le C$.
Put $Y=\|n_1-n_2\|_{H^{-1/2}}$ and $F_j=\|\widehat{n_1-n_2}\|_{L^2(2^j\le|\xi|<2^{j+1})}$.
We first show that for some $c>0$ and a suitable $\sigma_0$ in \eqref{eq:penalty},
\begin{equation}\label{eq:annulusbound}
  Y+\sup_{1\le2^j\le c Q} 2^{j/2}F_j
       \le C\left(D_\kappa+Q^{-s-1/2}\right).
\end{equation}
We take an empty supremum to be zero.
For $Q\ge BK$, apply Corollary~\ref{cor:small} on $[\alpha K,K]$ to control $X_{1/2}(2cQ)$ and add the $H^{-1/2}$ tail beyond $2cQ$.
We next work directly on the real frequency interval for large $K$.
This argument is independent of the size of $\delta$.

Take $J$ minimal with $2^J\ge\Lambda(1+\kappa)$ for a large constant $\Lambda$.
Apply Proposition~\ref{prop:fourierball} with $K_0=k_-$ and use \eqref{eq:fourierball} on $[\kappa,\kappa/\alpha]$ with $N=\lceil C_2 2^J\rceil$ for a sufficiently large fixed $C_2$.
Since $N/\kappa$ is bounded in terms of $\Lambda,k_-$ and $C_2$, the cost $P_{\kappa/\alpha}(N)$ is at most $C_\Lambda\kappa$.
Hence
\begin{equation}\label{eq:smallball}
     X_{1/2}(2^J)\le C_\Lambda e^{\sigma_0(\kappa-k_-)}\delta
                                      +C e^{-c2^J}Y .
\end{equation}
Choose $W=C_\Lambda D_\kappa+Y$ with $C_\Lambda\ge1$.
Taking $\Lambda$ large enough for $2^{-J}<h_*$ and $a_*2^J\ge\kappa$, Proposition~\ref{prop:block} gives
\begin{equation}\label{eq:annuli}
    F_j\le C2^{-j/2}\left(W+X_{1/4}(C_1 2^j)\right),
            \qquad j\ge J,\quad b_* 2^j\le K .
\end{equation}
If $X_{1/4}(R)\le CR^a W$ for $1\le R\le c_0K$, \eqref{eq:smallball} and \eqref{eq:annuli} give, for $1\le R\le\min(c_0/C_1,1/b_*)K$,
\begin{equation*}
 X_{1/4}(R)^2\le CW^2\left(1+\sum_{J\le j\le\log_2 R}2^{2j(a-1/4)}\right).
\end{equation*}
Thus each iteration replaces $a$ by $\max(0,a-1/4)$ provided $a\ne1/4$.
We start with $X_{1/4}(R)\le CR^{3/4}Y\le CR^{7/8}W$.
The successive exponents $5/8,3/8,1/8,0$ avoid the logarithmic endpoint and give $X_{1/4}(R)\le CW$ up to a fixed multiple of $K$.
Substitution in \eqref{eq:annuli} yields $F_j\le C2^{-j/2}W$ for $2^J\le2^j\le c_3K$.

Let $\Pi_R$ be the orthogonal Fourier projection onto $|\xi|\le R$ and $\Pi_R^\perp=I-\Pi_R$.
Put $R_0=c_3K$ and $T_0=\|\Pi_{R_0}^\perp (n_1-n_2)\|_{H^{-1/2}}$.
The contribution of the indicated annuli to $Y$ is at most $C2^{-J}W$, with the same bound for an empty sum.
If $2^J>R_0$, the ball in \eqref{eq:smallball} already covers the entire region $|\xi|\le R_0$.
Adding \eqref{eq:smallball} and the tail gives
\begin{equation*}
   Y\le C_\Lambda D_\kappa+C e^{-c2^J}Y+C2^{-J}W+T_0 .
\end{equation*}
The constants multiplying $Y$ are independent of $\Lambda$ apart from the displayed decay.
Choose $\Lambda$ large enough to absorb these terms and fix $\sigma_0$ accordingly.
Using \eqref{eq:smallball} below $2^J$ and the bounds for $F_j$ above $2^J$, we obtain
\begin{equation*}
 Y+\|\Pi_{R_0}(n_1-n_2)\|_2+\sup_{1\le2^j\le R_0}2^{j/2}F_j
                    \le C(D_\kappa+T_0).
\end{equation*}
For the $L^2$ norm we used $\sum_{2^J\le 2^j\le R_0} F_j^2\le C2^{-J}W^2$.

When $K\le Q<BK$, the bound $T_0\le CK^{-s-1/2}$ proves \eqref{eq:annulusbound} after decreasing $c$.
For bounded $Q$ the a priori bound suffices.
Squaring and summing the bounds on $F_j$ in \eqref{eq:annulusbound} and adding the $L^2$ tail gives $\|n_1-n_2\|_2\le C(D_\kappa+Q^{-s})$.

To estimate $\|n_1-n_2\|_\infty$, let $P_R$ be a dilated even smooth Fourier cutoff equal to one for $|\xi|\le R$ and zero for $|\xi|\ge2R$.
By Fourier inversion and \eqref{eq:annulusbound}, for $1\le R\le cQ/2$,
\begin{align*}
 \|P_R(n_1-n_2)\|_\infty
 &\le C\left(Y+\sum_{1\le 2^j\le 2R}2^j F_j\right)\\
 &\le C R^{1/2}(D_\kappa+Q^{-s-1/2}).
\end{align*}
The kernel has integral one and vanishing first moments.
Taylor's formula under the $C^{1,1}$ bound and the Cauchy--Schwarz inequality in Fourier space under the $H^{5/2}$ bound give
\begin{equation*}
 \|(I-P_R)(n_1-n_2)\|_\infty\le C R^{-a},
\end{equation*}
where $a=2$ and $a=3/2$, respectively.
Choosing $R=\min(cQ/2,D_\kappa^{-1/(a+1/2)})$ and using the a priori bound if $R<1$, we obtain $\|n_1-n_2\|_\infty\le C(D_\kappa^{a/(a+1/2)}+Q^{-a})$.
This proves \eqref{eq:main} and \eqref{eq:mainsob}, including the assertion for a variable lower wavenumber.\qed

\section{Optimal increasing stability for simple metrics}\label{sec:simple}

Fix $k\ge1$ and set $\eta=e(k)$.
For $\eta\ge k^{-1}$ we recover the travel times from the leading terms of the point-source fields.
For $\eta<k^{-1}$ the approximation error may exceed the data error.
We then use the exact product identity, in which the approximation error is multiplied by $n_1-n_2$.

\subsection{Geometrical optics}

By $C^2$ compactness, the metrics remain simple on every closed disk of radius between $1$ and $1+4\gamma$ for some $\gamma>0$.
Indeed, the pullbacks to $B_1$ converge uniformly in $C^2$ as the radius decreases to one.
The rays are straight outside $B_1$, so Theorem~\ref{thm:stability} applies.
It suffices to consider smooth media with uniform $C^5$ and $C^{\ell,\beta}$ bounds.
For a mollifier $\varrho_\epsilon$ supported in $B_\epsilon$, the approximation $1+(\varrho_\epsilon*(n-1))((1+\epsilon)x)$ has these bounds even for $\ell=4$, $\beta=1$, equals one outside $B_1$ and converges in $C^4$.
Simplicity persists for a smaller $\gamma$, and the volume integral equation gives convergence of the data on compact wavenumber intervals.

Fix $b=1+\gamma$, $\Sigma=\Gamma_b$ and write $U_n(x,y)=\sqrt{k}\,G_n(x,y;k)$ on $\Sigma^2$, $W_n(z,x)=\sqrt{k}\,G_n(z,x;k)$ on $B_1\times\Sigma$.
We regard $W_n$ as an operator from $L^2(\Sigma)$ to $L^2(B_1)$.

\begin{lemma}\label{lem:synthesis}
Let $V=U_{n_1}-U_{n_2}$.
Then $\|W_n\|_{\op}\le C k^{-1/2}$ and, for every $D>0$,
\begin{align}
 c e(k)&\le\|V\|_{L^2(\Sigma^2)}\le C e(k)+C_D k^{-D}\|n_1-n_2\|_2,
                                                       \label{eq:transfer}\\
 \|W_{n_1}^* (n_1-n_2) W_{n_2}\|_{\HS}
        &\le C k^{-3/2}e(k)+C_D k^{-D}\|n_1-n_2\|_2 .       \label{eq:star}
\end{align}
\end{lemma}
\begin{proof}
Symmetry and the resolvent identity give $V=k^{3/2} W_{n_1}^{\mathsf T} (n_1-n_2) W_{n_2}$.
In \eqref{eq:dataHS} we may replace the transpose by the adjoint, since this conjugates the first correlation kernel in the squared Hilbert--Schmidt norm and that kernel is real by \eqref{eq:jump}.
By \eqref{eq:graf}, \eqref{eq:jacobi} and \eqref{eq:factor}, the coefficient of $e^{-\ii j\theta_x}$ in $W_n$ is
\begin{equation*}
 \frac{\ii^{1-j}}4\sqrt{k}\,H_j^{(1)}(kb)
                    \V_n(k)\big(e^{\ii j\theta_d}\big)(z).
\end{equation*}
The scalar multiplier is bounded below in modulus by Nicholson's integral in Lemma~\ref{lem:comparison}.
Thus Parseval's identity and \eqref{eq:identity} give the first inequality in \eqref{eq:transfer}.
For $|j|\le ak$ with $1<a<b$ fixed it is also bounded above by \eqref{eq:hankelprop}.
On these modes \eqref{eq:cut} gives the operator bound, and \eqref{eq:dataHS} bounds both products by $C k^{-3/2}e(k)$.

For $|j|>ak$, Lemma~\ref{lem:comparison} bounds the corresponding coefficient of $W_1$ by $C_L(k+|j|)^{-L}$ for any $L$.
The factor $I+k^2R_n(k)(n-1)$ costs $C(1+k)$ on $L^2(B_1)$, so the remaining modes of $W_n$ have Hilbert--Schmidt norm $O_L(k^{-L})$ for every $L$.
Pairing them with $\|(n_1-n_2)W_n\|_{\HS}\le C(1+k)^3\|n_1-n_2\|_2$ from \eqref{eq:cut} and interior regularity proves both upper bounds.
\end{proof}

Let $d_n$ denote the optical distance on the enlarged disk and $\tau_n=d_n|_{\Sigma^2}$.
By simplicity, each Euclidean chord outside $B_1$ is minimizing, so $\tau_n(x,y)=|x-y|$ for $|x-y|<2d_*$ on $\Sigma^2$ and some fixed $d_*>0$.
Set $E_0=\{(x,y)\in\Sigma^2:|x-y|\ge d_*\}$.
Along a unit speed geodesic from $y$ let $j$ solve $j''+\mathcal K_n j=0$ with $j(0)=0$, $j'(0)=1$, where $\mathcal K_n$ is the Gaussian curvature.
Its value $j_{yx}$ at $x\ne y$ is positive and equals $j_{xy}$ by the Wronskian identity.

\begin{lemma}\label{lem:optics}
For $k\ge1$ and $(x,y)\in E_0\cup(\overline B_1\times\Sigma)$,
\begin{equation}\label{eq:wkb}
 \sqrt k\,G_n(x,y;k)=e^{\ii k d_n(x,y)+\ii\pi/4}
       \left(a_n(x,y)+\frac{b_n(x,y)}{\ii k}\right)+R(x,y;k).
\end{equation}
Here $a_n=(8\pi j_{yx})^{-1/2}\ge c>0$ and $b_n$ are real.
They are bounded in $C^3$ and $C^1$, respectively.
We have
\begin{equation}\label{eq:wkbrem}
 \|R\|_{L^2(E_0)}\le C k^{-1},\qquad
 \|R\|_{L^2(B_1\times\Sigma)}\le C k^{-3/2},\qquad
 \|W_n\|_{L^\infty(B_1\times\Sigma)}\le C .
\end{equation}
\end{lemma}
\begin{proof}
We give the construction with uniform bounds at finite regularity.
For smooth nontrapping metrics, see Hassell and Wunsch~\cite{HW}.
Away from the diagonal, $\varphi=d_n(x,y)$ has uniform $C^{\ell,\beta}$ and $C^5$ bounds on compact sets.
Indeed, the flow is bounded in $C^{\ell-1,\beta}$ and $C^4$ for bounded times.
On these sets, simplicity and $C^2$ compactness bound the polar Jacobian away from zero.
The inverse function theorem gives the same regularity as the flow for the endpoint directions, and first variation gives one more derivative of $\varphi$.

Take $0<2t_0<\min(\gamma,d_*)$.
In $B(y,2t_0)$ the metric is Euclidean.
Initialize $a=a_n$ and $a^{(1)}=b_n$ at radius $t_0$ by the first two terms of the Hankel expansion of $\sqrt k\,G_1$~\cite[Eq.~10.17.5]{DLMF}.
For $Y=\nabla\varphi\cdot\nabla$ the transport equations are
\begin{equation}\label{eq:wkbtransport}
        2Ya+(\Delta\varphi)a=0,\qquad
        2Ya^{(1)}+(\Delta\varphi)a^{(1)}=-\Delta a .
\end{equation}
The initial values are real in the normalization of \eqref{eq:wkb}.
In optical polar coordinates $Y=n\pa_t$ and $\Delta\varphi=n\pa_t\log j$.
Integration from $t=t_0$ gives $a=(8\pi j)^{-1/2}$ and the stated bounds on both amplitudes.

For large $k$, smooth $a^{(1)}$ in the first variable at scale $\epsilon=k^{-1/2}$ away from the pole.
Then
\begin{equation*}
  \|a_\epsilon^{(1)}-a^{(1)}\|_\infty+\|Y(a_\epsilon^{(1)}-a^{(1)})\|_\infty
      \le C\epsilon,\quad
  \|a_\epsilon^{(1)}\|_{C^2}\le C/\epsilon,\quad
  \|Y a_\epsilon^{(1)}\|_{C^1}\le C .
\end{equation*}
By \eqref{eq:wkbtransport}, $Ya^{(1)}\in C^1$.
In the commutator with convolution, $\nabla\varphi(x)-\nabla\varphi(z)=O(\epsilon)$ offsets one derivative of the mollifier.
Patch the smoothed expansion to the exact free kernel in $t_0<|x-y|<2t_0$ and multiply by a radial cutoff $\chi$ equal to one on $B_{1+2\gamma}$ and supported in $B_{1+3\gamma}$.
By \eqref{eq:wkbtransport} and the differentiated free expansion in the patch, applying $-\Delta-k^2n$ gives $\sqrt k\,\delta_y+F+S$ with $\|F\|_2\le C(\epsilon+k^{-1}/\epsilon)$, where $S$ comes from the outer cutoff.

On the transition annulus of $\chi$ the ray from $y$ is straight and the outward radial component of $\nabla\varphi$ is at least $\sqrt{1-b^2/(1+2\gamma)^2}$.
For $x$ in a slight enlargement of $B_b$, $\Psi(z)=\varphi(z,y)+|z-x|$ satisfies $Y\Psi\ge c>0$, since both unit gradients have uniformly positive radial components.
Writing $U$ for the smoothed expansion, transfer the divergence in $S=-2\nabla\cdot(U\nabla\chi)+(\Delta\chi)U$ to the free kernel in $R_1(k)S$.
The resulting phase is $k\Psi$ and the amplitudes are $k^{1/2}a$ and $k^{-1/2}a_\epsilon^{(1)}$ times smooth factors with bounded derivatives.
Integration by parts along $Y/(\ii kY\Psi)$ three times for the first amplitude and twice for the second gives $R_1(k)S=O(k^{-5/2})$.
For the second amplitude we use the uniform $C^1$ bound on $Ya_\epsilon^{(1)}$.
Hence, by \eqref{eq:cut}, $R_n S=R_1 S+k^2R_n(n-1)R_1 S$ is $O(k^{-3/2})$ in $L^2(B_{b+\gamma/2})$, since $\overline B_{b+\gamma/2}$ is separated from $\supp\nabla\chi$.

Subtracting $R_n(F+S)$ gives the outgoing field.
By \eqref{eq:cut} and interior elliptic regularity, the correction is $O(k^{-3/2})$ in $H^2_{1/k}$ near $\overline B_b$, uniformly in $y$.
The trace on $\Sigma$ introduces a factor $Ck^{1/2}$ and scaled Sobolev embedding a factor $Ck$.
Restoring $a^{(1)}$ changes the field by $O(k^{-3/2})$, which proves \eqref{eq:wkbrem}.
\end{proof}

\subsection{Recovery of the travel times}

Let $P_R$ be a real even smooth Fourier cutoff, obtained by dilation, equal to one on $|\xi|\le R$ and zero for $|\xi|\ge2R$, $R\ge1$.
For $v$ uniformly bounded in $C^{\ell,\beta}$ on $\Sigma^2$ or with fixed compact support in the plane,
\begin{align}
 \|(1-P_R)v\|_\infty+\|(1-P_R)v\|_2&\le C R^{-m},\label{eq:taylorcut}\\
 \|\nabla^j v\|_\infty&\le C\|v\|_2^{(m-j)/(m+1)},\qquad j=0,1,2.
                                                        \label{eq:interpol}
\end{align}
The kernel on the plane has unit integral and all positive order moments zero.
Taylor's formula with integral remainder gives \eqref{eq:taylorcut}, using Minkowski's inequality and the fixed support in $L^2$, or periodic extension on $\Sigma^2$.
Applying the same argument to derivatives and Fourier inversion below $2R$ gives $C(R^{1+j}\|v\|_2+R^{j-m})$.
Take $R=\max(1,\|v\|_2^{-1/(m+1)})$ for $v\ne0$.

Parametrize $\Sigma$ counterclockwise by arc length and denote the endpoint parameters by $s,t$.
We recall Mukhometov's stability estimate for conformal metrics~\cite{Mukh,TZ}.
\begin{lemma}\label{lem:rigid}
Let $w=\tau_{n_1}-\tau_{n_2}$ on $\Sigma\times\Sigma$.
Then
\begin{equation}\label{eq:rigidity}
   2\pi\|\sqrt{n_1}-\sqrt{n_2}\|_{L^2(B_b)}^2
       \le \|\pa_s w\|_{L^2(\Sigma\times\Sigma)}^2 .
\end{equation}
\end{lemma}
\begin{proof}
Write $m_j=\sqrt{n_j}$.
The tangential component at entry is $\eta'=-\pa_s\tau_{n_j}(s,t)$ by first variation.
Simplicity gives a regular one-to-one exit map away from glancing, with sign fixed by short Euclidean chords.
Thus the incoming measure $\dd s\,\dd\eta'$ becomes $\dd\mu_j=(\pa_s\pa_t\tau_{n_j})\dd s\,\dd t$ off the diagonal.
Measure the minimizing geodesic $\gamma_j(s,t)$ of metric $j$ in metric $\ell$ to bound $\tau_{n_\ell}$ from above.
Santal\'o's formula, with optical arc length $\dd t_j$ and area $m_j^2\dd x$, gives
\begin{align*}
 \int_{\Sigma^2}(\tau_{n_j}-\tau_{n_\ell})\dd\mu_j
   &\ge\int_{\Sigma^2}\int_{\gamma_j(s,t)}
         \left(1-\frac{m_\ell}{m_j}\right)\dd t_j\,\dd\mu_j\\
   &=2\pi\int_{B_b}m_j(m_j-m_\ell)\dd x .
\end{align*}
Adding the two inequalities bounds the left side of \eqref{eq:rigidity} by $\int w\,\pa_s\pa_t w=-\int\pa_s w\,\pa_t w$, since $w$ vanishes near the diagonal.
Symmetry and Cauchy--Schwarz finish the proof.
\end{proof}

To estimate the ambiguity in the phase, we separate the part of the travel time difference controlled by the data from a remainder with small gradient.
\begin{lemma}\label{lem:phaseband}
Put $D=\eta+k^{-1}$ and $Y=\|w\|_{L^2(\Sigma^2)}$.
Then
\begin{equation}\label{eq:prelim}
   Y\le C(D/k+D^{m+1}),\qquad X=\|n_1-n_2\|_2\le C Y^{4/5}.
\end{equation}
Moreover, $w=u+v$ with
\begin{equation}\label{eq:clipping}
 \|u\|_2\le CD/k,\quad
 \|v\|_2+\|\nabla v\|_1\le CD^{m+1},\quad
 \|v\|_{H^1}\le CD^m .
\end{equation}
\end{lemma}
\begin{proof}
Normalize the leading terms of \eqref{eq:wkb} by their moduli.
By $a_n\ge c>0$, \eqref{eq:transfer} and $w=0$ off $E_0$, $\|e^{\ii kw}-1\|_{L^2(\Sigma^2)}\le CD$.
Set
\begin{equation*}
 u=\frac{\sin(kw)}{k},\qquad v=w-u,\qquad
 \nabla v=\tfrac12|e^{\ii kw}-1|^2\nabla w .
\end{equation*}
Then $\|u\|_2\le CD/k$.
Since $v$ vanishes on a fixed open set, the Sobolev and Poincar\'e inequalities in two dimensions, followed by \eqref{eq:interpol}, give
\begin{equation}\label{eq:quadraticphase}
 \|v\|_2\le C\|\nabla v\|_1
       \le CD^2\|\nabla w\|_\infty
       \le CD^2 Y^{(m-1)/(m+1)} .
\end{equation}
If $Y\le2\|u\|_2$, we may replace $u,v$ by $w,0$.
Otherwise $Y\le2\|v\|_2$ and hence $Y\le CD^{m+1}$.
Substitution into \eqref{eq:quadraticphase} and $\|\nabla v\|_2\le CD\|\nabla w\|_\infty$ yields \eqref{eq:clipping}.
For $D\ge1$ one can simply take $v=w$.
The last estimate in \eqref{eq:prelim} follows from \eqref{eq:rigidity} and interpolation with the uniform $H^5$ bound for $w$.
\end{proof}

\subsection{Estimates for the geodesic ray transform}

Let $J_nv$ denote the integral of $v/n$ with respect to optical arc length along a geodesic, parametrized by $(s,t)$ or by the incoming coordinates $(s,\eta')$.
We extend functions on $B_1$ by zero.
For results at finite regularity, see Ilmavirta, Kykk\"anen and Lam~\cite{IKL} and Kirkkopelto, Manu and Salo~\cite{KMS}.
Here we need estimates uniform over $\mathcal S$.

\begin{lemma}\label{lem:xray}
For $n\in\mathcal S$ and $v\in L^2(B_1)$,
\begin{equation}\label{eq:xray}
     \|v\|_{H^{-1/2}(\R^2)}\le C\|J_n v\|_{L^2(\dd\mu)},\qquad
         \dd\mu=\dd s\,\dd\eta' .
\end{equation}
\end{lemma}
\begin{proof}
Let $S$ be the adjoint of $J_n$ for Lebesgue area on an interior disk slightly larger than $\overline B_1$ and the incoming measure $\dd\mu$.
By Santal\'o's formula and optical polar coordinates $n(z)\dd z=j_{xz}\dd t\,\dd\theta$, the kernel of $N_n=SJ_n$ is
\begin{equation}\label{eq:normalray}
 N_n(x,z)=2/j_{xz},
\end{equation}
where the factor two counts both orientations.
With $\rho=|x-z|$ and $\omega=n^{-1/4}$ we have
\begin{equation}\label{eq:rieszsplit}
  \frac{1}{j_{xz}}=\frac{\omega(x)\omega(z)}{\rho}+R_n^0(x,z),
    \qquad |\pa_{x,z}^\alpha R_n^0|\le C\rho^{1-|\alpha|},
                       \quad |\alpha|\le2 .
\end{equation}
Write $z=x+\rho\theta$ and parametrize the geodesic $\gamma$ on $0\le t\le1$.
Then $\dot\gamma/\rho$ is bounded in $C^3(x,\rho,\theta)$ by $C^4$ endpoint dependence and division by $\rho$.
Integrating the geodesic equation with fixed endpoints gives
\begin{equation*}
 \dot\gamma(0)/\rho=\theta+
 \rho\int_0^1(1-t)\Gamma_{\gamma(t)}
       (\dot\gamma(t)/\rho,\dot\gamma(t)/\rho)\dd t .
\end{equation*}
The integral is uniformly $C^3$ and equals $\Gamma_x(\theta,\theta)/2$ at $\rho=0$.
Taking the metric norm with $a=\sqrt n$ gives $d_n/\rho=a(x)+\rho\,\nabla a(x)\cdot\theta/2+\rho^2 b_0$ with $b_0$ bounded in $C^2$.
On this time interval the Jacobi equation has curvature term multiplied by $d_n^2$, so $j_{xz}/d_n=1+\rho^2 b_1$ with the same bound.
The constant and linear terms of $\rho/j_{xz}$ therefore agree with those of $\omega(x)\omega(z)$.
This gives \eqref{eq:rieszsplit}, also for $C^4$ limits by convergence off the diagonal.

After smooth localization on both sides, Schur's test gives the uniform bounds $R_n^0:H^{-1}\to H^1$ and $R_n^0:L^2\to H^2$.
Indeed, the kernel derivatives through order two are locally integrable, and an $H^{-1}$ function is a sum of an $L^2$ function and first derivatives of $L^2$ functions.
The multiplier of convolution $\mathcal I$ with $|x|^{-1}$ is a positive multiple of $|\xi|^{-1}$.
Since $\omega^{\pm1}$ act boundedly on $H^{-1/2}$, we obtain
\begin{equation}\label{eq:compactray}
     \|v\|_{H^{-1/2}}^2\le C(\|J_n v\|_{L^2(\dd\mu)}^2+\|v\|_{H^{-1}}^2).
\end{equation}
If \eqref{eq:xray} fails, take $v_i$ of unit $H^{-1/2}$ norm with $\|J_{n_i}v_i\|_{L^2(\dd\mu)}\to0$.
On a subsequence $n_i\to n$ in $C^4$ and $v_i\to v$ weakly in $H^{-1/2}$ and strongly in $H^{-1}$.
By \eqref{eq:compactray}, $v\ne0$.
Testing against smooth functions on the larger disk gives $N_nv=0$ there.
Indeed, the pairings tend to zero by Cauchy--Schwarz in the ray variables.
On each test function the two terms in \eqref{eq:rieszsplit} converge locally in $H^1$ by the bounded Fourier multiplier of $\nabla\mathcal I$, local integrability of the kernel of $\mathcal I$ and dominated convergence for the remainders.

Consequently $\mathcal I(\omega v)\in H^1$ near $\supp v$.
Its gradient is smooth elsewhere and decays as $|x|^{-2}$, so Plancherel's identity gives $v\in L^2$.
Now $R_n^0 v\in H^2$ locally, and the same argument with second derivatives gives $v\in H^1$.
Pairing $N_n v$ with $v$ yields $J_n v=0$.

For real smooth $u$ supported in the larger interior disk, $n+\lambda u$ remains simple for small $\lambda$.
Apply \eqref{eq:rigidity} to $n+\lambda u,n$, divide by $\lambda^2$ and use the first variation $J_n u/2$ to get $\|u\|_2\le C\|\pa_s J_n u\|_{L^2(\dd s\,\dd t)}$.
On rays meeting the disk the endpoint coordinates are regular and separated from glancing, so differentiation, Cauchy--Schwarz and Santal\'o's formula bound the right side by $C\|u\|_{H^1}$.
Passing to the limit in the linearized inequality by density gives $v=0$, a contradiction.
\end{proof}

To estimate the two terms of \eqref{eq:clipping} separately, choose a smooth cutoff $\chi$ on the larger disk, equal to one near $\overline B_1$.
Since $\dd\mu$ and $\dd s\,\dd t$ are equivalent on rays meeting this disk, we have
\begin{equation}\label{eq:backprojection}
         \|\chi Sg\|_{H^{a+1/2}}\le C\|g\|_{H^a(\Sigma^2)},
                     \qquad a=0,1 .
\end{equation}
For $a=0$ use duality.
By \eqref{eq:normalray} and \eqref{eq:rieszsplit}, $\|J_n(\chi v)\|_{L^2(\dd\mu)}\le C\|v\|_{H^{-1/2}}$, since $|\xi|^{-1}$ is locally integrable at zero, where $|\widehat{\omega\chi v}|\le C\|v\|_{H^{-1/2}}$ by compact support.
For $a=1$ differentiate $Sg(x)=\int_0^{2\pi} g(\beta(x,\vartheta))\dd\vartheta$, where $\beta$ gives the endpoints of the oriented ray through $x$ in direction $\vartheta$.
The resulting weights $\pa_x\beta$ on first derivatives of $g$ can be written in terms of $x$ and the entry point $s$ using the direction at $x$ of the geodesic from $s$.
The endpoint map is uniformly $C^4$, so the localized weights have three bounded $x$ derivatives uniformly in $s$.
Their Fourier coefficients in $x$ on a fixed square are thus bounded by $C(1+|l|)^{-3}$, $l\in\Z^2$.
Apply the case $a=0$ with a larger cutoff to each term.
Multiplication by the corresponding exponential costs at most $C(1+|l|)^{1/2}$ in $H^{1/2}$, so the series converges and gives \eqref{eq:backprojection}.
By \eqref{eq:rieszsplit} we have
\begin{equation*} \mathcal I\big(\omega(n_1-n_2)\big)=\frac{\chi}{2\omega}N_n(n_1-n_2)-\frac{\chi}{\omega}R_n^0(n_1-n_2)+(1-\chi)\mathcal I\big(\omega(n_1-n_2)\big). \end{equation*}
Let $c_1|D|\mathcal I=\mathrm{Id}$ and set $Tg=c_1|D|\big(\chi Sg/(2\omega)\big)$.
Applying $c_1|D|$ to the preceding identity gives
\begin{equation}\label{eq:pinversion}
 \begin{aligned}
 \omega(n_1-n_2)&=T J_n(n_1-n_2)+\mathcal E(n_1-n_2),\\
 \|\mathcal E(n_1-n_2)\|_{H^{1/2}}&\le C\|n_1-n_2\|_{H^{-1/2}} .
 \end{aligned}
\end{equation}
Indeed $R_n^0:H^{-1/2}\to H^{3/2}$ by interpolation.
The gradient of the exterior term has $H^1$ norm bounded by $C\|n_1-n_2\|_{H^{-1/2}}$ by separation and decay at infinity.
This suffices since $|D|$ is a sum of Riesz transforms applied to first derivatives.
By \eqref{eq:backprojection} and interpolation,
\begin{equation}\label{eq:raycut}
 \|Tg\|_{H^{-1/2}}\le C\|g\|_2,\qquad
 \|Tg\|_2\le C\|g\|_2^{1/2}\|g\|_{H^1}^{1/2},\qquad
 \|Tg\|_{H^{1/2}}\le C\|g\|_{H^1}.
\end{equation}

For small data errors we need a direct comparison of the normal operator with products of point-source fields.
For $x$ in the larger interior disk and $y\in\Sigma$, denote by $\mu(x,y)$ the absolute normal component of the initial unit tangent at $y$.
Set
\begin{equation*}
   P=a_n e^{\ii k d_n+\ii\pi/4},\qquad
   P_c=(a_n+b_n/(\ii k))e^{\ii k d_n+\ii\pi/4},\qquad
   \widetilde P=\mu P .
\end{equation*}
We regard these kernels as operators in $y$.
The factor $\mu$ will cancel the boundary weight in the stationary phase calculation.

We first estimate the squared modulus of the oscillatory integral over a short arc.
To avoid a logarithmic loss in Schur's test, we keep track of the distance between the two interior points.

For distinct $x,z$ in the larger interior disk, write
\begin{equation*}
 \rho=|x-z|,\qquad \phi(y)=d_n(x,y)-d_n(z,y),\qquad
 \psi=\phi/\rho,\qquad y\in\Sigma .
\end{equation*}
The critical points $y_\pm$ of $\phi$ are the endpoints of the geodesic through $x,z$, since equality of the tangential components at entry implies equality of the inward directions.
The endpoints are uniformly separated.
Indeed, the straight exterior segments bound the length of the geodesic below, and minimality bounds it above by a constant times the chord length.
The exterior segments also give $\mu_\pm=\mu(x,y_\pm)=\mu(z,y_\pm)\ge c>0$.
Cover $\Sigma$ by arcs whose slight enlargements each contain at most one endpoint of any such geodesic.
Set $\lambda=k\rho$, $s=\rho\sqrt\lambda$ and
\begin{equation*}
 \mathfrak b(\lambda,s)=\lambda^{-1/4}+\min(s^{1/3},s^{-1/3}).
\end{equation*}

\begin{lemma}\label{lem:finitephase}
Let $A$ and $B$ be supported in one of these arcs, with $A$ real and $\|A\|_{C^3}+\|B\|_{C^1}\le C_0$.
For $\lambda\ge1$ the integral $I=\int_\Sigma e^{\ii k\phi}(A+k^{-1}B)\dd s_y$ satisfies
\begin{equation}\label{eq:morse}
 \left||I|^2-\frac{2\pi}{\lambda}
       \sum_{\pm}\frac{A(y_\pm)^2}{|\psi''(y_\pm)|}\right|
 \le C\left(\lambda^{-2}\mathfrak b(\lambda,s)+(k\lambda)^{-1}\right),
\end{equation}
where the derivatives are taken in arc length and $C$ is uniform in $x,z,n,k$ for fixed $C_0$.
\end{lemma}
\begin{proof}
We first compute the second derivative at either endpoint.
For the ray from that endpoint let $c(t),j(t)$ be the Jacobi solutions with initial data $(1,0),(0,1)$.
The transverse Hessian of the distance to the point at length $t$, evaluated at entry, is $c(t)/j(t)$ by the Jacobi field $c(u)-c(t)j(u)/j(t)$.
The boundary curvature terms cancel in the difference of the Hessians.
Projecting onto the transverse direction and using the Wronskian identity give
\begin{equation}\label{eq:secondphase}
       |\phi''(y_\pm)|=\mu_\pm^2
                       \frac{j_{xz}}{j_{y_\pm x}j_{y_\pm z}} .
\end{equation}
Since $j_{xz}\sim\rho$, both critical points of $\psi$ are uniformly nondegenerate.
The $C^5$ bounds for the distance away from the diagonal give $\|\psi\|_{C_y^4}\le C$ by the mean value theorem and $\|\psi\|_{C_y^5}\le C/\rho$.
As $z=x+\rho\theta$ tends to $x$, the limiting phase $-\nabla_xd_n(x,y)\cdot\theta$ has just two critical points, since the direction from $x$ to $y$ parametrizes the circle diffeomorphically.
Compactness thus bounds $|\psi'|$ away from zero outside fixed small neighborhoods of the critical points.
Two integrations by parts there give $O(\lambda^{-2})$ for the integral with amplitude $A$.
For $B$ one integration by parts suffices.

It remains to consider an arc meeting a critical neighborhood, which is unique by the choice of the cover.
Denote the critical point by $y_0$ and write $t$ for arc length, $t_0$ for the coordinate of $y_0$ and $\sigma=\operatorname{sgn}\psi''(t_0)$.
Use the increasing coordinate $u$ given by $\psi(t)-\psi(t_0)=\sigma u^2/2$.
With $r=t-t_0$ we have
\begin{equation*}
 \frac{u}{r}=\left(2\sigma\int_0^1(1-v)\psi''(t_0+vr)\dd v\right)^{1/2},
 \qquad
 u'(t)=
 \frac{\sigma\int_0^1\psi''(t_0+vr)\dd v}{u/r}.
\end{equation*}
Both quantities are bounded away from zero and have uniform $C^2$ bounds and $C^3$ bounds of order $1/\rho$.
Thus $g(u)=A(t(u))t'(u)$, localized by a fixed even cutoff equal to one near zero, satisfies
\begin{equation*}
 \|g\|_{C^2}+\rho\|g\|_{C^3}\le C,\qquad
 g(0)=A(y_0)/\sqrt{|\psi''(y_0)|}.
\end{equation*}
The transformed amplitude for $B$ has bounded $C^1$ norm.
Splitting at $|u|=\lambda^{-1/2}$ and integrating once by parts on the outer intervals bounds its contribution to $I$ by $C k^{-1}\lambda^{-1/2}$.

We show that for some bounded real $b_1$,
\begin{equation*}
 \left(\frac{\lambda}{2\pi}\right)^{1/2}e^{-\ii\sigma\pi/4}
 \int e^{\ii\sigma\lambda u^2/2}g(u)\dd u
 =g(0)+\frac{\ii b_1}{\lambda}
      +O\big(\lambda^{-1}\mathfrak b(\lambda,s)\big).
\end{equation*}
First let $s\ge1$.
Subtract the quadratic Taylor polynomial of $g$ times a fixed even cutoff equal to one near zero.
The Fresnel integral gives the first two terms with $b_1=\sigma g''(0)/2$.
On a dyadic interval $|u|\sim d$, the remainder has derivatives of orders $j=0,1,2$ bounded by $Cd^{2-j}\min(1,d/\rho)$.
Rescaling by $d$ and estimating directly or integrating by parts twice gives, for $\zeta=d\sqrt\lambda$, the bound
\begin{equation*}
 C\sqrt\lambda\,d^3\min(1,d/\rho)\min(1,(\lambda d^2)^{-2})
 =C\lambda^{-1}\min(1,\zeta/s)\min(\zeta^3,\zeta^{-1}).
\end{equation*}
Since $\min(1,\zeta/s)\le(\zeta/s)^{1/2}$, the dyadic sum is $O(\lambda^{-1}s^{-1/2})$.

For $s<1$ we may assume $\rho$ small, since otherwise $\lambda$ is bounded.
Use as parameter $t$ the initial angle at $x$ of the ray to $y$.
This change of variables and its inverse have bounded $C^4$ norms, and the real amplitude including the Jacobian is bounded in $C^3$.
In this parameter $\psi_0=-\nabla_xd_n(x,y)\cdot\theta$ is a shifted cosine times $\sqrt{n(x)}$.
Taylor's formula in $x$, using two spatial and three angular derivatives of $d_n$, gives $\|\psi-\psi_0\|_{C^3}\le C\rho$.
In this angular coordinate we use only a uniform $C^4$ bound for $\psi$.
The smooth reference phase $\psi_0$ supplies the additional derivative for the quadratic expansion.
Let $g,g_0$ be the transforms of the same amplitude under the two Morse changes of variables, with the same cutoff in $u$.
Then
\begin{equation*}
  \|g_0\|_{C^3}+\|g\|_{C^2}\le C,\qquad
  \|g-g_0\|_{C^1}\le C\rho .
\end{equation*}
Indeed, the two critical angles differ by $O(\rho)$.
After centering at these angles the second phase derivatives differ by $O(\rho)$ in $C^1$, by the preceding estimate and the smoothness of $\psi_0$.
The two integral formulas for the coordinate change give an $O(\rho)$ difference in $C^1$ for the first derivatives of the coordinate maps.
Their inverses therefore differ by $O(\rho)$ in $C^2$, giving the asserted amplitude bounds.

For $g_0$ the preceding quadratic expansion applies with $\min(1,d/\rho)$ replaced by $C d^{1/2}$, giving an error $O(\lambda^{-5/4})$.
For $g-g_0$ subtract the affine Taylor polynomial times the even cutoff.
The linear term integrates to zero.
On $|u|\sim d$ the remainder is bounded by $C\rho d$, and its derivatives of orders $j=0,1,2$ are bounded by $Cd^{2-j}$.
The two bounds, used respectively for direct integration and two integrations by parts, give a total normalized error at most
\begin{equation*}
 C\lambda^{-1}\left(
 s\sum_{\zeta\le s^{-1/3}}\zeta^2+
 \sum_{\zeta>s^{-1/3}}\zeta^{-1}\right)
 \le C\lambda^{-1}s^{1/3}.
\end{equation*}
This gives the expansion with $b_1=\sigma g_0''(0)/2$, since the leading coefficient $g(0)$ is invariant under the change of parameter.
In both ranges $g(0)$ and $b_1$ are real, so their cross term vanishes in the squared modulus.
The remaining terms in $I$ are $O(\lambda^{-2}+k^{-1}\lambda^{-1/2})$.
Their products with the leading term are $O(\lambda^{-5/2}+(k\lambda)^{-1})$, which proves \eqref{eq:morse}.
\end{proof}

We now compare products of point-source fields with the normal operator.

\begin{lemma}\label{lem:stationary}
For real $v\in L^2(B_1)$, set $Z_k(v)=\sqrt k\,\|P_c^*vP_c\|_{\HS}$.
Then
\begin{equation}\label{eq:stationary}
   \|v\|_{H^{-1/2}}\le C\big(Z_k(v)+k^{-1/2}\|v\|_2\big).
\end{equation}
If $v$ is bounded, then, for every real smooth $g$ supported in the larger disk,
\begin{equation}\label{eq:testnormal}
 |\langle N_n v,g\rangle|\le C Z_k(v)
 \left(\iint\frac{|g(x)g(z)|}{|x-z|}\dd x\dd z\right)^{1/2}
       +C k^{-1}\|v\|_\infty\|g\|_1 .
\end{equation}
\end{lemma}
\begin{proof}
Choose smooth nonnegative $\chi_l$ supported on the arcs in Lemma~\ref{lem:finitephase} with $\sum_l\chi_l^2=1$ on $\Sigma$.
For $U=P_c$ or $\widetilde P$ define
\begin{equation*}
 B_U(x,z)=k\sum_l\left|\int_\Sigma\chi_l(y)U(x,y)
                      \overline{P_c(z,y)}\dd s_y\right|^2 .
\end{equation*}
Expansion of the squares, Cauchy--Schwarz and $0\le\sum_l\chi_l(y)\chi_l(y')\le1$ give
\begin{equation}\label{eq:positive}
   |\langle B_U v,g\rangle|
       \le Z_k(v)\left(k\sum_l
        \|\sqrt{\chi_l}\, U^*g U\sqrt{\chi_l}\|_{\HS}^2\right)^{1/2}.
\end{equation}
For $U=P_c$, $g=v$, this is bounded by $Z_k(v)^2$.

For the integrals in $B_U$, the leading amplitudes in Lemma~\ref{lem:finitephase} are
\begin{equation*}
 A_l(y)=\chi_l(y)a_n(x,y)a_n(z,y)
 \quad\text{and}\quad \mu(x,y) A_l(y)
\end{equation*}
for $U=P_c$ and $\widetilde P$, respectively.
They have bounded $C^3$ norms, and the terms containing $b_n$ have $C^1$ norms bounded by $C/k$.
Combining \eqref{eq:morse} with \eqref{eq:secondphase} and $\sum_l\chi_l^2=1$ gives
\begin{align}
 B_{P_c}(x,z)&=\frac{\mu_+^{-2}+\mu_-^{-2}}{32\pi j_{xz}}+E_1(x,z),
                                                        \label{eq:weightedkernel}\\
 B_{\widetilde P}(x,z)&=\frac{N_n(x,z)}{32\pi}+E_2(x,z).\notag
\end{align}
For $k\rho\ge1$ both errors are bounded by $C(k\lambda^{-2}\mathfrak b(\lambda,s)+\lambda^{-1})$.
For $k\rho<1$ the bound is $C(k+\rho^{-1})$.
Integrating the latter bound over $\rho<1/k$ costs $C/k$.
For $\rho\ge1/k$, the radial integral of the first term in the error is bounded by
\begin{equation*}
 \frac Ck\int_{1/k}^{C}\mathfrak b(\lambda,s)\frac{\dd\rho}{\rho}
 \le\frac Ck\left(
 \int_1^\infty\lambda^{-1/4}\frac{\dd\lambda}{\lambda}
 +\int_0^\infty\min(s^{1/3},s^{-1/3})\frac{\dd s}{s}\right)
 \le\frac Ck,
\end{equation*}
since $s=k^{1/2}\rho^{3/2}$.
The term $\lambda^{-1}$ has the same integral bound.
Hence $E_1$ and $E_2$ have Schur norms bounded by $C/k$.
By Santal\'o's formula the leading quadratic form in \eqref{eq:weightedkernel} is
\begin{equation*}
 \frac1{32\pi}\int\frac{|J_n v(s,\eta')|^2}{1-(\eta')^2}\dd s\,\dd\eta',
\end{equation*}
since the entry weights for the two orientations are $\mu_\pm^{-2}$.
This gives \eqref{eq:stationary} by \eqref{eq:xray} and \eqref{eq:positive}.
For $U=\widetilde P$ the squared second factor in \eqref{eq:positive} has kernel bounded by $C/|x-z|$ by the same calculation with $\widetilde P$ on both sides.
The second kernel formula and the Schur bound give \eqref{eq:testnormal}.
\end{proof}

\subsection{Stability estimates}

\begin{proof}[Proof of \eqref{eq:singlemain} and \eqref{eq:band} in Theorem~\ref{thm:simple}]
Write $Y_0=\eta/k$, $X=\|n_1-n_2\|_2$, $Z=\|n_1-n_2\|_\infty$ and $H=\|n_1-n_2\|_{H^{-1/2}}$.
It suffices to consider $k$ large and $\eta$ small.
Interpolation with the uniform $H^5$ bound and \eqref{eq:interpol} give
\begin{equation}\label{eq:absorbX}
   X^{11/10}\le C H,\qquad Z\le C X^{5/6},
          \qquad \|n_1-n_2\|_{C^j}\le C X^{(5-j)/6},\quad j=1,2.
\end{equation}
Take $n=n_1$ in \eqref{eq:pinversion} and Lemma~\ref{lem:stationary}.
By \eqref{eq:taylorcut} applied to $\omega (n_1-n_2)$ and Fourier inversion on $|\xi|\le2R$,
\begin{align}
 X&\le C\left(\|P_R TJ_n (n_1-n_2)\|_2+H+R^{-m}\right),\label{eq:cutX}\\
 Z&\le C\left(\|P_R TJ_n (n_1-n_2)\|_\infty+R^{1/2}H+R^{-m}\right).
                                                        \label{eq:cutZ}
\end{align}
We first estimate $H$ and $X$ in the two error ranges.
A common choice of the cutoff radius will then give the bound for $Z$.

\noindent\emph{The case $\eta\ge k^{-1}$.}
Since $D\le2\eta$ in Lemma~\ref{lem:phaseband}, $X$ is small.
By \eqref{eq:absorbX}, $n_t=(1-t)n_1+tn_2$ defines a simple metric for $0\le t\le1$.
The first variation of the travel time with fixed endpoints gives
\begin{equation}\label{eq:variationtime}
 \begin{aligned}
  2w&=\int_0^1 J_{n_t}(n_1-n_2)\dd t,\qquad J_{n_1}(n_1-n_2)=2u+2v+g_2,\\
  \|g_2\|_{H^1}&\le C\|n_1-n_2\|_{C^1}\|n_1-n_2\|_{C^2}\le C X^{7/6}.
 \end{aligned}
\end{equation}
On the fixed parameter interval $[0,1]$, the geodesic and its velocity change by $O(\|n_1-n_2\|_{C^1})$ and their first endpoint derivatives by $O(\|n_1-n_2\|_{C^2})$.
These bounds follow from the geodesic and variational equations, Gronwall's inequality and uniform invertibility of the endpoint map.
Differentiating the ray integral of $(n_1-n_2)/n_t$ yields \eqref{eq:variationtime}, since rays near the diagonal miss $\supp(n_1-n_2)$.
As $X^{7/6}=o(H)$ by \eqref{eq:absorbX}, \eqref{eq:xray} and \eqref{eq:clipping} give $H\le C(Y_0+\eta^{m+1})$.
Applying the three estimates in \eqref{eq:raycut} to $u,v,g_2$, respectively, we obtain from \eqref{eq:cutX}
\begin{equation*}
 X\le C\left(R^{1/2}Y_0+\eta^{m+1/2}+H+R^{-m}\right).
\end{equation*}
Taking $R=Y_0^{-1/(m+1/2)}$ gives $X\le C(Y_0^{m/(m+1/2)}+\eta^{m+1/2})$.

\noindent\emph{The case $\eta<k^{-1}$.}
By \eqref{eq:prelim}, $X\le C k^{-8/5}$.
Write $W_i=W_{n_i}$.
By \eqref{eq:wkbrem}, Lemma~\ref{lem:synthesis} and $W_1-W_2=k^2R_{n_1}(k)(n_1-n_2)W_2$,
\begin{align*}
  &\|W_1-P_c\|_{\HS}\le C k^{-3/2},\qquad
           \|P_c\|_{\op}+\|W_1\|_{\op}\le C k^{-1/2},\\
  &\|(n_1-n_2)W_i\|_{\HS}+\|(n_1-n_2)P_c\|_{\HS}\le CX,\qquad
           \|W_1-W_2\|_{\HS}\le C kX .
\end{align*}
In \eqref{eq:star} with $D=3$, replace $W_2$ by $W_1$ and then both factors by $P_c$.
After multiplication by $\sqrt k$, the first replacement contributes at most $CkXZ$.
For the other two, pair the Hilbert--Schmidt error with either $\|(n_1-n_2)W_1\|_{\HS}$ or $Z\|W_1\|_{\op}$, and similarly for $P_c$.
Since $X\le CZ$, we obtain
\begin{equation}\label{eq:sharptransfer}
 Z_k(n_1-n_2)\le C\left(Y_0+kXZ+\min(k^{-1} X,k^{-3/2}Z)\right).
\end{equation}
By \eqref{eq:absorbX}, $kXZ\le CkX^{11/15}H\le C k^{-13/75}H$.
Combining \eqref{eq:stationary} and \eqref{eq:sharptransfer} and absorbing this term gives $H\le C(Y_0+k^{-1/2}X)$.
By Plancherel's identity and \eqref{eq:taylorcut}, $X\le C(R^{1/2}H+R^{-m})$ for all $R\ge1$.
Taking $R=ck$ with $c$ sufficiently small in the bound for $H$ gives $H\le C(Y_0+k^{-m-1/2})$ after absorption.
Taking $R=(Y_0+k^{-m-1/2})^{-1/(m+1/2)}$ in the bound for $X$ now gives $X\le C(Y_0^{m/(m+1/2)}+k^{-m})$.

\noindent\emph{The maximum norm.}
Combining the two cases gives
\begin{align}
 H&\le C\left(Y_0+\eta^{m+1}+k^{-m-1/2}\right),\label{eq:singlegain}\\
 X&\le C\left(Y_0^{m/(m+1/2)}+\eta^{m+1/2}+k^{-m}\right).\notag
\end{align}
Set $\rho=\max(Y_0^{1/(m+3/2)},\eta,k^{-1})$.
Then $X\le C\rho^m$ and $H\le C\rho^{m+1/2}$.
We take $R=c/\rho$ with $0<c<1$ fixed below, assuming $\rho\le c$ since the a priori bound suffices otherwise.
In \eqref{eq:cutZ}, $R^{1/2}H+R^{-m}\le C_c\rho^m$.

Let $K_R$ and $L_{R,j}$ be the kernels of $P_R|D|$ and $P_R D_j/|D|$ with $D_j=-\ii\pa_j$.
Summing the rescaled kernel bounds on dyadic annuli up to radius $2R$ gives
\begin{equation*}
 |K_R(z)|\le C R^3(1+R|z|)^{-3},\qquad
 |L_{R,j}(z)|\le C R^2(1+R|z|)^{-2}.
\end{equation*}

For $\eta\ge k^{-1}$ use \eqref{eq:variationtime}.
By \eqref{eq:raycut} and Fourier inversion the contributions of $u$ and $g_2$ are bounded by $C(R^{3/2}Y_0+R^{1/2}H)$.
For $v$ write $P_R|D|=\sum_j L_{R,j}*D_j$ and differentiate $\chi Sv/(2\omega)$.
The derivatives are bounded by $C\int_0^{2\pi}(|v|+|\nabla v|)(\beta(x,\vartheta))\dd\vartheta$ on the interior disk and vanish outside.
The integral of $|L_{R,j}(x_0-x)|$ along a ray is at most $CR$, since bounded length and curvature give a bounded number of graph pieces on which we integrate $CR^2(1+R|t|)^{-2}$.
Santal\'o's formula and \eqref{eq:clipping} give $\|P_R Tv\|_\infty\le CR(\|v\|_1+\|\nabla v\|_1)\le CR\eta^{m+1}$.
Thus \eqref{eq:cutZ} gives $Z\le C_c\rho^m$.

For $\eta<k^{-1}$ apply \eqref{eq:testnormal} with $g(x)=K_R(x_0-x)\chi(x)/(2\omega(x))$.
Since $\|g\|_1\le CR$ and $\|g\|_\infty\le CR^3$, splitting at $|x-z|=1/R$ bounds the double integral by $CR^3$.
By \eqref{eq:cutZ}, \eqref{eq:sharptransfer} and $R^{3/2}Y_0\le\rho^m$,
\begin{equation*}
 Z\le C_c\rho^m+C\left(R^{3/2}kX+(R/k)^{3/2}+R/k\right)Z .
\end{equation*}
Here $R/k\le c$ and $\rho\le k^{-2/(m+3/2)}$, so
\begin{equation*}
 R^{3/2} kX\le Cc^{3/2} k\rho^{m-3/2}
             \le Cc^{3/2}\rho^{(2m-9)/4}.
\end{equation*}
Since $m\ge5$, choosing $c$ small absorbs all terms involving $Z$.
This gives $Z\le C_c\rho^m$ in both cases and proves \eqref{eq:singlemain} since $k\sim K$.

\noindent\emph{The frequency interval.}
For $Q<BK$, choose $k\in I_K$ with $e(k)\le\delta_K$ and apply \eqref{eq:singlemain} to obtain \eqref{eq:band}.
For $Q\ge BK$, apply Corollary~\ref{cor:small} with $E=I_K$.
Plancherel's identity and Fourier inversion give
\begin{equation*}
   \|P_{cQ}(n_1-n_2)\|_2+Q^{-1}\|P_{cQ}(n_1-n_2)\|_\infty
                      \le C X_{1/2}(2cQ)\le C e^{-c'Q}.
\end{equation*}
The tails in both norms are bounded by $C Q^{-m}$ by \eqref{eq:taylorcut}.
\end{proof}

\subsection{Optimality of the stability estimates}

We may replace $\mathcal S$ by $\mathcal S\cup\mathcal S_\varepsilon$ and decrease $\gamma$ if necessary.
Each pair below satisfies the error bound throughout $I_K$.
The first construction also shows that the powers of $Q$ in the $L^2$ estimates of Theorem~\ref{thm:stability} are optimal.

\begin{lemma}\label{lem:tail}
Let $s=2,5/2$ or $m$.
For $K\ge K_*>k_->0$ and $0<\delta\le1$ there are uniformly nontrapping media with bounded $C^{1,1}$ norms and $\|n_i-1\|_{H^s}\le1$ such that
\begin{equation}\label{eq:lowerfar}
                  \Delta_K\le\delta,\qquad \|n_1-n_2\|_2\ge cQ^{-s}.
\end{equation}
For $s=m$ the media can be chosen in $\mathcal S_\varepsilon$.
\end{lemma}
\begin{proof}
Take $n_N^\pm=1\pm a N^{-s}\psi(\rho)\cos(N\theta)$, $N\in\N$, in polar coordinates, with $\psi$ real, smooth, nonzero and supported in $1/8<\rho<1/4$.
On this fixed annulus the angular frequencies $\pm N$ give $O(a)$ bounds on the $C^{1,1}$ and $H^s$ norms of the contrasts and, when $s=m$, on their $C^{\ell,\beta}$ norms.
Choose $a>0$ small.
Then $2n_N^\pm+x\cdot\nabla n_N^\pm\ge1$, so $x\cdot\xi$ increases at unit rate or faster along the zero energy trajectories of $|\xi|^2-n_N^\pm$.
This gives a uniform escape time.
Moreover $\|n_N^+-n_N^-\|_2\sim aN^{-s}$.

A rotation of both directions by $\pi/N$ interchanges the media.
Hence a Fourier coefficient of the data difference at indices $j,l$ vanishes unless $j+l$ is an odd multiple of $N$.
By \eqref{eq:jacobi} and \eqref{eq:bessel}, the incident mode of order $j$ on the support of $n_N^+-n_N^-$ is bounded by $(k/8)^{|j|}/|j|!$.
The total field there has $L^2$ norm at most $C(1+k)$ times this bound by \eqref{eq:cut}.
Applying \eqref{eq:identity} and summing over $|j|+|l|\ge N$ gives
\begin{equation*}
 e(k)\le C(1+K)^{7/2}\sum_{p\ge N}\frac{(K/4)^p}{p!}
          \le C e^{-cN\log(e+N/K)},\qquad N\ge C_* K ,
\end{equation*}
using $p!\ge(p/e)^p$ for the last step.
Since $Q\log(e+Q/K)\sim K+\log(e+1/\delta)$, taking $N=\lceil A Q\rceil$ with a sufficiently large fixed $A$ proves \eqref{eq:lowerfar}.
\end{proof}

For the remaining terms we use the following consequence of geometrical optics.
For $n_\pm\in\mathcal S_\varepsilon$ let $M_2=\max_\pm\|n_\pm-1\|_{C^2}$ and $w=\tau_{n_+}-\tau_{n_-}$.
Denote by $\mathcal D$ the ordered endpoint pairs whose Euclidean chord meets $\overline B_{1/2}$.
Then
\begin{equation}\label{eq:opticalupper}
 e(k)\le C\left(\|\min(1,k|w|)\|_{L^2(\mathcal D)}
                   +M_2+k^{-1}\right).
\end{equation}
Indeed, on $\mathcal D$ the lengths are bounded below and differ from the chord lengths by $O(M_2)$.
Since the curvature is $O(M_2)$, $j(t)=t+O(M_2)$ by the Jacobi equation.
The leading amplitudes in \eqref{eq:wkb} thus differ by $O(M_2)$.
The leading terms agree on all other chords by simplicity.
With the same cutoff in Lemma~\ref{lem:optics}, the approximations equal $\sqrt k\,G_1$ for $|x-y|\le t_0$ and the free terms cancel in the transition region.
The uniform $O(k^{-3/2})$ bound on $R_n(F+S)$ in $H^2_{1/k}$ near $\Sigma$ gives an $O(k^{-1})$ trace error in $L^2(\Sigma^2)$.
Using $|e^{\ii kw}-1|\le 2\min(1,k|w|)$ and \eqref{eq:transfer} proves \eqref{eq:opticalupper}.

To obtain the lower bounds $\delta^{m+1/2}$ and $\delta^m$ we concentrate the travel time difference on a set of measure $O(\delta^2)$.
Appendix~\ref{app:concentration} proves the following lemma.
\begin{lemma}\label{lem:concentratedtimes}
For every $M>0$ and all sufficiently small $h>0$ there are $n_1,n_2\in\mathcal S_\varepsilon$ with
\begin{equation}\label{eq:concentratedsize}
  \max_i\|n_i-1\|_{C^2}\le C h^{m-2},\quad
  \|n_1-n_2\|_\infty\ge c h^m,\quad
  \|n_1-n_2\|_2\ge c h^{m+1/2}.
\end{equation}
Outside a subset of $\Sigma^2$ of measure at most $C h^2$,
\begin{equation}\label{eq:concentratedtimes}
              |\tau_{n_1}-\tau_{n_2}|\le C h^M .
\end{equation}
\end{lemma}

\begin{proof}[Proof of \eqref{eq:sharp} and \eqref{eq:sharpband} in Theorem~\ref{thm:simple}]
Apply Lemma~\ref{lem:tail} with $s=m$, $k_-=1$ and $K_*=2$.
Since $I_K\subset[1,K]$ and $\|n_1-n_2\|_2\le C\|n_1-n_2\|_\infty$, this gives the lower bound $c Q^{-m}$ in both norms.
For $\delta<e^{-C_0K}$ the two other terms in $\Psi_p(K,\delta,Q)$ are bounded by $CQ^{-m}$ since $Q\le K+\log(e+1/\delta)$.
This proves \eqref{eq:sharpband} in this range by \eqref{eq:band}.
Henceforth $\delta\ge e^{-C_0K}$ and $Q\sim K$.

\noindent\emph{Oscillatory and localized perturbations.}
Let $\psi\in C_c^\infty(B_{1/2})$ be real and nonzero.
Set
\begin{equation*}
   q_{N,0}(x)=a N^{-m}\psi(x)\cos(Nx_1),\qquad
   q_{N,1}(x)=a N^{-m}\psi(Nx),
\end{equation*}
where $a>0$ is a small constant.
For $j=0,1$, choose $N=(K/\delta)^{1/(m+1/2+j)}$ and let $n_\pm=1\pm q_N$ with $q_N=q_{N,j}$.
For $j=0$, integration of the squared cosine gives $\|q_N\|_2\sim aN^{-m}$.
For $j=1$, $\|q_N\|_\infty=aN^{-m}\|\psi\|_\infty$.
These give the first terms in $\Psi_2(K,\delta,K)$ and $\Psi_\infty(K,\delta,K)$, respectively.
If $N>K/8$, these terms are bounded by $C K^{-m}$, so we assume $N\le K/8$.
We prove $e(k)\le Ca\delta+o(\delta)$ uniformly on $I_K$.
If $K\le N^{(m+1+j)/2}$ replace both total fields in \eqref{eq:identity} by plane waves.
By \eqref{eq:cut} each replacement costs $CakN^{-m-j}$ in $L^2(B_1)$.
Since $kN^{-m}$ is bounded, the fields on $\supp q_N$ have $L^2$ norm $O(N^{-j})$.
The resulting error is at most $Ca^2k^{5/2}N^{-2m-2j}$.
Dividing by $\delta=K N^{-m-1/2-j}$ bounds the ratio by $Ca^2N^{(5-m-j)/4}\le Ca^2$.
At $m=5$ and $j=0$ the power of $N$ is zero, so we use the smallness of $a$ in this bound.
For the plane wave term use
\begin{align*}
  \left\|\widehat\psi(k(\widehat x-d)\pm N(1,0))\right\|_{L^2(\ang\times\ang)}
          &\le C(kN)^{-1/2},\\
  \left\|\widehat\psi(k(\widehat x-d)/N)\right\|_{L^2(\ang\times\ang)}
          &\le C(N/k)^{1/2}.
\end{align*}
For the first inequality, on $N/(2k)\le|\widehat x-d|\le2N/k$ the map to $k(\widehat x-d)$ has two inverse branches and Jacobian comparable to $kN$.
On the complement rapid decay suffices since $k$ is polynomially bounded in $N$.
For the second inequality integrate in the relative angle and use rapid decay.
With the factor $N^{-2}$ from scaling for $j=1$, both estimates give $Ca k N^{-m-1/2-j}$ for the plane wave term.

For $K>N^{(m+1+j)/2}$, let $\vartheta$ and $p$ denote the direction angle and signed distance of a chord.
On $\mathcal D$ the endpoint measure is comparable to $\dd\vartheta\dd p$ since $|p|\le1/2<b$.
Let $\mathcal R q_N$ be the Euclidean line integral.
By the first variation in \eqref{eq:variationtime} and the $O(\|q_N\|_{C^1})$ change of the rays in $C^1$, $w=\mathcal R q_N+O(N^{2-2m})$.
For $j=0$ two integrations by parts give $|\mathcal R q_N|\le CaN^{-m}(1+N|\cos\vartheta|)^{-2}$.
For $j=1$ the integral is $O(a N^{-m-1})$ on a set of measure $O(N^{-1})$ and vanishes elsewhere.
By \eqref{eq:opticalupper},
\begin{equation*}
 e(k)\le C\big(aK N^{-m-1/2-j}+K N^{2-2m}+a N^{2-m}+K^{-1}\big)
      \le Ca\delta+o(\delta).
\end{equation*}
Indeed, $KN^{2-2m}/\delta=N^{5/2+j-m}\le N^{-3/2}$, $N^{2-m}/\delta=N^{5/2+j}/K\le1$ and $K^{-1}/\delta\le N^{-1/2}$.
Fixing $a$ small gives the desired pairs.

\noindent\emph{Concentration of travel time differences.}
If $K<\delta^{-m}$, then $\delta/K>\delta^{m+1}$ and the first terms of $\Psi_2$ and $\Psi_\infty$ dominate $\delta^{m+1/2}$ and $\delta^m$, respectively.
It remains to consider $\delta^{-m}\le K\le\delta^{-1/d_0}$.
Take $M>1+1/d_0$ and $h=c_0\delta$ in Lemma~\ref{lem:concentratedtimes}.
By \eqref{eq:opticalupper},
\begin{equation*}
 \sup_{k\in I_K}e(k)\le C_M\big(h+Kh^M+h^{m-2}+K^{-1}\big).
\end{equation*}
The last three terms are $o(\delta)$ uniformly.
Choosing $c_0$ small gives an error at most $\delta$, and \eqref{eq:concentratedsize} yields both lower bounds.

Taking the largest of the three lower bounds and using \eqref{eq:singlemain} gives, in the range of \eqref{eq:sharp},
\begin{equation*}
 c\Psi_p(K,\delta,K)\le\Omega_p(I_K,\delta)
     \le\Omega_p(\{k\},\delta)\le C\Psi_p(K,\delta,K),
\end{equation*}
which proves \eqref{eq:sharp} and completes \eqref{eq:sharpband}.
The same examples satisfy the mean error bound.
\end{proof}

\section{Instability at high frequencies}\label{sec:counter}

We construct a nontrapping medium in which a ray along the axis of a thin strip passes through a sequence of conjugate points.
We place signed copies of an oscillatory perturbation near these points.
For rays close to the axis of the strip, the phases acquired between successive copies cancel in the far-field identity.
For the remaining rays, the oscillations allow us to eliminate the odd powers of the perturbation by a local change of the field.
We fix the order of cancellation before estimating the dependence of the nonlinear remainder on the wavenumber.

\subsection{Construction of the background medium}

Write $z=(x,y)$ and $\zeta=(\xi,\eta)$.
Fix an integer $R\ge4$ and put $M=2^R$.
Choose $\lambda$ so large that an interval $I$ of length $(M+2)L$, $L=\pi/\lambda$, lies in $(-1/2,1/2)$.
To obtain a background equal to $\sech^2(\lambda y)$ on a thin strip with arbitrarily small $H^{5/2}$ contrast, we average over dyadic widths.
Choose smooth cutoffs $0\le\chi_i\le1$ equal to one on $I$ and $[-1,1]$, respectively, with $\supp(\chi_1(x)\chi_2(y/w_0))\Subset B_{1/2}$ for some $0<w_0<1$.
Set $w_j=2^{-j}w_0$ and
\begin{equation*}
 \psi_v(y)=\chi_2(y/v)(\sech^2(\lambda y)-1),\qquad
 n_0(z)=1+\frac{\chi_1(x)}{P_*}\sum_{j=1}^{P_*}\psi_{w_j}(y).
\end{equation*}
Then $n_0=\sech^2(\lambda y)$ on $I\times(-w_*,w_*)$ with $w_*=w_{P_*}$.
The double zero at $y=0$ gives $\psi_v(y)=v^2 F_v(y/v)$ with $F_v$ uniformly smooth and supported in a fixed interval.
Since $\widehat \psi_v(\eta)=v^3\widehat F_v(v\eta)$, for $0<v\le u\le w_0$,
\begin{equation*}
 |\langle \psi_u,\psi_v\rangle_{H^{5/2}(\R)}|
 \le (v/u)^3\int_\R (u^2+s^2)^{5/2}
      |\widehat F_u(s)\widehat F_v(vs/u)|\dd s
 \le C_R(v/u)^3 .
\end{equation*}
Summation and the tensor product bound give $\|n_0-1\|_{H^{5/2}(\R^2)}^2\le C_R/P_*$.
By Sobolev embedding we can arrange
\begin{equation}\label{eq:tiny}
  \|n_0-1\|_{H^{5/2}}+\|n_0-1\|_{C^1}<2^{-R-2}\eps,\qquad
  1/2<n_0\le1,\qquad 2n_0+z\cdot\nabla n_0\ge3/2 .
\end{equation}
A sufficiently small $C^1$ contrast also ensures that the rays are embedded and escape uniformly.
Indeed, for $n$ close to one in $C^1$ and equal to one outside $B_{1/2}$, we have $H_p(z\cdot\zeta)=2n+z\cdot\nabla n\ge1$ on $p=|\zeta|^2-n=0$.
The time spent in $B_1$ is therefore uniformly bounded.
Since $\dot\zeta=\nabla n$, the total variation of $\zeta$ is at most $C\|\nabla n\|_\infty$.
The velocity therefore has a positive component in the incoming direction.

The map
\begin{equation*}
 (x,y)\longmapsto\lambda^{-1}
 \big(\cos(\lambda x)\sech(\lambda y),
      \sin(\lambda x)\sech(\lambda y),\tanh(\lambda y)\big)
\end{equation*}
is a local isometry onto part of a sphere and embeds each substrip of length less than $2L$.
A half turn on a great circle close to the equator takes $(x,y)$ to $F(x,y)=(x+L,-y)$ for $\xi>0$, and to $F^{-1}(x,y)$ for $\xi<0$.
The new momentum is $(\xi,-\eta)$.
Equatorial points a distance $L$ apart are conjugate.

Choose $0<\delta<1/8$ so small that $(1-4\delta)^2>\sech^2(\lambda w_*/2)$.
If a ray on $p_0=|\zeta|^2-n_0=0$ meets the strip with $|\xi|\ge1-4\delta$, it stays in $|y|<w_*/2$ while crossing $I$.
Indeed, $\xi$ is constant there and $\eta^2=\sech^2(\lambda y)-\xi^2$ excludes both edges of this smaller strip.
The total variation bound on $\zeta$ ensures that $\xi$ keeps its sign globally, so the ray crosses $I$ only once.
Choose disjoint patches $U_i=F^iU_0$, $0\le i<M$, centered on the equator, with closures inside the strip, fixed margins at both ends, horizontal widths less than $L/4$ and $n_0\ge1-\delta/2$ on their closures.
Thus
\begin{equation}\label{eq:offcone}
 p_0=0,\quad z\in\bigcup_i\overline U_i,\quad |\xi|\le1-\delta
       \quad\Longrightarrow\quad |\eta|\ge c_\delta>0 .
\end{equation}
If $|\xi|>1-\delta$ at one visit to the patches, all visits have the same $\xi$, in either time direction.

Choose a closed disk $D_0\Subset U_0$ disjoint from the equator and a nonzero real $\chi\in C_c^\infty(D_0^\circ)$.
For $N\ge1$ set
\begin{equation*}
 q(z)=\chi(z)\cos(Ny),\qquad q_i=q\circ F^{-i},\qquad
 Q_N=\sum_{i=0}^{M-1}\sigma_i q_i,\qquad n_b=n_0+bQ_N .
\end{equation*}
The signs $\sigma_0,\ldots,\sigma_{M-1}$ form the sequence $W_R$ given by $W_0=(1)$, $W_{j+1}=(W_j,-W_j)$.
The supports of the copies are disjoint and contained in a compact subset of $\{n_0<1\}$.
Translation in frequency yields
\begin{equation}\label{eq:qbounds}
 \|Q_N\|_2\sim 1,\qquad \|Q_N\|_{H^{5/2}}\le C_R N^{5/2},\qquad
 \|Q_N\|_{C^j}\le C_{R,j} N^j .
\end{equation}
The Fourier mass outside $2N/3\le|\zeta|\le4N/3$ decays faster than every power of $N^{-1}$.
For $|b|\le N^{-3}$ and $N$ large depending on $R$, the $C^2$ norms are uniformly bounded, $1/2<n_b\le1$, and $2n_b+z\cdot\nabla n_b\ge1$.
The rays remain embedded and escape uniformly.
The equatorial conjugate points persist since $Q_N$ vanishes near the equator.

\subsection{Cancellation of odd variations}

The next identity cancels the contributions from all ordered visits with the same multiplicities.

\begin{lemma}\label{lem:signs}
If $\mu_1,\ldots,\mu_s$ are positive integers with odd sum $d<2R$, then
\begin{equation}\label{eq:word}
 \sum_{0\le j_1<\cdots<j_s<M}
           \sigma_{j_1}^{\mu_1}\cdots\sigma_{j_s}^{\mu_s}=0 .
\end{equation}
\end{lemma}
\begin{proof}
Give noncommuting variables $X_j$ weight $j$ and form the ordered product
\begin{equation*}
 \mathcal P_\ell=\prod_{\sigma\ {\rm in}\ W_\ell}
      \left(1+\sum_{j=1}^{2R-1}\sigma^j X_j\right).
\end{equation*}
The sum in \eqref{eq:word} is the coefficient of $X_{\mu_1}\cdots X_{\mu_s}$ in $\mathcal P_R$.
Let a bar send $X_j$ to $(-1)^jX_j$ and put $\mathcal D_\ell=\mathcal P_\ell-\overline{\mathcal P_\ell}$, $\mathcal E_\ell=(\mathcal P_\ell+\overline{\mathcal P_\ell})/2$.
Then
\begin{equation*}
 \mathcal P_{\ell+1}=\mathcal P_\ell\overline{\mathcal P_\ell},
 \qquad \mathcal D_{\ell+1}=[\mathcal D_\ell,\mathcal E_\ell-1].
\end{equation*}
All terms of $\mathcal E_\ell-1$ have weight at least two.
Thus $\mathcal D_R$ starts in weight at least $2R+1$.
Its odd coefficients are twice those of $\mathcal P_R$, proving the claim.
\end{proof}

Let $h=1/k$, $P_b=-h^2\Delta-n_b$, $p_b=|\zeta|^2-n_b$, and $G_b=(P_b)_{\rm out}^{-1}=k^2 R_{n_b}(k)$.
Write $P=P_0$, $G=G_0$.
We now use arc length measure on $\ang$ and denote the superpositions of total and incident waves by $V_b$ and $\cH$, respectively.
Let $A_b$ have kernel $u_{n_b}^\infty$.
Define $S_b=I+\alpha_k^{-1}A_b$ with $\alpha_k=(2\pi/k)^{1/2}e^{-\ii\pi/4}$.
On fixed disks, for $|b|\le N^{-3}$ and $N$ large, Lemma~\ref{lem:direct} and the resolvent identity give
\begin{equation}\label{eq:basic}
 \|G_b\|_{L^2\to L^2}\le C h^{-1},\qquad
 \|\pa_b^\ell V_b\|_{\HS}\le C_\ell h^{-\ell-1},
                   \qquad k\ge\max(1,k_-).
\end{equation}
Indeed $V_b=\cH+G_b(n_b-1)\cH$, $\pa_b^\ell V_b=\ell!(G_b Q_N)^\ell V_b$, and $\|\cH\|_{\HS}\le C$.
The same polynomial bounds hold for individual incident directions.
All constants in the construction may depend on $R$ and the chosen background.
We use the upper bound $k\le N^J$ only for the cancellation at $b=0$.
The estimate of the Taylor remainder will be independent of $J$.

\begin{lemma}\label{lem:odd}
For each fixed integer $J\ge3$, any $A>0$ and all odd $1\le d<2R$,
\begin{equation}\label{eq:odd}
 \sup_{N^2\le k\le N^J}
      \|\pa_b^d S_b|_{b=0}\|_{\HS}\le C_{A,J}N^{-A}.
\end{equation}
\end{lemma}
\begin{proof}
For $u=u_{n_0}(\cdot,k,d_1)$, $v=u_{n_0}(\cdot,k,d_2)$, \eqref{eq:identity} with $n_1=n_0$, $n_2=n_b$ and the identity $u_{n_b}=u+bGQ_N u_{n_b}$ yield
\begin{equation}\label{eq:bilin}
 \pa_b^d A_b(-d_2,d_1)|_{b=0}=
 \frac{e^{\ii\pi/4} k^{3/2}d!}{\sqrt{8\pi}}
             \int v Q_N (GQ_N)^{d-1}u\dd z .
\end{equation}
Differentiation here is at $b=0$ for fixed $k$.
For $N^2\le k\le N^J$ we have
\begin{equation}\label{eq:twoscale}
          hN\le N^{-1},\qquad N^{-1}\le h^{1/J}.
\end{equation}
In this proof $\sm$ denotes rapid decay in every fixed local semiclassical Sobolev norm, uniformly over this range and all incident directions for fixed $R,J$.
By \eqref{eq:basic} and elliptic regularity the total fields are polynomially bounded, with semiclassical wavefront set in $p_0=0$ and negligible tails at large momentum.
Multiplication by $q_i$ is a sum of two smooth localizations followed by translations of $\eta$ by $\pm hN$ in the semiclassical Fourier transform.
Each translation tends to zero by \eqref{eq:twoscale}.
Thus the limiting wavefront set can only decrease, and any fixed enlargement of a momentum cutoff suffices for large $N$.
For compact sources $g$ with the preceding bounds,
\begin{equation}\label{eq:prop}
 \WF_h(Gg)\subset\WF_h(g)\ \cup\
      \bigcup_{t\ge0}\Phi^t\big(\WF_h(g)\cap\{p_0=0\}\big),
\end{equation}
where $\Phi^t$ is the $p_0$-flow.
A backward characteristic missing $\WF_h(g)$ reaches the incoming region, where the free outgoing kernel applied to $g+(n_0-1)Gg$ excludes wavefronts.
Propagation of singularities and elliptic regularity give \eqref{eq:prop}, including the large momentum bounds~\cite[Chapters~8 and 12]{Z}.
Here $P$ is fixed apart from the factor $h^2$ in front of the Laplacian.
The bounds \eqref{eq:basic} hold along every admissible sequence, so the wavefront exclusions are uniform on separated compact sets.
Since \eqref{eq:bilin} contains fewer than $2R$ factors $Q_N$, all the momentum cutoffs can be enlarged in finitely many fixed steps.
The polynomial bounds preserve negligible errors under these compositions.

Write $u=u_++u_-+u_0$ on the strip.
Cut off in $x$ inside $I$, leaving fixed margins around the patches and the intervening strips.
Define $u_\pm$ by smooth compactly supported multipliers in $hD_x$, $D_x=-\ii\pa_x$, supported in $\pm\xi\ge1-2\delta$ and equal to one near $\pm\xi\ge1-\delta$ on $p_0=0$.
On a smaller strip still containing the patches and the half turns in $|y|\le w_*/2$, the three components solve the homogeneous equation modulo $\sm$.
Indeed, $n_0$ is independent of $x$ there and the multiplier kernels decay rapidly off the diagonal, so the commutator with the spatial cutoff contributes a negligible term.

\noindent\emph{Directions away from the strip axis.}
For $u_0$, the vertical momentum is bounded away from zero on the patches by \eqref{eq:offcone}.
We remove odd powers of $b$ from the equation by a change of the field supported in the patches.
For integers $0<|a|\le2R$ write $Z_a=e^{\ii aNy}$.
Given a semiclassical pseudodifferential operator $A$ localized in the patches, we can solve
\begin{equation}\label{eq:elim}
               [P,Z_a B]=Z_a A+\sm
\end{equation}
on inputs microlocalized at $p_0=0$, $|\xi|\le1-\delta$ there.
At each stage we use left symbols of compact momentum support with all fixed seminorms bounded by $C_\alpha h^{-l}$ for a common $l$.
Insert a right cutoff equal to one near the indicated set and supported in $|\eta|\ge c_\delta/2$.
Set $D_y=-\ii\pa_y$, $\mu=hN$ and $B=\mu^{-1}\widetilde B$.
The exact identity
\begin{equation*}
 Z_a^{-1}[P,Z_a B]=(2a hD_y+a^2\mu)\widetilde B+\mu^{-1}[P,\widetilde B]
\end{equation*}
reduces the leading symbol equation to division by $2a\eta+a^2\mu$.
Its modulus is at least $|a|c_\delta/2$ on the cutoff for large $N$ since $|a|\le2R$.
If the symbol on the right is $O(h^{-l}N^{-s})$ in every fixed seminorm, the quotient has the same bounds.
When $hD_y$ differentiates the symbol it introduces a factor $h$, and the scaled commutator contributes a factor $h/\mu=N^{-1}$.
The residual symbol is therefore $O(h^{-l}N^{-s-1})$ there.
Since $N^{-s}\le h^{s/J}$ and $\mu^{-1}\le h^{-1}$, asymptotic summation of the successive corrections gives \eqref{eq:elim}.
Equivalently, to obtain any prescribed error $O(h^M)$ we can stop after $s>J(M+l)$ divisions in the equation for $\widetilde B$.
For \eqref{eq:bilin} we increase $M$ in advance by the total polynomial loss in the finitely many remaining compositions.
All kernels may be cut off near the diagonal inside the patches modulo $\sm$.

Work modulo $b^{2R}$.
We seek $B(b)=I+\sum_{j=1}^{2R-1}b^j B_j$ and $\mathcal L(b)=\sum_{1\le l<R} b^{2l}\mathcal L_{2l}$ such that $(P-bQ_N)B(b)=B(b)(P-\mathcal L(b))$ on these inputs, modulo $\sm$ at each order.
With $B_0=I$ this requires
\begin{equation*}
 [P,B_j]=Q_N B_{j-1}-\sum_{1\le 2l\le j}B_{j-2l}\mathcal L_{2l}.
\end{equation*}
Inductively, $B_j$ is a sum of $Z_a$ times localized operators with $0<|a|\le j$ and $a\equiv j\pmod 2$.
Indeed, multiplication on the left by $Q_N$ shifts $a$ by $\pm1$, and composition on the right by $\mathcal L_{2l}$ preserves $a$.
Thus a term with $a=0$ can occur only at even $j$.
Choose $\mathcal L_j$ at even $j$ to cancel that term and use \eqref{eq:elim} on the others.
The finitely many products of symbols still satisfy the stated bounds with a possibly larger $l$.

Extend $u_0$ by a cutoff equal to one near the patches and let $v_b=(I-G\mathcal L(b))^{-1}u_0$, using the finite series modulo $b^{2R}$.
Only even powers occur in $v_b$.
Since $\mathcal L_{2l}$ is pseudodifferential, \eqref{eq:prop} shows inductively that all coefficients of $v_b$ are microlocalized on the patches in $p_0=0$, $|\xi|\le1-\delta$.
In fact, a later visit with $|\xi|>1-\delta$ would force the same momentum at the earlier patch.
Consequently the operator identity applies to $v_b$, and $(P-\mathcal L(b))v_b=Pu_0$ with $B(b)Pu_0=Pu_0+\sm$.
The coefficient $w_j$ of $b^j$ in $B(b)v_b$ for $j\ge1$ is outgoing and satisfies $Pw_j=Q_N w_{j-1}+\sm$ with compactly supported error and $w_0=u_0$.
Applying $G$ recursively gives $w_j=(GQ_N)^ju_0+\sm$ locally.
For odd $d$, $w_d$ is supported in the patches.
Integrating by parts and using $Pv=0$ gives $\int v Q_N w_{d-1}\dd z=\sm$, as desired.

\noindent\emph{The phase after a half turn.}
We next compute the phase on a strip containing two consecutive patches and the intervening rays, with fixed margins.
Let $Pw=\sm$ throughout this strip and let $w$ be polynomially bounded.
Microlocally on $p_0=0$, $\xi\ge1-3\delta$, we have
\begin{equation}\label{eq:half}
 w(Fz)=c(k)w(z)+\sm,\qquad c(k)=-\ii e^{\ii\pi\nu_k},\qquad
 \nu_k=\sqrt{(k/\lambda)^2+1/4}.
\end{equation}
For $\xi\le-1+3\delta$ the same factor applies to $F^{-1}$.
To verify the phase to all orders, embed the two patches and the intervening strip in a spherical chart of length less than $2L$.
For the spherical metric $g$, write $D=\sqrt{-\lambda^{-2}\Delta_g+1/4}$.
Degree $\ell$ spherical harmonics have eigenvalue $\ell+1/2$ for $D$ and parity $(-1)^\ell$ under the antipodal map $\mathcal A$.
Consequently
\begin{equation}\label{eq:spectral}
                  e^{-\ii\pi D}=-\ii\mathcal A^* .
\end{equation}

Extend a spatially cut off copy $w_c$ of $w$ by zero to the sphere, leaving it unchanged near the full half turns in question.
This is possible by confinement in $|y|<w_*/2$ and horizontal monotonicity.
Take $C=\chi_0(hD)$ with $\chi_0$ supported close to $1/\lambda$ and equal to one near this value.
The identity $D^2-\nu_k^2=\lambda^{-2}(-\Delta_g-k^2)$ and $-\Delta_g=-n_0^{-1}\Delta$ give $(D^2-\nu_k^2)w_c=\sm$ near the half turns.
Duhamel's formula yields
\begin{equation*}
 (e^{-\ii\pi D}-e^{-\ii\pi\nu_k})Cw_c
 =-\ii\int_0^\pi e^{-\ii(\pi-t)D}
                 C(D-\nu_k)w_c\,e^{-\ii t\nu_k}\dd t .
\end{equation*}
The symbol of $hD$ is $|\zeta|_g/\lambda$, so time $\pi$ corresponds to optical length $L$.
Choose a target cutoff $A$ near the given covector and a cutoff $B$ equal to one near all backward images of $\supp A$ for $0\le t\le\pi$.
We take $\supp B$ where $w_c=w$, the equation is homogeneous and $\chi_0(|\zeta|_g/\lambda)=1$ in a neighborhood.
Ellipticity of $h(D+\nu_k)$ there gives $B(D-\nu_k)w_c=\sm$.
Also $Ae^{-\ii tD}C(I-B)=\sm$ uniformly in $t$ by functional calculus and Egorov's theorem to all orders~\cite[Chapters~11 and 14]{Z}.
On the support of $C$ one may replace the square root by a smooth compactly supported function of $-h^2\lambda^{-2}\Delta_g+h^2/4$.
Thus the localized integral is negligible.
At $Fz$ the spectral identity \eqref{eq:spectral} gives $-\ii w(z)=e^{-\ii\pi\nu_k}w(Fz)+\sm$ with the momenta identified by the cotangent lift of $F$.
This proves \eqref{eq:half}.
For a field whose wavefront set lies in the specified cone, finitely many such cutoffs and elliptic regularity give the equality on compact subsets of the first patch.

\noindent\emph{Propagation and cancellation.}
Let $T_i w=w\circ F^i$ map functions on $U_i$ to $U_0$.
For a source $w$ supported in $D_0$ with the preceding polynomial bounds and wavefront in $p_0=0$, $\xi\ge1-2\delta$, extend $T_i^{-1}w$ by zero.
On an interior neighborhood of $D_0$ we claim that
\begin{equation}\label{eq:transition}
 \begin{aligned}
   T_j G T_i^{-1}w&=\sm,                      &&j<i,\\
   T_i G T_i^{-1}w&=B_0^+w+\sm,               &&j=i,\\
   T_j G T_i^{-1}w&=c(k)^{j-i}B_1^+w+\sm,     &&j>i,
 \end{aligned}
\end{equation}
where $B_0^+=G$ locally and $B_1^+=c(k)^{-1}T_1G$.
The first line follows from \eqref{eq:prop} and monotonicity of $x$.
For the next two lines we first compare the solutions at the source patch and its immediate successor.
For $i<M-1$ pull back $G T_i^{-1}w$ by $F^i$ to a strip extending from just before $U_0$ to just beyond $U_1$.
On this strip the difference
\begin{equation*}
           (G T_i^{-1}w)\circ F^i-Gw
\end{equation*}
is homogeneous, including at $D_0$, since $F^i$ preserves the Laplacian and $n_0$ there and the two sources agree.
By \eqref{eq:prop} neither solution has wavefront on a vertical section just to the left of $U_0$.
Any wavefront of the difference over $U_0$ or $U_1$ would lie in the right-moving cone.
Its backward ray reaches this section inside the strip by confinement, contradicting propagation for the homogeneous equation.
This proves the diagonal comparison and the case $j=i+1$.
For $i=M-1$ the same diagonal argument uses only a neighborhood of $U_0$ extending to the left section.
For $j>i+1$ the strip from $U_{i+1}$ to $U_j$ is free of the source.
There \eqref{eq:half} applies successively, with each half turn contributing $c(k)$.

For $\xi\le-1+2\delta$ reverse the order.
For the step from $U_i$ to $U_{i-1}$, pull back by $F^{i-1}$ to $U_1$ and $U_0$, respectively, and compare with $G T_1^{-1}w$ on a section to the right of $U_1$.
For the diagonal one can again pull back by $F^i$ and compare with $Gw$, using a section to the right of $U_0$.
Thus in \eqref{eq:transition} we reverse the inequalities and use $i-j$, $B_0^-=G$ and $B_1^-=c(k)^{-1}T_0GT_1^{-1}$.
All local operators preserve the corresponding cone and have polynomial bounds by \eqref{eq:basic} and $|c(k)|=1$.

For input $u_+$ all intermediate sources in \eqref{eq:bilin} remain in the right-moving cone.
Retain the part $v_-$ of $v$ cut off to $\xi\le-1+3\delta$ by a multiplier equal to one near $\xi\le-1+5\delta/2$ on $p_0=0$.
The sum of the horizontal momenta for the discarded part and the last source is bounded below by $\delta/2$ on their limiting wavefront sets.
Hence their bilinear pairing is negligible by local Fourier inversion.
As for $u_\pm$, the multiplier preserves the homogeneous equation on the smaller strip.
Since $u_+$ and $v_-$ travel in opposite directions, \eqref{eq:half} gives
\begin{equation*}
 T_i u_+=c(k)^i T_0u_++\sm,\qquad
 T_i v_-=c(k)^{-i} T_0v_-+\sm .
\end{equation*}

By \eqref{eq:transition} only nondecreasing lists of patch indices $i_1,\ldots,i_d$ contribute modulo $\sm$.
Pullback to $U_0$ preserves area and gives the same multiplier $q$ up to sign.
Each repeated index contributes $B_0^+$ and each strict increase contributes $B_1^+$ times a phase.
The phases cancel since
\begin{equation*}
 c(k)^{i_1-i_d}\prod_{\ell=1}^{d-1}c(k)^{i_{\ell+1}-i_\ell}=1 .
\end{equation*}
At each step multiplication by $q$ restores support in $D_0$.
The remaining expression depends only on the consecutive multiplicities $\mu_1,\ldots,\mu_s$.
Summation over the distinct indices gives exactly the coefficient in \eqref{eq:word}, which vanishes by Lemma~\ref{lem:signs}.
For $u_-$ the indices are nonincreasing, the phase exponents have opposite signs, and the same lemma applies to the reversed multiplicities.
For fixed $R$ only finitely many lists occur, and every remainder stays negligible after multiplication by the polynomial factors in \eqref{eq:bilin} and $\alpha_k^{-1}$.
The estimates are uniform in $d_1,d_2$, so integration over both directions yields \eqref{eq:odd}.
\end{proof}

\subsection{Estimate of the nonlinear remainder}

To apply \eqref{eq:odd} on a growing interval, we estimate the logarithmic derivative $\cB_b=S_b^*\pa_b S_b$.
The key point is that the power of $k$ in the remainder is independent of the order of differentiation.
For smooth angular densities $g$, stationary phase gives $\alpha_k S_b g(\omega)$ and $\overline{\alpha_k} g(-\omega)$ as the outgoing and incoming coefficients of $V_b g$.
Green's formula for two total fields gives $S_b^*S_b=I$.
Since $S_b-I$ is compact, $S_b$ is unitary.
We take the inner product linear in the second argument.
Applying Green's formula to $V_b g_1$ and $\pa_b V_b g_2$, the latter outgoing with source $-k^2Q_N V_b g_2$ for $\Delta+k^2n_b$, yields
\begin{equation*}
   2\ii k|\alpha_k|^2\langle S_b g_1,(\pa_b S_b)g_2\rangle
                  =-k^2\langle V_b g_1,Q_N V_b g_2\rangle .
\end{equation*}
Thus $\cB_b^*=-\cB_b$ and
\begin{equation}\label{eq:generator}
 \cB_b=\frac{\ii k^2}{4\pi} V_b^* Q_N V_b,\qquad
 \frac{\dd}{\dd b}(S_b S_{-b}^*)=S_b(\cB_b+\cB_{-b})S_{-b}^* .
\end{equation}
For the pair $n_a,n_{-a}$ with $0<a\le N^{-3}$, integration gives
\begin{equation}\label{eq:integrate}
 e(k)=|\alpha_k|\,\|S_a-S_{-a}\|_{\HS}
       \le |\alpha_k|\int_0^a\|\cB_b+\cB_{-b}\|_{\HS}\dd b .
\end{equation}

\begin{lemma}\label{lem:generator}
For each integer $m\ge0$, $|b|\le N^{-3}$, $N$ sufficiently large and $k\ge\max(1,k_-)$,
\begin{equation}\label{eq:derivative}
              \|\pa_b^m\cB_b\|_{\HS}\le C_m k^{3/2}N^{L_m},
\end{equation}
where $C_m,L_m$ are independent of $b,k,N$ and $J$.
\end{lemma}
\begin{proof}
We transfer $Q_N$ in \eqref{eq:generator} to an exterior annulus where only the incident part contributes up to the required accuracy.
Fix $m$ and allow all $k\ge\max(1,k_-)$, independently of $N$.
On $|p_b|\le2c$, $H_{p_b}(z\cdot\zeta)=2n_b+z\cdot\nabla n_b+2p_b\ge1-4c$.
For small $c>0$ the flow $\Phi_b^t$ therefore escapes uniformly from each disk.
On bounded time intervals each fixed derivative of the flow with respect to the initial data and $b$ is bounded by a power of $N$.
In the variational equation the coefficient of the highest variation involves at most two derivatives of $n_b$ and is uniformly bounded by \eqref{eq:qbounds}.
The inhomogeneous terms are products of lower variations and derivatives of $n_b,Q_N$, so the assertion follows by induction and Gronwall's inequality.

For any positive integer $r$ we construct operators supported in $B_4$ such that
\begin{equation}\label{eq:transport}
         Q_N=\frac{\ii}{h}[P_b,T_b]+C_bP_b+R_b+E_b .
\end{equation}
For $0\le j\le m$, the $L^2$ operator norms of $\pa_b^j E_b$ and $\pa_b^j R_b$ are bounded by $C h^r N^l$ and $C N^l$, respectively, with $l$ depending on $r,m,R$.
The Weyl symbol used to define $R_b$ before the spatial cutoff of the kernel is supported in
\begin{equation}\label{eq:incoming}
    2\le|z|\le3,\qquad 1/2\le|\zeta|\le2,\qquad z\cdot\zeta<-c_1<0 .
\end{equation}

Use Weyl quantization with a fixed kernel cutoff near the diagonal.
For each fixed $N$ and $b$, the composition formula to a prescribed order and the $L^2$ norm estimate~\cite[Chapters~4 and 8]{Z} involve finitely many products of symbol seminorms.
After at most $m$ derivatives in $b$, each product is bounded by a power of $N$.
We keep these powers in the remainder, so no relation between $h$ and $N$ is needed here.
Take $\chi_0\in C_c^\infty((-c,c))$ equal to one near zero.
To represent $Q_N(1-\chi_0(p_b))$, start the symbol of $C_b$ with $Q_N(1-\chi_0(p_b))/p_b$.
At each higher order divide the residual coefficient by $p_b$ again, since the composition terms are supported away from $p_b=0$.
This gives $C_bP_b$ with an $L^2$ error of order $h^r N^l$.
For $s_0=Q_N\chi_0(p_b)$ write the scaled commutator symbol as $H_{p_b}a+\sum_{j\ge1}h^jD_{j,b}a$ with local differential operators $D_{j,b}$.
Define
\begin{equation*}
 a_\ell(\rho)=-\int_0^\infty s_\ell(\Phi_b^t\rho)\dd t,\qquad
 s_\ell=-\sum_{j=1}^\ell D_{j,b}a_{\ell-j}\quad(\ell\ge1).
\end{equation*}
By locality, each $s_\ell$ is supported in $|p_b|\le c$ and only on trajectories meeting $\supp Q_N$ in forward time.
For initial points over $\overline B_4$, $z\cdot\zeta$ increases at a uniform positive rate on these trajectories and is bounded at the meeting.
The integrals can thus be truncated at a fixed time, also in a neighborhood of the initial points, and every required derivative costs at most a power of $N$.
Since $H_{p_b}a_\ell=s_\ell$, the terms of orders $1$ through $r-1$ cancel in the commutator expansion.
Use the symbol $\gamma(z)\sum_{\ell<r} h^\ell a_\ell$ for $T_b$, where $\gamma=1$ near $\overline B_2$ and $\supp\gamma\subset B_3$.
The terms differentiating $\gamma$ yield $-R_b$.
A ray reaching $B_{1/2}$ from the annulus in forward time is strictly incoming there, proving \eqref{eq:incoming}.
Expanding one order further to account for $h^{-1}$ gives the stated error, including the terms from the kernel cutoffs.

In $V_b^*Q_NV_b$ the first two terms of \eqref{eq:transport} vanish by the homogeneous equation and compact support of the kernels.
Differentiate the resulting identity $m$ times and take $r=m+4$.
For $V_b^*E_bV_b$, each term with $j_1,j_2$ derivatives on the two fields is bounded by
\begin{equation*}
 C h^{-j_1-1}h^r N^l h^{-j_2-1}\le C h^2N^l
\end{equation*}
in Hilbert--Schmidt norm by \eqref{eq:basic}.
In $V_b^*R_bV_b$ we can replace both fields by $\cH$ to the same accuracy.
Indeed, $V_b-\cH$ is the free outgoing inverse applied to $(n_b-1)V_b$.
In composing $R_b$ with the free kernel, let $y$ denote the intermediate point, $z$ the output point and $z'\in B_{1/2}$ the source point.
The gradient of the phase in $y$ is $(y-z')/|y-z'|-\zeta$.
By \eqref{eq:incoming} at the midpoint $(z+y)/2$, it is bounded away from zero for a sufficiently small fixed cutoff in $|z-y|$.
This separation persists for the adjoint and after differentiation in $b$.
Integration by parts in the composition of either $\pa_b^j R_b$ or its adjoint with the free inverse gives a kernel bounded by $C_A h^A N^{l_A}$ for any fixed $A$ and $j\le m$.
Taking $A=m+4$ absorbs the losses on both fields in \eqref{eq:basic}.
Finally $\|\cH\|_{\op}\le Ch^{1/2}$ by \eqref{eq:cut} and $\|\cH\|_{\HS}\le C$ on $B_4$.
Consequently
\begin{equation*}
 \|\pa_b^m(V_b^*Q_NV_b)\|_{\HS}
 \le \|\cH^*(\pa_b^mR_b)\cH\|_{\HS}+Ch^2N^l
 \le Ch^{1/2}N^{L_m}.
\end{equation*}
Only finitely many seminorms determined by $m$ and $R$ enter $L_m$.
Multiplication by $k^2/(4\pi)$ proves \eqref{eq:derivative} independently of $J$.
\end{proof}

\subsection{Proofs of Theorem~\ref{thm:critical} and Corollary~\ref{cor:fixed}}

\begin{proof}[Proof of Theorem~\ref{thm:critical}]

For even $0\le j<2R$, each term in the Leibniz expansion of $\pa_b^j(S_b^*\pa_bS_b)$ at zero contains an odd derivative of order at most $2R-1$.
The other factor is unitary or polynomially bounded by \eqref{eq:basic} and \eqref{eq:bilin}.
Thus Lemma~\ref{lem:odd} gives $\|\pa_b^j\cB_b|_{b=0}\|_{\HS}\le C_{A,J}N^{-A}$ for every $A>0$ on $N^2\le k\le N^J$.
Taylor's formula, \eqref{eq:derivative} and \eqref{eq:integrate} give
\begin{align}
  \|\cB_b+\cB_{-b}\|_{\HS}
     &\le C_{A,J}N^{-A}+C_R b^{2R}k^{3/2} N^{L_{2R}},\notag\\
  e(k)&\le C_{A,J}N^{-A}+C_R k a^{2R+1}N^{L_{2R}} .
                      \label{eq:final}
\end{align}
We first fix $R$ and the background in \eqref{eq:tiny}.
Lemma~\ref{lem:generator} determines $L_{2R}$ independently of $J$.
We may therefore take any integer $J=J_R>\max(4R,4L_{2R})$ and put
\begin{equation*}
      H=\lceil K\rceil,\qquad N=H^{1/J_R},\qquad
      a=H^{-1/\sqrt R}/(2\|Q_N\|_2).
\end{equation*}
For fixed $R$ and large $K$, $a\le N^{-3}$, $N^2\le K^{1/R}$ and $\|aQ_N\|_{H^{5/2}}\to0$.
For this fixed choice of $R$ and $J_R$, take $A>2J_R\sqrt R$ in \eqref{eq:final}.
The interval $N^2\le k\le K$ lies in the range of Lemma~\ref{lem:odd} since $N^{J_R}=H$.
As $1-(2R+1)/\sqrt R+L_{2R}/J_R<-\sqrt R$, increasing the threshold for $K$ absorbs both constants in \eqref{eq:final} and gives
\begin{equation}\label{eq:fixedorder}
  \|n_a-n_{-a}\|_2=H^{-1/\sqrt R},\qquad
  \sup_{N^2\le k\le K}e(k)\le K^{-\sqrt R}.
\end{equation}

Choose increasing thresholds $K_R\ge e^R$ so that for $K\ge K_R$ these estimates hold, $N\ge R$ and $\|n_{\pm a}-1\|_{H^{5/2}}+\|n_{\pm a}-1\|_{C^1}<2^{-R}\eps$.
Increase $K_R$ if necessary so that $2N/3\le|\zeta|\le4N/3$ carries at least half the $L^2$ norm of the difference.
For $K_R\le K<K_{R+1}$ use $n_K^\pm=n_{\pm a}$.
Each such interval gives finitely many pairs since they depend on $H$.
Their union with the constant medium satisfies \eqref{eq:small} by \eqref{eq:tiny} and the bounds on $n_b$, and its contrasts form a compact subset of $H^{5/2}$.
For any fixed $p,D>0$ and $0<\beta<1$, eventually $1/\sqrt R<p$, $\sqrt R>D$ and $1/R<\beta$.
Since $N^2\le K^{1/R}$, \eqref{eq:fixedorder} proves \eqref{eq:critical} for the same pairs.

Set $N_K=N$ on the chosen interval.
Then $R\le N_K\le H^{1/(4R)}$, so $N_K\to\infty$ and $\log N_K/\log K\to0$.
The family just constructed satisfies the hypotheses of Proposition~\ref{prop:block}, including the condition on its $C^1$ closure by compactness in $H^{5/2}$.
Apply \eqref{eq:block} to $n_K^+$ and $n_K^-$ with $h=3/(2N_K)$.
By the choice of $K_R$, $\|\ell(hD)(n_K^+-n_K^-)\|_2\ge\|n_K^+-n_K^-\|_2/2$.
Since $X_{1/4}(C_1/h)\le Ch^{-1/4}\|n_K^+-n_K^-\|_2$, we obtain
\begin{equation*}
   \tfrac12\|n_K^+-n_K^-\|_2\le Ch^{1/2}\sup_{a_*/h\le k\le b_*/h}e(k)
                          +Ch^{1/4}\|n_K^+-n_K^-\|_2 .
\end{equation*}
Absorbing the last term gives \eqref{eq:detect} with $a=2a_*/3$ and $b=2b_*/3$.
\end{proof}

\begin{proof}[Proof of Corollary~\ref{cor:fixed}]
Choose a single $R$ so large that $1/\sqrt R<p<\theta\sqrt R$.
Keep the background $n_0$, the patches and the signs for this $R$ fixed.
Choose a strictly increasing sequence of integers $J_j>\max(4R,4L_{2R},2j\sqrt R,4j)$.
Use $N=H^{1/J_j}$ and the same amplitude $a=H^{-1/\sqrt R}/(2\|Q_N\|_2)$.
For each fixed $j$, \eqref{eq:fixedorder} holds for all sufficiently large $K$, since we can take $A>2J_j\sqrt R$ before choosing this threshold.
Moreover, by \eqref{eq:qbounds},
\begin{equation*}
  \|n_{\pm a}-n_0\|_{C^j}
       \le C_{R,j}H^{-1/\sqrt R+j/J_j}
       \le C_{R,j}H^{-1/(2\sqrt R)} .
\end{equation*}
Choose increasing thresholds $T_j\to\infty$ such that for $K\ge T_j$ the last norm is at most $2^{-j}$, \eqref{eq:small} and \eqref{eq:fixedorder} hold, $N\ge j$ and $N^2\le K^{1/j}$.
This choice is possible by \eqref{eq:tiny}, the bounds for $n_b$ and $aN^{5/2}\to0$ at each fixed $j$.
Use the pair with index $j$ on $T_j\le K<T_{j+1}$.
The resulting metrics have the asserted ray properties, and the media converge to $n_0$ in every $C^r$ norm.
For each fixed $\beta>0$, eventually $N^2\le K^\beta$.
By \eqref{eq:fixedorder} the quotient in the corollary is bounded below by $H^{-1/\sqrt R}/(K^{-\theta\sqrt R}+K^{-p})$, which tends to infinity.
\end{proof}

\appendix
\section{Geodesics and a strictly convex function}\label{app:curv}

\begin{proof}[Proof of Lemma~\ref{lem:convex}]
\emph{Uniqueness of the flow.}
Let $w=\tfrac12\log n$ and let $w_\epsilon$ be its convolution with a smooth compactly supported radial mollifier at scale $0<\epsilon<1/2$.
In any orthonormal coordinates, every measurable graph satisfies
\begin{equation}\label{eq:trace}
  \|D^2 w_\epsilon(x,\varphi(x))\|_{L^2(\dd x)}
      \le C\sqrt{\log(e/\epsilon)}.
\end{equation}
Under the $C^{1,1}$ bound the left side is bounded since the derivatives are uniformly bounded and supported in a fixed disk.
Under the Sobolev bound, $w\in H^{5/2}$ by smooth composition on the range of $n$.
Let $v$ denote any second derivative of $w$.
By Fourier inversion in $y$, Minkowski's inequality and Plancherel's identity in $x$,
\begin{align*}
 \|v_\epsilon(x,\varphi(x))\|_{L^2(\dd x)}
 &\le C\int_{\R}(1+\epsilon|\eta|)^{-2}
                  \|\widehat v(\cdot,\eta)\|_2\dd\eta\\
 &\le C\left(\int_\R\frac{(1+\epsilon|\eta|)^{-4}}
                            {(1+\eta^2)^{1/2}}\dd\eta\right)^{1/2}
                         \|v\|_{H^{1/2}} .
\end{align*}
This proves \eqref{eq:trace} with a constant independent of the graph and of the coordinates.

In both cases $\|w_\epsilon-w\|_{C^1}\le C_\alpha\epsilon^\alpha$ for any fixed $0<\alpha<1/2$.
Let $z,\widetilde z$ be geodesics with the same initial position and nonzero velocity.
On a short interval $[0,t_0]$ both velocities have components bounded below by a positive constant in the initial direction.
The same holds for $z_\theta=(1-\theta)z+\theta\widetilde z$, $0\le\theta\le1$.
Each interpolating curve is therefore a graph, and \eqref{eq:trace} gives
\begin{equation*}
 \int_0^{t_0}\int_0^1 |D^2 w_\epsilon(z_\theta(t))|
                  \dd\theta\dd t\le C\sqrt{\log(e/\epsilon)} .
\end{equation*}
The Christoffel symbols depend linearly on $\nabla w$.
Replacing $w$ by $w_\epsilon$ in the acceleration equations introduces an $O(\epsilon^\alpha)$ error.
Subtracting the equations, integrating along the segments $z_\theta(t)$ and applying Gronwall's inequality, we obtain
\begin{equation*}
    \|z-\widetilde z\|_{C^1([0,t_0])}
      \le C\epsilon^\alpha \exp\big(C\sqrt{\log(e/\epsilon)}\big)
       \longrightarrow0 .
\end{equation*}
The same argument applies in negative time.
Conservation of the metric speed treats zero initial velocity and yields global continuation.
Continuous dependence follows from compactness of the trajectories on bounded time intervals and uniqueness of each subsequential limit under $C^1$ convergence of the metrics.

\noindent\emph{Curve shortening.}
Now assume nontrapping.
Write $g_j=e^{2w_j}\dd x^2$ with $w_j=w_{\epsilon_j}$ and $\epsilon_j\downarrow0$.
These metrics are Euclidean near $\Gamma_R$ for large $j$ and converge to $g$ in $C^1$.
We claim that for some $\eta>0$ and $j_0$,
\begin{equation}\label{eq:bend}
          \int_C \kappa_j^2\dd s_j\ge\eta,\qquad j\ge j_0,
\end{equation}
for all smooth simple closed curves $C$ in $\overline B_R$ of $g_j$-length at most $2\pi R$.
Here $\kappa_j$ and $s_j$ denote geodesic curvature and arc length.
Otherwise choose curves for which the integral tends to zero along a subsequence $j\to\infty$ and their lengths $\ell_j$ tend to $\ell\ge0$.
If $\ell=0$, the formula for curvature under a conformal change and the total turning of a plane curve give
\begin{equation*}
 2\pi\le \int_C |\kappa_{\rm e}|\dd s_{\rm e}
 \le \ell_j^{1/2}\left(\int_C\kappa_j^2\dd s_j\right)^{1/2}
                         +C_0\ell_j,
\end{equation*}
where the subscript $\mathrm e$ refers to the Euclidean metric.
This is a contradiction.
If $\ell>0$, parametrize the curves on $\R/\Z$ with constant $g_j$-speed $\ell_j$.
The squared $L^2$ norm of the covariant acceleration is $\ell_j^3\int_C\kappa_j^2\dd s_j$.
The velocities and the Christoffel symbols are bounded.
Thus a subsequence converges in $C^1$ by the $W^{2,2}$ bound.
Its limit is a closed $g$-geodesic of positive length, contradicting nontrapping.

Starting at $\Gamma_R$, evolve the curve by its curvature vector in the metric $g_j$.
We use the curve shortening theorem for embedded curves on surfaces~\cite{Grayson} and the evolution equation for the geodesic curvature~\cite{Gage}.
One may extend the metric outside a neighborhood of the disk to a closed surface.
With the inward normal and initial curvature $1/R$ the equations are
\begin{equation*}
 \pa_t\kappa_j=\pa_{s_j}^2\kappa_j+\kappa_j^3+K_{g_j}\kappa_j,
 \qquad
 \frac{\dd\ell_j}{\dd t}=-\int_C\kappa_j^2\dd s_j .
\end{equation*}
For each $j$, the maximum principle gives $\kappa_j>0$ throughout the regular evolution.
The embedded curves move strictly inward and bound nested disks in $\overline B_R$.
By \eqref{eq:bend}, the maximal existence time is at most $T_0=2\pi R/\eta$.
The curve shortening theorem therefore gives contraction to a point.

\noindent\emph{A lower bound for the curvature.}
In the $C^{1,1}$ case the Gaussian curvatures are uniformly bounded and the maximum principle gives $\kappa_j\ge R^{-1}e^{-C T_0}$.
We claim that in the Sobolev case
\begin{equation}\label{eq:curv}
 \inf\kappa_j\ge
       \exp\big(-C(\log(e/\epsilon_j))^{2/3}\big),
\end{equation}
where the infimum includes all times before contraction.
Fix $j$ and abbreviate $\kappa_j,s_j$ by $\kappa,s$.
The inward normal is used for signed curvatures.
The Euclidean curvature satisfies
\begin{equation*}
 \kappa_{\rm e}=e^{w_j}\kappa+\pa_{\nu_{\rm e}}w_j\ge -C.
\end{equation*}
Since the Euclidean lengths are bounded, the total absolute turning is at most $2\pi+2\int(\kappa_{\rm e})_-\dd s_{\rm e}\le C$.
Split the curve into arcs on each of which the total variation of the tangent angle is at most $\pi/4$.
A bounded number of arcs suffices.
In suitable rotated coordinates each arc is a graph of slope at most one in absolute value.
The Gaussian curvature $K_j=-e^{-2w_j}\Delta w_j$ therefore satisfies, by \eqref{eq:trace},
\begin{equation}\label{eq:Kcurve}
    \left(\int_{C(t)}|K_j|^2\dd s\right)^{1/2}
       \le B,\qquad B=C\sqrt{\log(e/\epsilon_j)}\ge1
\end{equation}
for every regular time $t$.

Put $V=\max(1,R,\sqrt{2\pi R/\eta})$ and $v=(V\kappa)^{-1}$.
Initially $v\le1$.
By \eqref{eq:bend} each curve has a point at which $v\le1$.
With the normal parametrization the curvature and length evolution equations yield
\begin{equation*}
 \pa_t v=\pa_s^2v-2v^{-1}|\pa_s v|^2-(\kappa^2+K_j)v,
 \qquad \pa_t\dd s=-\kappa^2\dd s .
\end{equation*}
For $m\ge2$ set $z=v^{m/2}$, $I_m=\int z^2\dd s$ and $D_m=\int|\pa_s z|^2\dd s$.
Integrating from the point just chosen, we have $\|z\|_\infty^2\le1+2(I_m D_m)^{1/2}$.
Hence
\begin{equation*}
 \int |K_j|z^2\dd s\le B\|z\|_2\|z\|_\infty
    \le C B(I_m^{1/2}+I_m^{3/4}D_m^{1/4}).
\end{equation*}
Differentiate $I_m$ and integrate by parts.
The diffusion term is $-4(m-1)D_m/m\le-2D_m$.
Discarding the other nonpositive terms and using Young's inequality give
\begin{equation}\label{eq:iterationcurv}
               I_m'+D_m\le C(mB)^{4/3}(1+I_m).
\end{equation}

For any $T$ before contraction put
\begin{equation*}
 X_m=1+\int_0^T I_m\dd t,\qquad
 Y_m=1+\sup_{0\le t\le T} I_m(t)+\int_0^T D_m\dd t .
\end{equation*}
Since $T\le T_0$ and $I_m(0)\le2\pi R$, \eqref{eq:iterationcurv} gives $X_2\le C\exp(C B^{4/3})$ and $Y_m\le C m^2 B^2 X_m$.
Also $I_{3m}\le I_m\|z\|_\infty^4\le 2I_m+8I_m^2D_m$.
Consequently $X_{3m}\le C Y_m^3$ and
\begin{equation*}
       X_{3m}^{1/(3m)}\le(Cm^2B^2)^{1/m}X_m^{1/m}.
\end{equation*}
Iterate with $m=2\cdot3^l$ for nonnegative integers $l$.
Since $\sum_l(1+\log m)/m$ converges, the limit gives $\sup v\le CB^C\exp(CB^{4/3})$, independently of $T$.
Letting $T$ tend to the contraction time and using \eqref{eq:Kcurve} proves \eqref{eq:curv}.

\noindent\emph{Construction of the convex function.}
In both cases the curvature lower bound dominates $\|w_j-w\|_{C^1}=O(\epsilon_j^\alpha)$ for $0<\alpha<1/2$.
Let $\nu_{\rm e}$ denote the inward Euclidean unit normal.
On every curve of the $j$th family the geodesic curvature for $g$ is
\begin{equation*}
 \kappa_g=e^{-w}\left(e^{w_j}\kappa_j+
                              \pa_{\nu_{\rm e}}(w_j-w)\right).
\end{equation*}
It follows that a single sufficiently large $j$ gives a family whose regular curves all have positive $g$-curvature.
Denote the extinction time and point of this family by $S$ and $z_0$.
For $z\ne z_0$ let $q(z)$ be $S$ minus the time at which the curve passes through $z$, and put $q(z_0)=0$.
Strict nesting, nonzero normal velocity and contraction to $z_0$ show that $q$ is continuous, smooth off $z_0$, and has nonvanishing differential there.
If $V$ is a unit tangent to a level curve and $\nu$ its inward unit normal in the metric $g$, then
\begin{equation*}
       \operatorname{Hess}_g q(V,V)=-\kappa_g\,\dd q(\nu)>0 .
\end{equation*}

For completeness we remove the singularity at $z_0$.
On a small ball about $z_0$, the function $b(z)=|z-z_0|^2$ has positive definite Hessian for $g$.
Choose $0<q_0<q_1$ such that the sublevel set $q\le q_1$ is in this ball.
On $q\ge q_0$, compactness and positivity on $\ker\dd q$ imply that $\operatorname{Hess}_g q+D\,\dd q\otimes\dd q$ is positive definite for large $D$.
Hence $P=A(e^{Dq}-e^{Dq_0})-1$ is strictly convex there.
Choose $A>0$ so that $P>b+1$ on $q=q_1$.
On $q=q_0$ we have $P<b-1/2$.
Join $b$ on the inner set to $P$ on the outer set by $(b+P+\omega(b-P))/2$ in between, where $\omega$ is $|\cdot|$ convolved with a smooth even probability density supported in $(-1/2,1/2)$.
Its Hessian is a convex combination of the two positive Hessians plus a nonnegative form.
This gives a smooth $\varpi$.
The Hessian of a fixed function depends continuously on the metric in $C^1$.
Decreasing the positive lower bound proves \eqref{eq:hess}.
\end{proof}

\section{Concentration of travel time differences}\label{app:concentration}

\subsection{A construction for the line integrals}

The perturbation $h^m q_0(x,y/h)$ has $L^2$ norm $h^{m+1/2}\|q_0\|_2$.
Its integral in $x$ along $y=p+\sigma x$ is $h^m F(\sigma/h,p/h)$, where $F$ is defined in \eqref{eq:finitearea}.
If $\supp F$ has finite area, the rescaled support has area $O(h^2)$.
The holomorphic extension used to construct $F$ will also control the higher variations of the travel times.

\begin{lemma}\label{lem:finitearea}
Fix $0<c<1/32$ and an integer $r\ge6$.
For each integer $D\ge\max(20,r+8)$ there is a nonzero real function $q_0\in C_c^r(\R^2)$ supported in $[-c,c]\times\R$ such that
\begin{equation}\label{eq:finitearea}
             F(\sigma,p)=\int_\R q_0(x,p+\sigma x)\dd x
\end{equation}
has support of finite Lebesgue measure in $\R^2$.
Moreover, $F=\im G$ for a function $G$ satisfying
\begin{equation}\label{eq:coneG}
  \supp\widehat G\subset\{(\xi,\eta):\eta\ge|\xi|/c\},\qquad
   |\pa^\alpha G(\sigma,p)|\le C_D(1+|\sigma|+|p|)^{-D},
                         \quad |\alpha|\le D .
\end{equation}
\end{lemma}
\begin{proof}
We construct $F$ with $\supp\widehat F$ in $|\xi|\le c|\eta|$ to localize $q_0$ in $x$.
Choose six distinct $d_{ij}\in(-c,c)$, $i=1,2$, $j=1,2,3$.
For each $i$ set $u_j=p+d_{ij}\sigma$ and $P_i=u_1u_2u_3-u_1-u_2-u_3$.
For $|t|\le1$ take $|\zeta_t|=1$ with $2\re\zeta_t=-t$, so that
\begin{equation*}
   P_i(\sigma,p)-t
    =\det\begin{pmatrix}
      u_1&1&\overline{\zeta_t}\\
      1&u_2&1\\
      \zeta_t&1&u_3
    \end{pmatrix}.
\end{equation*}
For real $\sigma$, the three roots in $p$ are real and simple.
Indeed the matrix is Hermitian for real $p$, and its rank cannot be one since the cyclic product of its off-diagonal entries is nonreal.
After division by $|\sigma|$ the roots approach three distinct limits as $\sigma\to+\infty$ or $\sigma\to-\infty$.
By compactness their gaps are bounded below by $c_0(1+|\sigma|)$ uniformly in $t$.
Thus $|\pa_pP_i|\ge c_0^2(1+|\sigma|)^2$ on $|P_i|\le1$.
Changing variables from $p$ to $t$ on the three branches shows that each set $\{|P_i|\le1\}$ has finite area.

Fix a nonnegative nonzero $\rho\in C_c^\infty((-1,1))$ and an integer $l\ge 2D$.
Put
\begin{equation*}
 g=\rho^{(l)},\qquad H(z)=\int_\R\frac{g(t)}{z-t}\dd t,\qquad
 B_i(\sigma,p)=\lim_{\epsilon\downarrow0}
              H(P_i(\sigma,p+\ii\epsilon)).
\end{equation*}
The boundary values of $H$ from above and below have imaginary parts $\mp\pi g$ and are smooth with bounded derivatives.
This follows from the Poisson kernel for the imaginary part and subtraction at the pole for the real part, with derivatives transferred to $g$.
Thus $B_i$ is smooth with $\im B_i=-\pi\operatorname{sgn}(\pa_p P_i)g(P_i)$.
Set $G=B_1B_2$ and $F=\im G$.
Then $\supp F$ lies in the union of the two sets of finite area.
Also $H(z)=c_1 z^{-l-1}+O(|z|^{-l-2})$ at infinity with $c_1\ne0$, by integration by parts.
Along $P_1=t$ with $g(t)\ne0$ and $|\sigma|$ sufficiently large, $B_2$ is real and nonzero.
This proves that $F$ is nonzero.

For $R=(\sigma^2+p^2)^{1/2}$ large, at least one $|P_i|$ is bounded below by $c_2R^3$ since the homogeneous cubic parts have no common zero on the unit circle.
The decay of $H$ at infinity and the bounded derivatives of its boundary values then imply
\begin{equation*}
       |\pa^\alpha G(\sigma,p)|\le C(1+R)^{-3(l+1)+2|\alpha|},
                               \qquad |\alpha|\le D .
\end{equation*}
Indeed each differentiation of a polynomial argument costs at most $C(1+R)^2$.

For $|v|<1/c$ consider $P_i(\sigma+vz,p+z)-t$ as a polynomial in $z$.
The matrix in the determinant is now a Hermitian matrix plus $z$ times the positive definite matrix $\operatorname{diag}(1+vd_{ij})_{j=1}^3$.
All roots are real.
At a real zero, differentiation of the determinant in this direction has the same sign as differentiation in $p$, since the adjugate has rank one and the two differentiating matrices are positive definite.
Consequently $\prod_{i=1}^2 H(P_i(\sigma+vz,p+z))$ is holomorphic for $\im z>0$ with boundary value $G(\sigma+vz,p+z)$ for real $z$.
It is $O(|z|^{-6(l+1)})$ at infinity in the closed upper half-plane for each fixed $\sigma,p,v$.
Integrating against $e^{-\ii\lambda z}$ along an upper semicircle shows that the Fourier transform on this line vanishes for $\lambda<0$.
Fubini's theorem gives $\widehat G(\xi,\eta)=0$ for $v\xi+\eta<0$.
Varying $v$ gives $\eta\ge|\xi|/c$ on $\supp\widehat G$.
Since $F=\im G$, we have the required support property for $\widehat F$.

Using the unitary Fourier transform in $y$, define $q_0$ by
\begin{equation*}
       (\mathcal F_y q_0)(x,\eta)
                    =\frac{|\eta|}{\sqrt{2\pi}}\,
                                   \widehat F(\eta x,\eta).
\end{equation*}
The support condition gives $|x|\le c$ on $\supp q_0$, and the symmetry of $\widehat F$ gives reality.
By \eqref{eq:coneG}, derivatives of $\widehat F$ and $\widehat G$ through order $r+2$ are continuous and decay as $O((1+|\xi|+|\eta|)^{-D})$.
Indeed, multiplying $F,G$ by any monomial of degree at most $r+2$ leaves all derivatives through order $D$ integrable.
The Fourier derivatives vanish at zero by the cone condition.
Differentiating the inversion integral $r$ times in $(x,y)$ costs at most $C(1+|\eta|)^r$ for $|x|\le c$.
Two integrations by parts in $\eta$ give $q_0\in C^r$ and $|q_0(x,y)|\le C(1+|y|)^{-2}$.
For $\eta\ne0$,
\begin{equation*}
  \int_\R e^{\ii\sigma\eta x}(\mathcal F_y q_0)(x,\eta)\dd x
        =\frac1{\sqrt{2\pi}}\int_\R
                   e^{\ii\sigma\xi}\widehat F(\xi,\eta)\dd\xi
        =(\mathcal F_p F)(\sigma,\eta).
\end{equation*}
Fourier inversion gives \eqref{eq:finitearea}.

For $|\sigma|\le1$, either inequality $|P_i|\le1$ implies $|p|\le p_0$ for some fixed $p_0$.
For $\varphi\in C_c^\infty(\R)$, the change of variables $y=p+\sigma x$ gives, for every $j\ge0$,
\begin{equation*}
  \langle\pa_\sigma^j F(0,\cdot),\varphi\rangle
   =(-1)^j\int_{\R^2}x^j q_0(x,y)\varphi^{(j)}(y)\dd x\dd y .
\end{equation*}
Thus the $j$th distributional derivative of the moment $\int x^j q_0(x,p)\dd x$ equals $\pa_\sigma^j F(0,p)$, with all derivatives taken on the test function.
Each moment is therefore a polynomial on either half-line $|p|>p_0$ and vanishes there by decay.
Polynomial density on $[-c,c]$ gives $q_0(x,p)=0$ for $|p|>p_0$.
\end{proof}

\subsection{From the eikonal equation to travel times}

We first describe how to compute a real travel time to a prescribed order from a phase which may have complex coefficients.
Let $d(\theta)=(\cos\theta,\sin\theta)$, $d^\perp(\theta)=d'(\theta)$ and $\Phi_0(z,\theta)=z\cdot d(\theta)$.
For an integer $J\ge1$ we work modulo $\lambda^{J+1}$ and denote the coefficient of $\lambda^j$ by $\operatorname{coeff}_j$.
All substitutions in the angular variable are made by Taylor expansion at a real angle.
We write $O_*(h^\nu)$ if a derivative of order $s$ in the indicated variables is bounded by $C_s h^{\nu-s}$ through the specified orders.

\begin{lemma}\label{lem:realtravel}
Let $\mu(z,\lambda)$ and $\Phi(z,\theta,\lambda)$ be polynomials of degree at most $J$ in $\lambda$ with $C^{J+3}$ coefficients for $z\in B_{1/2}$ and $\theta\in\ang$.
Assume that $\mu$ is real for real $\lambda$, that $\Phi|_{\lambda=0}=\Phi_0$ and that
\begin{equation*}
    \nabla_z\Phi\cdot\nabla_z\Phi=\mu\pmod{\lambda^{J+1}}
\end{equation*}
with the bilinear dot product.
Suppose that $\pa_t^j(\mu(\cdot,t/h)-1)=O_*(h^{m-1})$ through $J+2$ spatial derivatives for $0\le j\le J+1$, $|t|\le1$ and $m\ge5$.
For distinct $z,z'\in\overline B_{1/3}$ let $d(\theta_0)=(z'-z)/|z'-z|$.
The Taylor polynomial at $\lambda=0$ of degree $J$ of the distance between $z$ and $z'$ in $\overline B_{1/3}$ for the metric $\mu(\cdot,\lambda)\dd x^2$ is the formal critical value of
\begin{equation}\label{eq:phasecritical}
                 \Phi(z',\theta,\lambda)-\Phi(z,\theta,\lambda)
\end{equation}
at the stationary angle with constant term $\theta_0$.
At $\lambda=1$ the error is $O(h^{J+1})$ uniformly for $|z'-z|\ge c_0>0$.
\end{lemma}
\begin{proof}
Put $L=|z'-z|$.
Dividing \eqref{eq:phasecritical} by $L$ gives the leading term $\cos(\theta-\theta_0)$.
Its second derivative at $\theta_0$ is $-1$, so the stationarity equation determines each coefficient of the angle from the preceding ones.
For fixed $h$, the angular derivatives needed in this recursion are bounded as $L\to0$ by the mean value theorem in $z$.
Thus each coefficient of the critical value before division is $O_h(L)$.

Write this value as $\sum_{j=0}^J \lambda^j D_j$, with $D_0=L$.
When differentiating in $z'$, the derivative of the angle is multiplied by the angular derivative of \eqref{eq:phasecritical}, which vanishes through order $J$.
The eikonal equation therefore gives, for $1\le j\le J$,
\begin{equation*}
  2d(\theta_0)\cdot\nabla_{z'}D_j
     =\operatorname{coeff}_j\mu(z',\lambda)
      -\sum_{l=1}^{j-1}\nabla_{z'}D_l\cdot\nabla_{z'}D_{j-l}.
\end{equation*}
The metrics are uniformly close to the Euclidean metric in $C^2$ for $|t|\le1$ and hence simple on the disk for small $h$.
By first variation, the Taylor coefficients of the distance satisfy the same equations.
They vanish at the diagonal since the inverse exponential map at $z$ vanishes there for all parameters and the distance is the metric norm of this initial velocity.
Indeed, along $z'=z+L d(\theta_0)$ the initial velocity divided by $L$ extends smoothly to $L=0$ through the required orders and has nonzero limit $d(\theta_0)$.
Integration along each segment from $z$ determines $D_j$ uniquely by induction.
In particular, the critical value has real coefficients even when the stationary angle is complex.

For the uniform remainder, let $\gamma_t$ be the geodesic with these endpoints, parametrized at constant speed on $[0,1]$ for the metric $\mu(\cdot,t/h)\dd x^2$.
The Christoffel symbols and their first $J+1$ derivatives in $t$ are $O_*(h^{m-2})$ through $J+1$ spatial derivatives.
For $1\le j\le J+1$ the variation $v_j=\pa_t^j\gamma_t$ has zero endpoint values and satisfies
\begin{equation*}
     \|\ddot v_j\|_\infty
       \le C h^{m-3}\|v_j\|_{C^1}+ C_j h^{m-2}.
\end{equation*}
In fact, the coefficients of $v_j$ and $\dot v_j$ involve at most one spatial derivative of the Christoffel symbols.
In the remaining terms each of the $l$ spatial derivatives of a symbol is accompanied by a lower order variation, so induction gives the bound $C_j h^{m-2-l}h^{l(m-2)}$.
The inverse of the second derivative with zero endpoint values is bounded from $C^0$ to $C^1$.
Absorption gives $\|v_j\|_{C^1}\le C_j h^{m-2}$ and closes the induction.
The same estimates in the energy integral give bounded derivatives through order $J+1$ for the squared distance and hence for the distance when $L\ge c_0$.
Taylor's formula in $t$ at zero evaluated at $t=h$ gives the asserted error.
\end{proof}

\subsection{Construction of the two media}

\begin{proof}[Proof of Lemma~\ref{lem:concentratedtimes}]
For each medium we construct two phases on $B_b$ whose corrections have opposite angular Fourier modes.
Recall that $m=\ell+\beta\ge5$.
Fix an integer $J>M+2$ and work modulo $\lambda^{J+1}$ with real parameter $\lambda$.
Set $r_j=J+\lceil m\rceil+6+2(J-j)$ for $0\le j\le J$ and apply Lemma~\ref{lem:finitearea} with $r=r_0$ and $D\ge 2r_0+J+4$.

\noindent\emph{Transformations of phases.}
Write $p_0=\pa_\theta\Phi_0=z\cdot d^\perp(\theta)$.
For a small fixed $\kappa>0$ define
\begin{equation}\label{eq:phasegenerator}
 a(\theta,p)=\ii\kappa h^m\sec\theta\,
     G\left(\frac{\tan\theta}{h},\frac{p}{h\cos\theta}\right).
\end{equation}
Set $a=0$ at $\cos\theta=0$.
For a phase $\Phi=\Phi_0+O(\lambda)$ with complex coefficients, let $A\Phi$ be the value at $s=1$ of the solution of
\begin{equation}\label{eq:phaseflow}
 \pa_s U=\lambda a(\theta,\pa_\theta U),\qquad U|_{s=0}=\Phi .
\end{equation}
At each order we expand $a$ in its second variable at the real value $p_0$ and integrate in $s$.
This procedure requires only the derivatives of $a$ at real arguments.
Write $B=\overline A$ for the transformation generated by $\overline a$.
The inverses have generators $-a$ and $-\overline a$.
All these transformations preserve the relation $\Phi(z,\theta+\pi)=-\Phi(z,\theta)$, since $a(\theta+\pi,-p)=-a(\theta,p)$.

In compositions the right factor acts first.
At each order the coefficients of $(AB)^l\Phi$, initially defined for integers $l\ge0$, are polynomials in $l$.
Indeed, the first difference is a polynomial in lower order coefficients and their angular derivatives by \eqref{eq:phaseflow}.
Induction and summation give the assertion, and the addition law extends to real exponents by polynomial identity.
Put $C_0=(AB)^{1/2}$ and $S=C_0B^{-1}$.
Interpolating $(BA)^l=B(AB)^l B^{-1}$ gives $\overline{C_0}=BC_0B^{-1}$, which together with $C_0^2=AB$ yields
\begin{equation}\label{eq:phaseidentities}
       \overline S=S^{-1},\qquad
       S=A S^{-1}B^{-1}=B^{-1}S^{-1}A .
\end{equation}

For a phase $\Phi$ put $E(\Phi)=\nabla_z\Phi\cdot\nabla_z\Phi$ with the bilinear dot product.
If the coefficients of $E(\Phi)$ below order $j$ are independent of $\theta$, then $A$ preserves $E(\Phi)$ through order $j$.
Indeed, along \eqref{eq:phaseflow},
\begin{equation*}
    \pa_s E(U)=\lambda(\pa_p a)(\theta,\pa_\theta U)
                                      \pa_\theta E(U).
\end{equation*}
The same property holds for $B$, both inverses and their compositions, hence by polynomial interpolation for $C_0^{\pm1}$ and $S^{\pm1}$.

\noindent\emph{Construction of the metrics.}
For $i=1,2$ take $S_1=S$, $S_2=S^{-1}$ and solve
\begin{equation}\label{eq:splitphase}
   \Phi_{i,+}=S_i\Phi_{i,-},\qquad
   \Phi_{i,\pm}=\Phi_0+u_{i,\pm}.
\end{equation}
The series $u_{i,+},u_{i,-}$ start at order one and contain only positive and negative odd angular Fourier modes, respectively.
At each order the difference of the two unknown coefficients is prescribed by the preceding orders.
It is odd under translation by $\pi$, so projection on the two sets of Fourier modes gives a unique solution.
By \eqref{eq:phaseidentities} and uniqueness, $\Phi_{i,-}=\overline{\Phi_{i,+}}$.

Since $\nabla_z\Phi_0$ has frequencies $\pm1$, $E(\Phi_{i,+})$ has only nonnegative frequencies and $E(\Phi_{i,-})$ only nonpositive ones.
Both have constant term one at order zero.
If they coincide and are independent of $\theta$ below order $j$, the property proved after \eqref{eq:phaseidentities} gives equality at order $j$.
The only Fourier mode common to the two sides is the constant mode.
Hence
\begin{equation}\label{eq:formaleikonal}
 E(\Phi_{i,+})=E(\Phi_{i,-})=m_i(z,\lambda)
                =1+\sum_{j=1}^J\lambda^j m_{i,j}(z),
                  \qquad m_{i,j}\ \text{real}.
\end{equation}

To control the derivatives of $a$, set $W=1+|\tan\theta|/h+|p|/(h|\cos\theta|)$.
By \eqref{eq:coneG} and \eqref{eq:phasegenerator}, for $s=|\alpha|\le r_0$,
\begin{equation*}
  |\pa_{\theta,p}^{\alpha}a|\le C_s h^{m-s}W^{1+2s-D}.
\end{equation*}
Indeed, $|\sec\theta|\le W$, and each differentiation in the chain rule costs at most $Ch^{-1}W^2$ by the formulas for the derivatives of the tangent and secant.
Thus $a=O_*(h^m)$ across $\cos\theta=0$, with an additional factor $h^{J+2}$ wherever $|\sin\theta|+|p|$ is bounded below.
At $p=p_0$ this improvement holds uniformly in $\theta$ when $|z_2|$ is bounded below and $|z|\le b$.

For the projections $\Pi_\pm$ onto positive and negative angular frequencies, Cauchy--Schwarz with $\sum_{l\in\Z}(1+h^2l^2)^{-1}\le C/h$ and Parseval's identity give
\begin{equation*}
    \|\Pi_\pm v\|_\infty\le\sum_{l\in\Z}|\widehat v_l|
    \le C h^{-1/2}\big(\|v\|_2+h\|\pa_\theta v\|_2\big).
\end{equation*}
Since $\Pi_\pm$ commute with differentiation in $z$ and $\theta$, projection costs a factor $Ch^{-1/2}$ and one additional angular derivative in the $O_*$ estimates.
With $a_*=m-5/2$ we claim
\begin{equation}\label{eq:phaseorders}
 \operatorname{coeff}_{j}u_{i,\pm}=O_*(h^{j a_*+2}),\qquad
             m_{i,j}=O_*(h^{j a_*+1}),\qquad j\ge1 .
\end{equation}
We prove the two bounds through orders $r_j$ and $r_j-1$, respectively.
At order $j$ in \eqref{eq:phaseflow}, $\pa_p^k a=O_*(h^{m-k})$ multiplies $k$ angular derivatives of corrections of total order $j-1$.
By induction their product is $O_*(h^{(j-1)a_*+k})$, so the phase changes by $O_*(h^{j a_*+5/2})$.
Composition and polynomial interpolation at finitely many integers preserve this bound.
Before projection we need $r_j+1$ derivatives of the change in phase.
Each lower coefficient of order $l<j$ is differentiated at most $r_j+2\le r_l$ times, and the generator at most $r_j+1+k\le r_j+j\le r_0$ times.
Projection in \eqref{eq:splitphase} gives the first bound in \eqref{eq:phaseorders}, and the spatial gradient in \eqref{eq:formaleikonal} gives the second.
Since $r_J-1\ge\max(\ell+1,J+2)$, these bounds suffice for the H\"older norm and the variations of the geodesic equation below.
Where $|z_2|$ is bounded below the extra factor $h^{J+2}$ persists, since projection acts only in $\theta$.

The first order generator $a_0=(a-\overline a)/2$ of $S$ gives $\operatorname{coeff}_1 u_{1,+}=\Pi_+a_0(\theta,p_0)$ with the opposite sign for the second medium.
Taking the angular mean gives
\begin{align*}
 m_{1,1}
   &=2\left\langle d\cdot\Pi_+
           \big((\pa_p a_0)(\theta,p_0)d^\perp\big)\right\rangle
     =\ii\left\langle(\pa_p a_0)(\theta,p_0)\right\rangle\\
   &=-\frac{\kappa h^m}{\pi}
      \int_\R(\pa_p\re G)(\sigma,z_2/h-z_1\sigma)\dd\sigma
     =2\kappa h^m q_0(z_1,z_2/h)=-m_{2,1}.
\end{align*}
In the second equality the frequency $-1$ term of $d$ dotted with $d^\perp$ is $\ii/2$.
In the third we used $\sigma=\tan\theta/h$ on each half-circle.
For the last equality, \eqref{eq:coneG} gives $\widehat{\re G}=\ii\operatorname{sgn}(\eta)\widehat F$.
The Fourier transform in $y$ of $\int(\pa_p\re G)(\sigma,y-x\sigma)\dd\sigma$ is therefore $-\sqrt{2\pi}|\eta|\widehat F(\eta x,\eta)$, which equals $-2\pi(\mathcal F_y q_0)(x,\eta)$ by the definition of $q_0$.

Choose $\chi\in C_c^\infty(B_{1/2})$ real and equal to one on $\overline B_{1/3}$.
Define $n_i=1+\chi(m_i(\cdot,1)-1)$.
The terms of degree at least two are $O_*(h^{2m-4})$, hence $O(h^{m-4})$ in $C^{\ell,\beta}$ by interpolation.
The first coefficient has $C^{\ell,\beta}$ norm $O(\kappa)$ and is supported in $B_{1/3}$ for small $h$, by compactness of $\supp q_0$ and its localization to $|z_1|\le c$.
Consequently
\begin{equation*}
 n_1-n_2=4\kappa h^m q_0(z_1,z_2/h)+O_*(h^{2m-4}).
\end{equation*}
The leading term has $L^2$ norm $4\kappa h^{m+1/2}\|q_0\|_2$ and maximum norm $4\kappa h^m\|q_0\|_\infty$.
Since $2m-4>m+1/2$, choosing $\kappa$ small and then $h$ small gives $n_i\in\mathcal S_\varepsilon$ and \eqref{eq:concentratedsize}.

\noindent\emph{Comparison of the phases at exterior points.}
For $z_1<-c$ and $0\le k\le J-1$, the function
\begin{equation}\label{eq:positiveboundary}
    (\pa_p^k a)(\theta,p_0)
       =\ii\kappa h^{m-k}(\sec\theta)^{k+1}
       (\pa_p^kG)\left(\frac{\tan\theta}{h},
                         \frac{z_2}{h}-z_1\frac{\tan\theta}{h}\right)
\end{equation}
has only positive angular frequencies.
Indeed, $\sigma\mapsto(\pa_p^kG)(\sigma,z_2/h-z_1\sigma)$ extends holomorphically to the upper half-plane, since the Fourier frequency $\xi-z_1\eta$ is nonnegative by \eqref{eq:coneG}.
Integration by parts $k+2$ times in $\xi$ gives decay of order $|\sigma|^{-k-2}$ for this Fourier integral in the closed upper half-plane.
Indeed, $\pa_\xi^{k+2}(\eta^k\widehat G)$ is integrable for $0\le k\le J-1$ by the Fourier estimates in the proof of Lemma~\ref{lem:finitearea}.
Since $\tan\theta$ maps the upper half-plane to itself, \eqref{eq:positiveboundary} is the boundary value of a periodic holomorphic function there.
The decay in $\sigma$ controls the poles of $\sec\theta$ on the real line, and the factor $(\sec\theta)^{k+1}$ gives decay as $\im\theta\to+\infty$.
Shifting the contour proves the assertion.
For $z_1>c$ the same argument in the lower half-plane gives only negative frequencies.

For $z_1<-c$, Taylor expansion in \eqref{eq:phaseflow} shows that $A$ preserves corrections with positive odd modes, since differentiation and multiplication preserve positive frequencies and the phase remains odd under translation by $\pi$.
The same holds for $B$ with negative modes and for both inverses.
For $z_1>c$ the signs are reversed.
By \eqref{eq:phaseidentities} and uniqueness in \eqref{eq:splitphase},
\begin{equation}\label{eq:exteriorphases}
   \Phi_{1,+}=A\Phi_{2,+}\quad\text{for }z_1<-c,\qquad
   \Phi_{1,+}=B^{-1}\Phi_{2,+}\quad\text{for }z_1>c.
\end{equation}
For example on the left the pair $(A\Phi_{2,+},B\Phi_{2,-})$ satisfies \eqref{eq:splitphase} for $i=1$.
Since $E$ in \eqref{eq:formaleikonal} is independent of $\theta$, its evolution along \eqref{eq:phaseflow} gives $m_1=m_2$ on $|z_1|>c$.
For $|z_1|\le c$ outside $B_{1/6}$ we have $|z_2|\ge\sqrt{1/36-c^2}$, so the gain of $h^{J+2}$ in \eqref{eq:phaseorders} gives $|n_1-n_2|\le C h^{M+1}$ there.

\noindent\emph{Travel times on the inner disk.}
We apply Lemma~\ref{lem:realtravel} to $\mu=m_i$ and $\Phi=\Phi_{i,+}$.
The first coefficient gives $h^{-1}m_{i,1}=O_*(h^{m-1})$ by the formula for $m_{1,1}$.
For $j\ge2$, \eqref{eq:phaseorders} yields
\begin{equation*}
    h^{-j}m_{i,j}=O_*(h^{j(a_*-1)+1}),\qquad
    j(a_*-1)+1\ge 2m-6\ge m-1 .
\end{equation*}
These estimates give the required derivative bounds for $m_i(\cdot,t/h)$ since $|t|\le1$ and $r_J-1\ge J+3$.
It remains to compare the two critical values.

For distinct $z,z'\in\Gamma_{1/3}$ put $L=|z'-z|$, $d(\theta_0)=(z'-z)/L$ and $p=z\cdot d^\perp(\theta_0)=z'\cdot d^\perp(\theta_0)$.
Consider the pairs with $|p|\le1/5$.
Exclude vertical lines and the chords satisfying
\begin{equation}\label{eq:smallchords}
    \left(\frac{\tan\theta_0}{h},\frac{p}{h\cos\theta_0}\right)
                                         \in\supp F .
\end{equation}
The endpoint measure of the excluded pairs is $O(h^2)$.
Indeed the measure is comparable to $\dd\theta_0\dd p$ here, and in the two variables of \eqref{eq:smallchords} its density is bounded by $Ch^2|\cos\theta_0|^3$ on either half-circle.
Now use that $\supp F$ has finite area.

If $|\sin\theta_0|<1/8$, orient the chord to the right.
Reversing the orientation changes $(\theta_0,p)$ to $(\theta_0+\pi,-p)$ and preserves both arguments in \eqref{eq:smallchords}.
The two first coordinates of its endpoints are $-p\sin\theta_0\pm\sqrt{1/9-p^2}\cos\theta_0$, so the left one is less than $-c$ and the right one exceeds $c$.
Thus \eqref{eq:exteriorphases} applies to both endpoints.
Outside \eqref{eq:smallchords}, $a=-\overline a$ near $(\theta_0,p)$ by \eqref{eq:phasegenerator}.
The generators of $A$ and $B^{-1}$ therefore have identical derivatives at $(\theta_0,p)$, and we may use $A$ at both endpoints in \eqref{eq:exteriorphases} when computing the critical value.
Only the derivatives of the generators at $(\theta_0,p)$ enter the calculation, so no uniform lower bound on the distance to the excluded set is needed.
Evolve both endpoint phases of the second medium by \eqref{eq:phaseflow} and take the critical value of their difference at each $s$.
By stationarity its derivative in $s$ is
\begin{equation*}
  \lambda\big(a(\theta,\pa_\theta U(z',\theta))
                  -a(\theta,\pa_\theta U(z,\theta))\big)=0
                 \pmod{\lambda^{J+1}},
\end{equation*}
since the angular derivatives agree at the formal critical angle.
The critical values for the two media therefore agree through order $J$.

For $|\sin\theta_0|\ge1/8$, the derivatives of $a$ at $(\theta_0,p)$ gain the factor $h^{J+2}$ in the bound following \eqref{eq:phasegenerator}.
At either endpoint with $|z_1|>c$, every term of $\Phi_{1,+}-\Phi_{2,+}$ in \eqref{eq:exteriorphases} contains a derivative of the generator or the generator itself.
At an endpoint with $|z_1|\le c$ we have $|z_2|\ge\sqrt{1/9-c^2}$, so both phase corrections gain the same factor by \eqref{eq:phaseorders} and its proof.
Consequently, at either endpoint and for $1\le j\le J$, $0\le k\le J+1$,
\begin{equation*}
  |\pa_\theta^k\operatorname{coeff}_j(\Phi_{1,+}-\Phi_{2,+})(z,\theta_0)|
       \le C h^{j a_*+2-k}h^{J+2}.
\end{equation*}

To see that stationarity preserves this gain, put $\theta=\theta_0+hu$ and subtract $L$ from \eqref{eq:phasecritical} before dividing by $Lh^2$.
For $\Phi=\Phi_{i,+}$ the resulting expression is
\begin{equation*}
      \frac{\cos(hu)-1}{h^2}
             +\sum_{j=1}^J (\lambda h^{a_*})^j b_{i,j}(u).
\end{equation*}
Since $|p|\le1/5$, we have $L\ge 2\sqrt{1/9-1/25}$.
The derivatives of $b_{i,j}$ at zero through order $J+1$ are bounded by \eqref{eq:phaseorders}, and the corresponding derivatives of $b_{1,j}-b_{2,j}$ are $O(h^{J+2})$.
In powers of $\lambda h^{a_*}$ the stationary equation determines each coefficient of $u$ by a polynomial in these derivatives and the preceding coefficients, since the leading second derivative is exactly $-1$.
The derivatives of the leading term are uniformly bounded near zero.
Induction thus gives bounded coefficients with differences $O(h^{J+2})$, and substitution gives the same bounds for the critical values.
Restoring the factor $Lh^2$ and applying Lemma~\ref{lem:realtravel} at $\lambda=1$ proves that in both cases the actual distances differ by $O(h^M)$ outside the excluded set.

\noindent\emph{Passage to the observation circle.}
If a minimizing geodesic between two points of $\Sigma$ misses $B_{1/6}$, its length changes by $O(h^M)$ in the other metric.
Otherwise it meets $\Gamma_{1/3}$ transversely twice, and the chord joining the crossings satisfies $|p|\le1/5$ for small $h$.
This follows from \eqref{eq:concentratedsize}, which gives uniform $C^1$ closeness to straight segments and strict convexity of $|z|^2$ along the rays.
In each metric the map extending the inner geodesic to $\Sigma$ has uniformly bounded first derivatives by $C^2$ closeness and transversality at both circles.
Indeed, the differential of the map from initial velocity to the second endpoint stays uniformly invertible by $C^2$ closeness, and the radial velocities at the crossings are bounded away from zero.
The union of the two images of the excluded set thus has area $O(h^2)$.

Outside this union, replace the inner segment by the minimizing segment for the other metric with the same endpoints.
The inner disk estimate bounds the change in its length by $O(h^M)$, and the metrics differ by $O(h^{M+1})$ on the outer portions.
Using this competitor in both directions proves \eqref{eq:concentratedtimes}.
\end{proof}

\begin{samepage}
\section*{Acknowledgements}
X. Xu is partially supported by the National Key Research and Development Program of China (No. 2024YFA1012303), Fundamental and Interdisciplinary Disciplines Breakthrough Plan of the Ministry of Education of China (JYB2025XDXM805), National Natural Science Foundation of China (No. 12525112), and Zhejiang Key Laboratory of Airspace Awareness and Autonomous Unmanned Systems.
Y. Zhao is supported by National Natural Science Foundation of China (No. 12371421).
\par\end{samepage}

\section*{Declaration of AI Use}

The authors formulated the inverse problem, developed the analytical framework and proof strategies, and established the main theoretical results.
The analysis builds in part on methods and insights from the authors' earlier work on multi-frequency inverse scattering.

During the research, the authors used ChatGPT (OpenAI) primarily to explore possible counterexamples and identify candidate constructions.
They also used it to assist with manuscript drafting and language editing.

The authors independently verified the mathematical arguments, including the stability estimates and counterexamples, and take full responsibility for the manuscript.

\section*{Conflict of Interest Statement}
The authors declare no competing interests.

\section*{Data Availability Statement}
No datasets were generated or analyzed in this
theoretical study.
The Lean~4 formalization and the accompanying
verification records are publicly available at
\url{https://github.com/dongqiu1226/inverse-medium-problem-2d-lean}.

\end{document}